\documentclass[reqno, 10pt]{amsart}
 \usepackage{color}
 \usepackage{verbatim}
\usepackage{mathtools}
\usepackage{pxfonts}
\usepackage[final,notref,notcite]{showkeys}
\usepackage{amssymb}
\usepackage{imakeidx}
\usepackage{bm}
\usepackage{graphicx}
\usepackage{enumitem}
\usepackage[hidelinks]{hyperref}
\makeindex[columns=3, title=Index]

\makeatletter
\def\ckech{\mathaccent"\accentclass@014}
\def\tah{\mathaccent"\accentclass@05E}
\makeatother

\renewcommand\check{\bm\ckech}
\renewcommand\hat{\bm\tah}

\newtheorem{theorem}{Theorem}[section]
\newtheorem{lemma}[theorem]{Lemma}
\newtheorem{proposition}[theorem]{Proposition}
\newtheorem{corollary}[theorem]{Corollary}

\theoremstyle{definition}
\newtheorem{assumption}[theorem]{Assumption}

\theoremstyle{remark}

\newtheorem{remark}[theorem]{Remark}

\newcommand\loc{\textnormal{loc}}

\newcommand{\vsharp}{\asymp\kern -.5em\|}

\makeatletter
\def\dashint{\operatorname{\,\,\,\mathclap{\!\int}\!
\!\text{\bf--}\!\!}}
\makeatother

\newcommand\bR{\mathbb{R}}

\newcommand\cG{\mathcal{G}}

\newcommand\cR{\mathcal{R}}

  {{} }

\def\dashnorm{\,\,\text{\bf--}\kern-.5em\|}

\newcommand{\EO}{\mathring{E}}
\newcommand{\WO}{\mathring{W}}

\newcommand{\norm}[1]{\left\|#1\right\|}

\newcommand{\CZ}{\mathrm{Z}}

\numberwithin{equation}{section}
\begin{document}

\begingroup
\hypersetup{pdfauthor={Pilgyu Jung},pdftitle={Global regularity for nondivergence elliptic equations with singular lower-order terms on C\string^\string{1,\unichar{945}\string} domains}}
\title[Global regularity for nondivergence elliptic equations]{Global regularity for nondivergence elliptic equations\\
with singular lower-order terms on $C^{1,\alpha}$ domains}
\author[P. Jung]{Pilgyu Jung}
\address{Department of Mathematics, Yonsei University,\\
	50 Yonsei-ro, Seodaemun-gu, Seoul 03722, Republic of Korea}
\email{\href{mailto:pilgyujung@yonsei.ac.kr}
	{pilgyujung@yonsei.ac.kr}}
\thanks{P.~Jung was supported by the National Research Foundation of Korea
(NRF) under grant number \mbox{RS-2022-NR069609} and by the Basic Science
Research Program through the National Research Foundation of Korea (NRF)
funded by the Ministry of Education (\mbox{RS-2026-25572931}).}
\keywords{Nondivergence elliptic equations, generalized Morrey spaces,
Lorentz spaces,  singular lower-order coefficients}
\subjclass[2020]{35J25, 35J15, 35B45, 35B65}

\makeatletter
\renewcommand{\@settitle}{%
  \begingroup\centering\large\bfseries
  \baselineskip=15pt\relax
  \@title\par\endgroup}
\renewcommand{\@setauthors}{%
  \begingroup\centering\vspace{7pt}%
  \author@andify\authors
  \authors\par\vspace{4pt}\footnotesize
  \def\author##1{}%
  \def\address##1##2{\noindent\textit{##2}\par}%
  \def\email##1##2{\noindent##2\par}%
  \addresses\endgroup
  \global\let\addresses\@empty}
\renewcommand{\keywordsname}{\textit{Keywords}}
\begin{abstract}
	We establish global regularity estimates for nondivergence elliptic equations with singular lower-order terms on bounded \(C^{1,\alpha}\) domains in \(\mathbb R^d\), where \(d\ge3\) and \(0<\alpha<1\). The leading coefficients are uniformly elliptic and have sufficiently small mean oscillation on small balls. We allow various classes of singular lower-order coefficients, including those in the critical Lebesgue and Morrey spaces. Under suitable form bounds on the lower-order terms, we establish global estimates and unique solvability of the Dirichlet problem for data in generalized Morrey spaces and sufficiently large \(\lambda\).
		As an application, we obtain \(L_\infty\)-estimates for solutions and their gradients up to the boundary for every \(0<\alpha<1\). More precisely, if \(b\in L_{d,1}\) and \(c,f\in L_{d/2,1}\), we obtain an \(L_\infty\)-estimate for \(u\). If, in addition, \(c,f\in L_{d,1}\), we obtain the corresponding estimate for \(Du\).
\par\medskip
\noindent\@setkeywords\par
\smallskip
\noindent\@setsubjclass
\end{abstract}
\let\@keywords\@empty
\let\@subjclass\@empty
\let\titlethanks\@setthanks
\def\@setthanks{\begingroup\set@color\titlethanks\endgroup}
\makeatother
\maketitle
\endgroup

\begingroup
\linespread{0.97}\selectfont
\setlength{\abovedisplayskip}{5pt plus 1pt minus 2pt}
\setlength{\belowdisplayskip}{\abovedisplayskip}
\section{Introduction}\label{sec0403_1}
Let $\Omega$ be a bounded domain in $\bR^d$, $d\ge3$, and let
\[
 Lu=a^{ij}D_{ij}u+b^iD_i u+cu,
\]
where $a=(a^{ij})$ is symmetric and uniformly elliptic with constant
$\delta\in(0,1]$. We study the Dirichlet problem
\begin{equation}\label{eq0403_1}
 (\lambda-L)u=f\quad\text{in }\Omega,\qquad
 u=0\quad\text{on }\partial\Omega,\qquad \lambda\ge0,
\end{equation}
when $a$ has sufficiently small mean oscillation on small balls, $\partial\Omega$ is of class
$C^{1,\alpha}$, $0<\alpha<1$, and the coefficients $b$, $c$ and
the data $f$ may be singular.

\subsection*{The \texorpdfstring{$L_p$}{Lp}-theory}
For constant $a$, the estimate
$\|D^2u\|_{L_p}\le N\|a^{ij}D_{ij}u\|_{L_p}$ in $\bR^d$, $1<p<\infty$,
follows from the Calder\'on--Zygmund theorem~\cite{CalderonZygmund1952}.
For the classical boundary estimates, see Agmon, Douglis, and
Nirenberg~\cite{ADN1959}. For $W^2_p$-solvability of the Dirichlet problem on bounded $C^{1,1}$
domains, see~\cite[Theorem~9.15]{GT}.

Chiarenza, Frasca, and Longo proved interior $W^2_p$-estimates
for $a\in\mathrm{VMO}$~\cite{CFL1991} and the $W^2_p$-solvability
of the Dirichlet problem in $C^{1,1}$ domains~\cite{CFL1993}.
In these works the vanishing mean oscillation of $a$ enters through
the commutator theorem of Coifman, Rochberg, and Weiss~\cite{CRW1976}.

Krylov~\cite{Krylov2007} developed an approach based on mean
oscillation estimates and the Fefferman--Stein theorem~\cite{FeffermanStein1972}.
See also~\cite[Chapter~6]{Krylov2008}. For coefficients that are
discontinuous in some directions, see Kim and
Krylov~\cite{KimKrylov2007} and Dong~\cite{Dong2012}.

\subsection*{\texorpdfstring{$C^{1,\alpha}$}{C(1,alpha)} domains and singular lower-order terms}
Li, Li, and Zhang~\cite{LLZ2023} proved a priori $W^2_p$-estimates
on $C^{1,\alpha}$ domains for $p(1-\alpha)<1$ when the leading
coefficients are continuous and the lower-order coefficients are bounded.
For the Dirichlet Laplacian, see also Lindemulder et al.~\cite[Theorem~1.1]{LLRV2026}
with $k=\gamma=0$.

Krylov~\cite{Krylov2021} proved that if $a$ has small mean oscillation,
$b\in L_d(\Omega)$, $c\in L_{d/2}(\Omega)$ and $c\le0$, then for
$1<p<d/2$ and every $\lambda\ge0$ the problem~\eqref{eq0403_1}
has a unique solution in $\WO_p^2(\Omega)$ on bounded $C^{1,1}$
domains for $f\in L_p(\Omega)$. No smallness of $b$ is assumed.
To see how the assumption $b\in L_d(\Omega)$ might be relaxed, note
that by H\"older's inequality and the absolute continuity of the integral,
for any $1\le q\le d$ and $\theta_b>0$, one can choose $R_0>0$
sufficiently small so that
\begin{equation}\label{eq0403_2}
 \sup_{x\in\bR^d,\,0<\rho\le R_0}
 \rho\Big(\dashint_{B_\rho(x)}|b|^q\,dy\Big)^{1/q}\le\theta_b,
\end{equation}
where $b$ is extended by zero outside $\Omega$.
For $q<d$, this condition also allows drifts which do not belong to
$L_d$, such as $b(x)=\varepsilon x/|x|^2$ on $B_1$ with sufficiently
small $\varepsilon>0$ (see also~\cite[Remark~1.1]{DongKrylov2022}).
For $W^2_p$-estimates under Morrey conditions on the lower-order
coefficients, see~\cite{Krylov2023Morrey}.

To treat singular lower-order terms on $C^{1,\alpha}$ domains, we thus
seek Morrey estimates of $D^2u$ with $p(1-\alpha)<1$.

\subsection*{Morrey estimates}
For equations with VMO coefficients, Di Fazio and
Ragusa~\cite{DiFazioRagusa1993} proved interior Morrey estimates of
$D^2u$, and Di Fazio, Palagachev, and Ragusa~\cite{DPR1999} extended
them to the Dirichlet problem in $C^{1,1}$ domains.
For a class of nondivergence form Schr\"odinger equations on bounded
$C^{1,1}$ domains, Pan and Tang~\cite[Theorem~7.3]{PanTang2016} obtained
global Morrey estimates and unique solvability for sufficiently large
$\lambda$. 
Under conditions of the form~\eqref{eq0403_2},
Krylov~\cite{Krylov2022} obtained interior estimates of $D^2u$
in Morrey spaces with power gauges. For equations with VMO leading coefficients,
Lieberman~\cite[Theorem~15 and Corollary~17]{Lieberman2003}
obtained global Morrey estimates of $D^2u$ on $C^{1,\alpha}$
domains with $p(1-\alpha)<1$.
For a comparison of the assumptions on the lower-order
coefficients, see Theorem~\ref{thm1226_1} and
Remark~\ref{rmk1228_1}.

Generalized Morrey spaces $E_{p,\varphi}$, in which the power of
$\rho$ is replaced by a general function $\varphi(\rho)$, were studied by
Mizuhara~\cite{Mizuhara1991} and Nakai~\cite{Nakai1994}.
Softova~\cite{Softova2006} proved bounds for singular integrals and
their commutators, and Guliyev and Softova~\cite{GuliyevSoftova2013}
obtained estimates of $D^2u$ in generalized Morrey spaces for the
Dirichlet problem in $C^{1,1}$ domains with VMO coefficients.
Lower-order coefficients were considered by Di Fazio, Fanciullo,
and Zamboni~\cite{DFZ2013} and by Di Fazio, Hakim, and
Sawano~\cite{DFHS2017}.

The Morrey--Sobolev estimates of Sections~4 and~5 are proved under
the condition (Assumptions~\ref{assume b,c}, \ref{assume b,c half}, and~\ref{assume b,c domain})
\[
 \|b^iD_i u\|_{E_{p,\varphi}}+\|cu\|_{E_{p,\varphi}}
 \le\varepsilon_{b,c}\|D^2u\|_{E_{p,\varphi}}
 +C_{b,c}\|u\|_{E_{p,\varphi}},
\]
in which only $\varepsilon_{b,c}$ has to be small. 
This is a Morrey--Sobolev analogue of the form-boundedness condition used by
Kinzebulatov and Sem\"enov~\cite{KinzebulatovSemenov2020}.
See also~\cite{Kinzebulatov2023}. The boundary enters through a
condition of the same type (Assumption~\ref{assump1127_1}).
Under these conditions and suitable assumptions on $\varphi$,
we obtain global estimates of $D^2u$ and unique solvability for
sufficiently large $\lambda$ (Theorem~\ref{thm_domain}).
In particular, our results apply to $C^{1,\alpha}$ domains
with singular lower-order coefficients for $p(1-\alpha)<1$.

\subsection*{An application to \texorpdfstring{$L_\infty$}{L-infinity}-estimates up to the boundary}
On bounded $C^{1,1}$ domains, H.~Kim and Oh~\cite[Theorem~1.4]{KimOh2023}
proved that, if $a\in\mathrm{VMO}$, $b,c,f\in L_{d,1}(\Omega)$,
$c\le0$, and $\lambda=0$, the solution of~\eqref{eq0403_1}
satisfies
\[
 \|D^2u\|_{L_{d,1}(\Omega)}+\|Du\|_{L_{d,1}(\Omega)}
 +\|u\|_{L_{d,1}(\Omega)}\le N\|f\|_{L_{d,1}(\Omega)}.
\]
By the Sobolev--Lorentz embedding,
this gives $\|Du\|_{L_\infty(\Omega)}\le N\|f\|_{L_{d,1}(\Omega)}$. 
However, for the $C^{1,\alpha}$ domain, we do not use this approach directly. Indeed, for $p(1-\alpha)\ge1$, global $W^2_p$-regularity can fail even for the
Poisson equation with zero boundary values and smooth data.
See~\cite[Section~14.6.3]{MazyaShaposhnikova2009}.
When $\alpha\le1-2/d$, the range $p(1-\alpha)<1$ contains no $p>d/2$
as required for the Sobolev embedding into $L_\infty$.
Adimurthi and Banerjee~\cite{AB2022} established regularity estimates for $Du$ up to
a $C^{1,\mathrm{Dini}}$ boundary with $f\in L_{d,1}$,
under suitable assumptions (see also~\cite{DKM2014} for the
interior result). Their proof uses compactness and successive affine
approximations. 
In this paper, we develop an alternative approach to deriving $L_\infty$-estimates for $u$ and $Du$ through generalized Morrey estimates for $D^2u$ and associated embedding theorems.

To see why we consider generalized Morrey spaces rather than classical Morrey spaces, let us consider the power gauge $\varphi(\rho)=\rho^\beta$ as in~\cite{Krylov2022}.
In this case, the embedding gives boundedness of $u$ for
$\beta<2$. However, if
$c,f\in L_{d/2,1}(\Omega)$ and $1<p<d/2$, we only have, in general,
\[
 \sup_{x\in\Omega,\,0<\rho\le R}
 \rho^2\left(\dashint_{B_\rho(x)}
 (|c|^p+|f|^p)I_\Omega\,dy\right)^{1/p}<\infty,\qquad R>0,
\]
and the power $2$ cannot be replaced by any $\beta<2$.
A similar difficulty arises for $Du$ when $b,c,f\in L_{d,1}(\Omega)$
and $1<p<d$.
In this case, the embedding requires $\beta<1$, whereas the
corresponding estimate for the data holds in general only for $\beta\ge1$.
For this reason, we replace $\rho^\beta$ by a more general function
$\varphi(\rho)$. In Sections~6 and~7 we construct a common gauge
from the decreasing rearrangements of the coefficients and the data
so that both the Morrey--Sobolev estimate and the embedding hold.

\subsection*{Organization of the paper}
Section~\ref{sec0403_2} introduces the generalized Morrey spaces
$E_{p,\varphi}$ and the conditions on gauges, and
Section~\ref{Auxiliary results} collects embedding and multiplication
estimates in these spaces. In Section~4, starting from weighted
$L_p$-estimates, we prove Morrey--Sobolev estimates in $\bR^d$ and
$\bR^d_+$ for leading coefficients that are measurable in one direction
and have small mean oscillation in the others.
Section~5 treats bounded domains under Assumption~\ref{assump1127_1}
on the second derivatives of the boundary flattening maps.
In Section~\ref{sec1223_1} we construct gauges adapted to the Lorentz data.
In Section~\ref{sec1226_1} we treat the Dirichlet problem on $C^{1,\alpha}$
domains and obtain the $L_\infty$-estimates of $u$ and $Du$ up to the boundary.

\endgroup
\section{Notation and function spaces}\label{sec0403_2}
Let $d \ge 3$ be an integer denoting the dimension of the Euclidean space $\bR^d$. We write $x=(x_1,x')\in\bR\times\bR^{d-1}$
and set
\[
 B_r(x)=\{y\in\bR^d:|y-x|<r\},\qquad B_r=B_r(0),\qquad
 \bR^d_+=\{x\in\bR^d:x_1>0\}.
\]
We write $D_i=\partial/\partial x_i$, $D_{ij}=D_iD_j$, and
$D^\alpha=D_1^{\alpha_1}\cdots D_d^{\alpha_d}$ for a multi-index
$\alpha$.  

Let  $p\in [1,\infty)$.
For a measurable set $E$, let $|E|$ denote its Lebesgue measure and $I_E$
its indicator function. 
For vectors and matrices, $|\cdot|$ is the Euclidean norm of the entries.
When $0<|E|<\infty$, we write for $f\in L_1(E)$, 
\[
 (f)_E=\dashint_E f\,dx=\frac1{|E|}\int_E f\,dx.
 \]
For $f\in L_p(E)$, we write 
 \[
 \dashnorm f\|_{L_p(E)}
 =\left(\dashint_E|f|^p\,dx\right)^{1/p}.
\]

Let $\Omega$ be a domain in $\bR^d$. We denote by $C_0^\infty(\Omega)$ the smooth functions
with compact support in $\Omega$. We write $u\in X_{\loc}(\Omega)$ if
$\zeta u\in X(\Omega)$ for every $\zeta\in C_0^\infty(\Omega)$.
We use
$\|u,v,\ldots\|_X$ to denote $\|u\|_X+\|v\|_X+\cdots$.

Let $r>0$, and let
$\varphi:(0,\infty)\to(0,\infty)$ be an increasing function.
For $g\in L_{p,\loc}(\Omega)$, set
\begin{equation}\label{eq0403_3}
 \|g\|_{E_{p,\varphi;r}(\Omega)}
 =\sup_{\substack{x\in\Omega\\0<\rho\le r}}
   \varphi(\rho)\dashnorm gI_\Omega\|_{L_p(B_\rho(x))}.
\end{equation}
The space $E_{p,\varphi;r}(\Omega)$ consists of the functions
for which this norm is finite. We also define
\[
 \|g\|_{\dot E_{p,\varphi}(\Omega)}
 =\sup_{\substack{x\in\Omega\\0<\rho<\infty}}
   \varphi(\rho)\dashnorm gI_\Omega\|_{L_p(B_\rho(x))},
\]
and denote by $\dot E_{p,\varphi}(\Omega)$ the corresponding space. 

For a positive integer $m$, let
\[
 E^m_{p,\varphi;r}(\Omega)
 =\{u:D^\alpha u\in E_{p,\varphi;r}(\Omega),\ |\alpha|\le m\},
\]
with norm
\begin{equation}\label{eq0403_4}
 \|u\|_{E^m_{p,\varphi;r}(\Omega)}
 =\sum_{|\alpha|\le m}\|D^\alpha u\|_{E_{p,\varphi;r}(\Omega)}.
\end{equation}
The space $\dot E^m_{p,\varphi}(\Omega)$ and its norm are defined in the
same manner using $\dot E_{p,\varphi}(\Omega)$.
We note that when $\varphi(\rho)=\rho^{d/p}$, then $\dot E^m_{p,\varphi}(\Omega)=W^m_p(\Omega)$, where $W^m_p(\Omega)$ denotes the Sobolev space.

 We set
\begin{equation}\label{eq0403_6}
 \begin{split}
 \WO_p^1(\Omega)&=\overline{C_0^\infty(\Omega)}^{W_p^1(\Omega)},\\
 \WO_p^2(\Omega)&=\{u\in\WO_p^1(\Omega):D^2u\in L_p(\Omega)\},\\
 \EO^{m}_{p,\varphi;r}(\Omega)
 &=E^m_{p,\varphi;r}(\Omega)\cap\WO^1_{p,\loc}(\Omega),
 \end{split}
\end{equation}
where $u\in\WO^1_{p,\loc}(\Omega)$ means that $\zeta u\in W_p^1(\Omega)$ with $\zeta u|_{\partial\Omega}=0$ for every
$\zeta\in C_0^\infty(\bR^d)$. If $\Omega$ is bounded, then $\WO^1_{p,\loc}(\Omega)=\WO_p^1(\Omega)$.
We omit $r$ when $r=1$, and omit
the domain when it is $\bR^d$.

We say that $\varphi\in\cG_p$ if $\varphi$ is positive and increasing and $\rho^{-d/p}\varphi(\rho)$ is decreasing. Here increasing and decreasing are understood in the nonstrict sense. Thus
\begin{equation}\label{eq0403_7}
 1\le\frac{\varphi(R)}{\varphi(\rho)}
 \le\left(\frac R\rho\right)^{d/p}
 \qquad(0<\rho\le R).
\end{equation}
Throughout this paper, unless otherwise stated, we assume that $\varphi$ belongs to $\cG_p$ for the exponent under consideration. If $\Omega$ is a bounded domain and $\varphi\in\cG_p$, then we have
$E_{p,\varphi;r}(\Omega)=\dot E_{p,\varphi}(\Omega)$ with equivalent
norms.

We define
\begin{equation}\label{eq0403_8}
 [\varphi]_{\CZ}
 =\sup_{\rho>0}\varphi(\rho)
      \int_\rho^\infty\frac{dt}{t\varphi(t)}.
\end{equation}
For $0<\gamma<d$ and a measurable function $f$, we write
\[
 I_\gamma f(x)=\int_{\bR^d}\frac{|f(y)|}{|x-y|^{d-\gamma}}\,dy.
\] 
For $1<p<q<\infty$, we define
\[
 [\varphi]_{p,q,\gamma}
 =\sup_{\rho>0}\left(
   \varphi(\rho)^{p/q-1}\rho^\gamma
   +\varphi(\rho)^{p/q}\int_\rho^\infty
                      \frac{t^{\gamma-1}}{\varphi(t)}\,dt\right).
\]
If $[\varphi]_{p,q,\gamma}<\infty$, then
\begin{equation}\label{eq0626_1}
 \|I_\gamma u\|_{\dot E_{q,\varphi^{p/q}}}\le N\|u\|_{\dot E_{p,\varphi}},
\end{equation}
where $N=N(d,p,q,\gamma,[\varphi]_{p,q,\gamma})$. For power gauges, this is the classical estimate of
Adams~\cite{Adams1975}. For the general case,
see~\cite[Theorem~4.57]{MR4038542}.

Let $1<p<\infty$, $\varphi\in\cG_p$, and $[\varphi]_{\CZ}<\infty$.
Then there exist positive constants $\varepsilon$ and $N$ depending only on $[\varphi]_{\CZ}$ such that
\begin{equation}
	\label{eq1204_1}
	\frac{\varphi(\rho)}{\varphi(R)}
	\le N\left(\frac{\rho}{R}\right)^\varepsilon,
	\qquad 0<\rho\le R<\infty .	
\end{equation}
See~\cite[Theorem~4.9 and Proposition~4.11]{MR4038542}.

Throughout this paper, the letter $N$ denotes a positive constant which
may change from line to line; its dependence is specified in each result.

\section{Auxiliary results}\label{Auxiliary results}
We begin with three elementary properties of the Morrey norms. We first compare the Morrey norm of $u$ on $B_R(x_0)$ with the whole-space norm of
its zero extension. We omit the proof of the first lemma.

\begin{lemma}\label{lem_0804_1}
Let $1\le p<\infty$, $R>0$, and $\varphi\in\cG_p$. For every
$x_0\in\bR^d$ and every measurable function $u$ on $B_R(x_0)$, we have
\begin{equation}\label{eq0628_1}
 \|uI_{B_R(x_0)}\|_{\dot E_{p,\varphi}}
 \le N\|u\|_{E_{p,\varphi;R}(B_R(x_0))}
 \le N\|uI_{B_R(x_0)}\|_{E_{p,\varphi;R}}
 \le N\|uI_{B_R(x_0)}\|_{\dot E_{p,\varphi}},
\end{equation}
where $N=N(d,p)$.
\end{lemma}

We next compare the Morrey norms at two different radii, as required when localizing
the equation on a ball.

\begin{lemma}\label{lem0612_1}
Let $1\le p<\infty$, $R>0$, $\varphi\in\cG_p$, and let $\Omega$ be
a domain in $\bR^d$. Then we have
\[
 \|u\|_{E_{p,\varphi;2R}(\Omega)}
 \le N\|u\|_{E_{p,\varphi;R}(\Omega)},
\]
where $N=N(d,p)$.
Furthermore, if $\Omega$ is a bounded domain, then we have 
\[\|u\|_{\dot E_{p,\varphi}(\Omega)}
\le(1+2\operatorname{diam}\Omega/R)^{d/p}
\|u\|_{E_{p,\varphi;R}(\Omega)} .
\]
\end{lemma}
\begin{proof}
For the first assertion, fix $x\in\Omega$. The radii $0<\rho\le R$ are already included
in the definition of $\|u\|_{E_{p,\varphi;R}(\Omega)}$, which implies that it suffices
to consider the case $R<\rho\le 2R$. Choose $z_1,\ldots,z_m\in B_\rho(x)\cap\Omega$
such that
\[
|z_i-z_j|\ge R \quad (i\ne j),
\qquad
B_\rho(x)\cap\Omega\subset\bigcup_{j=1}^m B_R(z_j).
\]
Since the balls $B_{R/2}(z_j)$ are disjoint and contained in
$B_{\rho+R/2}(x)$, we have
\[
m\le\frac{|B_{\rho+R/2}|}{|B_{R/2}|}
=\left(1+\frac{2\rho}{R}\right)^d\le 5^d.
\]
Since $t^{-d/p}\varphi(t)$ is decreasing and $R<\rho$, we have
\[
\frac{\varphi(\rho)^p}{|B_\rho|}
\le \frac{\varphi(R)^p}{|B_R|}.
\]
Using this inequality and the covering above, we obtain
\[
	\varphi(\rho)^p\dashint_{B_\rho(x)}|uI_\Omega|^p
	\le \frac{\varphi(R)^p}{|B_R|}
	\sum_{j=1}^m\int_{B_R(z_j)\cap\Omega}|u|^p
	\le m\|u\|_{E_{p,\varphi;R}(\Omega)}^p
	\le 5^d\|u\|_{E_{p,\varphi;R}(\Omega)}^p.
\]
Taking the $p$th root and the supremum over $x\in\Omega$ and
$0<\rho\le 2R$ yields the estimate with $N=5^{d/p}$.

For the second estimate, take the same covering for any $\rho>R$.
Since $\Omega$ is bounded, the disjoint balls $B_{R/2}(z_j)$ lie in
$B_{\operatorname{diam}\Omega+R/2}(x)$. Hence
$m\le(1+2\operatorname{diam}\Omega/R)^d$ and
\[
\|u\|_{E_{p,\varphi;R}(\Omega)}
\le\|u\|_{\dot E_{p,\varphi}(\Omega)}
\le(1+2\operatorname{diam}\Omega/R)^{d/p}
\|u\|_{E_{p,\varphi;R}(\Omega)} .
\]
This finishes the proof.
\end{proof}

When extending a function by zero from $U$ to $\Omega$, we will also need to keep the
radius in the Morrey norm fixed.

\begin{lemma}\label{lem0612_2}
	Let $U\subset \Omega$ be open subsets of $\bR^d$, $1\le p<\infty$,
	$r>0$. Then
	\[
	\|g\|_{E_{p,\varphi;r}(U)}
	\le\|gI_U\|_{E_{p,\varphi;r}(\Omega)}
	\le N(d,p)\|g\|_{E_{p,\varphi;r}(U)}.
	\]
\end{lemma}\begin{proof}
The first inequality follows by restricting the centers to $U$.
For the second, fix $x\in \Omega$ and $0<s\le r$. As in the proof of
Lemma~\ref{lem0612_1}, cover $B_s(x)\cap U$ by balls
$B_s(z_j)$ with $z_j\in B_s(x)\cap U$, $j=1,\ldots,m$,
where $m\le 3^d$. Then
\[
\frac{\varphi(s)^p}{|B_s|}\int_{B_s(x)\cap \Omega}|gI_U|^p
\le \sum_{j=1}^m
\frac{\varphi(s)^p}{|B_s|}\int_{B_s(z_j)\cap U}|g|^p
\le 3^d\|g\|_{E_{p,\varphi;r}(U)}^p.
\]
Taking the $p$th root and the supremum over $x$ and $s$ gives
the second inequality.
\end{proof}

\subsection{Interpolation and embedding}

We first use interpolation to control the first derivatives that appear when a cutoff
is applied to $u$.

\begin{lemma}\label{lem_interpolation_whole}
Let $1\le p<\infty$, $R>0$, and let $\varphi$ be any positive
measurable function on $(0,R]$. For $u\in E^2_{p,\varphi;R}$ and every
$\varepsilon>0$, we have
\[
 \|Du\|_{E_{p,\varphi;R}}
 \le N\left(\varepsilon\|D^2u\|_{E_{p,\varphi;R}}
             +\varepsilon^{-1}\|u\|_{E_{p,\varphi;R}}\right),
\]
where $N=N(d)$.
\end{lemma}
\begin{proof}
Let $\zeta_\varepsilon$ be a standard mollifier supported in $B_\varepsilon$.
By the fundamental theorem of calculus, translation invariance of the Morrey norm, and Minkowski's inequality,
\[
 \|Du-(Du)*\zeta_\varepsilon\|_{E_{p,\varphi;R}}
 \le \varepsilon\|D^2u\|_{E_{p,\varphi;R}}.
\]
Also, by using Minkowski's inequality again, we have
\[
 \|(Du)*\zeta_\varepsilon\|_{E_{p,\varphi;R}}
 =\|u*D\zeta_\varepsilon\|_{E_{p,\varphi;R}}
 \le N\varepsilon^{-1}\|u\|_{E_{p,\varphi;R}}.
\]
The conclusion follows by the triangle inequality.
\end{proof}

For $R>0$, define
\[
 I^{(1)}_\varphi(R)=\int_0^R\frac{d\rho}{\varphi(\rho)},
 \qquad I^{(2)}_\varphi(R)=\int_0^R\frac{\rho\,d\rho}{\varphi(\rho)}.
\]

We use $I^{(1)}_\varphi(R)$ to bound the difference between $u(x)$ and its average on
$B_R(x)$.

\begin{lemma}\label{lem0612_3}
Let $1\le p<\infty$, $R>0$, and let $\varphi:(0,R]\to(0,\infty)$
be increasing with $I^{(1)}_\varphi(R)<\infty$. For
$u\in E^1_{p,\varphi;R}$, we have
\begin{equation}\label{eq0612_1}
 \|u\|_{L_\infty(\bR^d)}
 \le N\left(\frac{\|u\|_{E_{p,\varphi;R}}}{\varphi(R)}
        +I^{(1)}_\varphi(R)\|Du\|_{E_{p,\varphi;R}}\right),
\end{equation}
and, for almost every $x\in\bR^d$,
\begin{equation}\label{eq0612_2}
 |u(x)-(u)_{B_R(x)}|
 \le NI^{(1)}_\varphi(R)\|Du\|_{E_{p,\varphi;R}},
\end{equation}
where $N=N(d,p)$.
\end{lemma}
\begin{proof}
First fix a Lebesgue point $x$ of $u$ and set
\[
 \rho_j:=2^{-j}R,\qquad B_j:=B_{\rho_j}(x),\qquad j=0,1,2,\dots .
\]
Since $(u)_{B_j}\to u(x)$ as $j\to\infty$, we have
\begin{equation}\label{eq0612_3}
 |u(x)-(u)_{B_R(x)}|
 \le\sum_{j=0}^\infty
       |(u)_{B_{j+1}}-(u)_{B_j}|.
\end{equation}
Since $B_{j+1}\subset B_j$ and $|B_j|=2^d|B_{j+1}|$, by H\"older's inequality and the Poincar\'e inequality, we have
\begin{equation}\label{eq0612_4}
 |(u)_{B_{j+1}}-(u)_{B_j}|
 \le2^d\dashint_{B_j}|u-(u)_{B_j}|
 \le N\rho_j\dashnorm Du\|_{L_p(B_j)}
 \le N\frac{\rho_j}{\varphi(\rho_j)}
                         \|Du\|_{E_{p,\varphi;R}}.
\end{equation}
Since $\varphi$ is increasing, for $r\in[\rho_{j+1},\rho_j]$ one has
$\varphi(r)\le\varphi(\rho_j)$, which implies
\begin{equation}\label{eq0612_5}
 \frac{\rho_j}{\varphi(\rho_j)}
 \le2\int_{\rho_{j+1}}^{\rho_j}\frac{dt}{\varphi(t)}.
\end{equation}
Summing \eqref{eq0612_4} and using \eqref{eq0612_3} and \eqref{eq0612_5}, we obtain \eqref{eq0612_2}. Moreover,
\begin{equation}\label{eq0626_15}
 |(u)_{B_R(x)}|
 \le\dashnorm u\|_{L_p(B_R(x))}
 \le\varphi(R)^{-1}\|u\|_{E_{p,\varphi;R}}.
\end{equation}
Combining \eqref{eq0612_2} and \eqref{eq0626_15} proves \eqref{eq0612_1}.
\end{proof}

\begin{corollary}\label{Cor0627_1}
Let $1\le p<\infty$, $R>0$, and let
$\varphi:(0,R]\to(0,\infty)$ be increasing with
$I^{(1)}_\varphi(R)<\infty$. For every $u\in E^2_{p,\varphi;R}$,
we have
\begin{equation}\label{eq0627_2}
 \|Du\|_{L_\infty(\bR^d)}
 \le N\left(
  \frac{\|u\|_{E_{p,\varphi;R}}}
       {I^{(1)}_\varphi(R)\varphi(R)^2}
  +I^{(1)}_\varphi(R)\|D^2u\|_{E_{p,\varphi;R}}\right),
\end{equation}
where $N=N(d,p)$.
\end{corollary}
\begin{proof}
By combining Lemmas \ref{lem_interpolation_whole} and \ref{lem0612_3}, for $\varepsilon>0$, we have
\[
\|Du\|_{L_\infty}\le N\left(
 \frac{\norm{Du}_{E_{p,\varphi;R}}}{\varphi(R)}
 + I^{(1)}_\varphi(R)\norm{D^2u}_{E_{p,\varphi;R}}\right)
\]
\[
\le N\left(
 \frac{\varepsilon\norm{D^2u}_{E_{p,\varphi;R}}}{\varphi(R)}+\frac{\varepsilon^{-1}\norm{u}_{E_{p,\varphi;R}}}{\varphi(R)}
 + I^{(1)}_\varphi(R)\norm{D^2u}_{E_{p,\varphi;R}}\right).
\]
By taking $\varepsilon=\varphi(R)I^{(1)}_\varphi(R)$, we finish the proof.
\end{proof}

A second-order estimate for the averages of $u$ allows us to bound $u$ under the
weaker condition $I^{(2)}_\varphi(R)<\infty$.

\begin{lemma}\label{lem0612_4}
Let $1\le p<\infty$, $R>0$, and let
$\varphi:(0,R]\to(0,\infty)$ be increasing with
$I^{(2)}_\varphi(R)<\infty$. For every $u\in E^2_{p,\varphi;R}$,
we have
\begin{equation}\label{eq0612_6}
 \|u\|_{L_\infty(\bR^d)}
 \le N\left(\frac{\|u\|_{E_{p,\varphi;R}}}{\varphi(R)}
       +I^{(2)}_\varphi(R)\|D^2u\|_{E_{p,\varphi;R}}\right),
\end{equation}
and, for almost every $x\in \bR^d$, we have
\begin{equation}\label{eq0612_7}
 |u(x)-(u)_{B_R(x)}|
 \le NI^{(2)}_\varphi(R)\|D^2u\|_{E_{p,\varphi;R}},
\end{equation}
where $N=N(d,p)$.
\end{lemma}
\begin{proof}
We first introduce the second-order Poincar\'e inequality. 
Let
\[
 \ell_{B_r(z)}(y)=(u)_{B_r(z)}+(y-z)\cdot(Du)_{B_r(z)}.
\]
Then, by Poincar\'e's inequality, we have
\begin{equation}\label{eq0612_8}
 \dashnorm u-\ell_{B_r(z)}\|_{L_p(B_r(z))}
 \le Nr\dashnorm Du-(Du)_{B_r(z)}\|_{L_p(B_r(z))}
 \le Nr^2\dashnorm D^2u\|_{L_p(B_r(z))}.
\end{equation}

Fix a Lebesgue point $x$ of $u$. Set $\rho_j=2^{-j}R$ and $B_j=B_{\rho_j}(x)$.
For each $j$, let
$\ell_j(y):=(u)_{B_j}+(y-x)\cdot(Du)_{B_j}$. Since both balls are centered at
$x$, we have $(\ell_j)_{B_{j+1}}=(u)_{B_j}$. From this, we have
\[
  |(u)_{B_{j+1}}-(u)_{B_j}|
  =|(u-\ell_j)_{B_{j+1}}|
  \le 2^{d/p}\left(\dashint_{B_j}|u-\ell_j|^p\right)^{1/p}.
\]
Applying \eqref{eq0612_8} to the above inequality, we obtain
\[
  |(u)_{B_{j+1}}-(u)_{B_j}|
  \le N\frac{\rho_j^2}{\varphi(\rho_j)}
  \norm{D^2u}_{E_{p,\varphi;R}}.
\]
Since $\varphi$ is increasing, for $r\in[\rho_{j+1},\rho_j]$, we have $\varphi(r)\le\varphi(\rho_j)$, which implies
\[
 \int_{\rho_{j+1}}^{\rho_j}\frac{r\,dr}{\varphi(r)}
 \ge\frac{\rho_j^2-\rho_{j+1}^2}{2\varphi(\rho_j)}
 =\frac38\frac{\rho_j^2}{\varphi(\rho_j)}.
\]
Using these bounds in \eqref{eq0612_3}, we obtain \eqref{eq0612_7}. By combining  \eqref{eq0626_15} and \eqref{eq0612_7}, we obtain \eqref{eq0612_6}.
\end{proof}

For $\varphi(\rho)=\rho^\beta$ with $1<\beta\le d/p$, the condition
$[\varphi]_{p,q,1}<\infty$ in the following lemma is equivalent to the boundedness of $\rho^{1-\beta(1-p/q)}$ on $(0,\infty)$, that is, to
$q=p\beta/(\beta-1)$, so that $s=p\beta$ and $\varphi(\rho)^{1-p/q}=\rho$.
In this case Krylov obtained~\eqref{eq0627_4} and~\eqref{eq0627_5}
in~\cite[Corollary~2.28 and Theorem~2.29]{KrylovEssentials}, respectively.
\begin{lemma}\label{interpolation bDu}
	Let $1<p<q<\infty$, $R>0$, and $1/s=1/p-1/q$. Assume that
	$\varphi\in\cG_p$ and $[\varphi]_{p,q,1}<\infty$.
	Let $b=(b^1,\ldots,b^d)$.
	
	If $u\in\dot E^2_{p,\varphi}$ and
	$b^i\in\dot E_{s,\varphi^{1-p/q}}$ for $i=1,\ldots,d$, then
	\begin{equation}\label{eq0627_4}
		\|b^iD_i u\|_{\dot E_{p,\varphi}}
		\le N\|b\|_{\dot E_{s,\varphi^{1-p/q}}}
		\|D^2u\|_{\dot E_{p,\varphi}}.
	\end{equation}
	
	If $v\in E^2_{p,\varphi;R}$ and
	$b^i\in E_{s,\varphi^{1-p/q};R}$ for $i=1,\ldots,d$, then
	\begin{equation}\label{eq0627_5}
		\|b^iD_i v\|_{E_{p,\varphi;R}}
		\le N\|b\|_{E_{s,\varphi^{1-p/q};R}}
		\left(\|D^2v\|_{E_{p,\varphi;R}}
		+R^{-2}\|v\|_{E_{p,\varphi;R}}\right).
	\end{equation}
	In both estimates, $N=N(d,p,q,[\varphi]_{p,q,1})$.
\end{lemma}
\begin{proof}
	For each positive integer $k$, let $B_k=B_k(0)$. Since
	$Du\in W^1_{1,\loc}(\bR^d)$, we apply \cite[Lemma~7.16]{GT}
	to each component of $Du$ on $B_k$ to obtain
	\[
	|Du(x)-(Du)_{B_k}|
	\le N(d)\int_{B_k}\frac{|D^2u(y)|}{|x-y|^{d-1}}\,dy
	\qquad\text{for a.e. }x\in B_k.
	\]
	By the definition of $[\varphi]_{p,q,1}$, we have
	$\varphi(k)^{1-p/q}\ge k/[\varphi]_{p,q,1}$, which implies
	\[	|(Du)_{B_k}|
		\le \left(\dashint_{B_k}|Du(y)|^p\,dy\right)^{1/p} 
		= \frac{1}{\varphi(k)}
		\left[\varphi(k)\left(\dashint_{B_k}|Du(y)|^p\,dy\right)^{1/p}\right] 
		\]
		\[
		\le \frac{\|Du\|_{\dot E_{p,\varphi}}}{\varphi(k)}\le \left(\frac{[\varphi]_{p,q,1}}{k}\right)^{q/(q-p)}
		\|Du\|_{\dot E_{p,\varphi}}.
	\]
	Letting $k\to\infty$ in the first inequality, we obtain
	\[
	|Du(x)|\le N I_1(|D^2u|)(x)
	\qquad\text{for a.e. }x\in\bR^d.
	\]

 By the Morrey estimate \eqref{eq0626_1} applied to $|D^2u|$ with $\gamma=1$, we have
\begin{equation}\label{eq0612_9}
 \|Du\|_{\dot E_{q,\varphi^{p/q}}}
 \le N\|D^2u\|_{\dot E_{p,\varphi}}.
\end{equation}
For $x\in \bR^d$ and $\rho\in (0,\infty)$, by using H\"older's inequality, we have
\[
 \begin{aligned}
 \varphi(\rho)\dashnorm b^iD_iu\|_{L_p(B_\rho(x))}
 &\le\big(\varphi(\rho)^{1-p/q}
                         \dashnorm b\|_{L_s(B_\rho(x))}\big)
       \big(\varphi(\rho)^{p/q}
                         \dashnorm Du\|_{L_q(B_\rho(x))}\big)\\
 &\le N\|b\|_{\dot E_{s,\varphi^{1-p/q}}}
                           \|D^2u\|_{\dot E_{p,\varphi}}.
 \end{aligned}
\]
By taking the supremum with respect to $x$ and $\rho$, we obtain \eqref{eq0627_4}.

To prove \eqref{eq0627_5}, we follow the same argument. For $x\in\bR^d$ and $0<\rho\le R$, by \eqref{eq0612_9}, we have
\[
 \varphi(\rho)\dashnorm b^iD_iv\|_{L_p(B_\rho(x))}
 \le \|b\|_{E_{s,\varphi^{1-p/q};R}}\|D(v\zeta)\|_{\dot E_{q,\varphi^{p/q}}}
\]
\[
\le N\|b\|_{E_{s,\varphi^{1-p/q};R}}\|D^2(v\zeta)\|_{\dot E_{p,\varphi}},\]
where $\zeta\in C_0^\infty(B_{2R}(x))$, $\zeta=1$ on $B_R(x)$, and
$|D^k\zeta|\le NR^{-k}$ for $k=0,1,2$. By the product rule and
Lemmas~\ref{lem_0804_1} and~\ref{lem0612_1}, we have $v\zeta\in\dot E^2_{p,\varphi}$ and
\[
 \|D^2(v\zeta)\|_{\dot E_{p,\varphi}}
 \le N\big(\|D^2v\|_{E_{p,\varphi;R}}+R^{-1}\|Dv\|_{E_{p,\varphi;R}}+R^{-2}\|v\|_{E_{p,\varphi;R}}\big).
\]
Applying Lemma~\ref{lem_interpolation_whole} with $\varepsilon=R$, we obtain
\begin{equation}\label{eq0612_10}
 \|D^2(v\zeta)\|_{\dot E_{p,\varphi}}
 \le N\big(\|D^2v\|_{E_{p,\varphi;R}}
                  +R^{-2}\|v\|_{E_{p,\varphi;R}}\big).
\end{equation}
Combining this and the above estimates, we finish the proof.
\end{proof}

The following lemma gives the corresponding estimates for the zeroth-order
term. Its proof follows the same argument as that of
Lemma~\ref{interpolation bDu}, using the estimate \eqref{eq0626_1} for $I_2$. We omit the details.
\begin{lemma}\label{interpolation cu}
	Let $1<p<q<\infty$, $R>0$, and $1/s=1/p-1/q$. Assume that
	$\varphi\in\cG_p$ and $[\varphi]_{p,q,2}<\infty$.
	
	If $u\in\dot E^2_{p,\varphi}$ and
	$c\in\dot E_{s,\varphi^{1-p/q}}$, then
	\begin{equation}\label{eq0628_12}
		\|cu\|_{\dot E_{p,\varphi}}
		\le N\|c\|_{\dot E_{s,\varphi^{1-p/q}}}
		\|D^2u\|_{\dot E_{p,\varphi}}.
	\end{equation}
	
	If $v\in E^2_{p,\varphi;R}$ and
	$c\in E_{s,\varphi^{1-p/q};R}$, then
	\begin{equation}\label{eq0628_13}
		\|cv\|_{E_{p,\varphi;R}}
		\le N\|c\|_{E_{s,\varphi^{1-p/q};R}}
		\left(\|D^2v\|_{E_{p,\varphi;R}}
		+R^{-2}\|v\|_{E_{p,\varphi;R}}\right).
	\end{equation}
	In both estimates, $N=N(d,p,q,[\varphi]_{p,q,2})$.
\end{lemma}

\section{Morrey--Sobolev estimates on
\texorpdfstring{$\bR^d$ and $\bR^d_+$}{the whole space and the half-space}}
In this section, we establish Morrey--Sobolev estimates when the leading
coefficients are measurable in $x_1$ and have small mean oscillation in
$x'$. We consider
\begin{equation}\label{eq1027_1}
 \lambda u-Lu=\lambda u-a^{ij}D_{ij}u-b^iD_i u-cu=f.
\end{equation}
Fix $1<p<\infty$ and $\rho_a,\rho_{b,c}\in(0,1]$. We write
$B'_\rho(x')=\{y'\in\bR^{d-1}:|y'-x'|<\rho\}$. The smallness
parameter $\theta$ below will be chosen in the estimates.

\begin{assumption}[$\theta$]\label{partial bmo}
Let $\theta\in(0,1)$. Assume that
\[
 a^\sharp_{x',\rho_a}
 :={\sup_{x\in\bR^d}\sup_{0<\rho\le\rho_a}}
   \dashint_{x_1-\rho}^{\,\,\,\,\, x_1+\rho}\dashint_{B'_\rho(x')}
   |a(s,y')-(a)_{B'_\rho(x')}(s)|\,dy'\,ds
 \le\theta,
\]
where
\[
 (a)_{B'_\rho(x')}(s)=\dashint_{B'_\rho(x')}a(s,y')\,dy'.
\]
\end{assumption}

We impose assumptions on $b$ and $c$.
\begin{assumption}\label{assume b,c}
There are constants $\varepsilon_{b,c},C_{b,c}\ge0$ such that, for every
$u\in E^2_{p,\varphi;\rho_{b,c}}$,
\begin{equation}\label{eq0920_1}
 \|b^iD_i u\|_{E_{p,\varphi;\rho_{b,c}}}
       +\|cu\|_{E_{p,\varphi;\rho_{b,c}}}
 \le\varepsilon_{b,c}\|D^2u\|_{E_{p,\varphi;\rho_{b,c}}}
             +C_{b,c}\|u\|_{E_{p,\varphi;\rho_{b,c}}}.
\end{equation}
The constant $\varepsilon_{b,c}$ is required to be sufficiently small
in the estimates below. No smallness is imposed on $C_{b,c}$.
\end{assumption}

We introduce concrete conditions on $b$ and $c$ satisfying the above assumption.
In Proposition~\ref{prop0920_1} below, we show that
these conditions imply Assumption~\ref{assume b,c} under the smallness
requirements stated there.

\begin{assumption}\label{assume b,c concrete}
The coefficients satisfy the condition below corresponding to the
gauge $\varphi$. All coefficient bounds appearing in that condition
are finite and nonnegative.
\begin{enumerate}[label=(\roman*)]
\item If $I^{(1)}_\varphi(\rho_{b,c})<\infty$, then
\[
 I^{(1)}_\varphi(\rho_{b,c})\|b\|_{E_{p,\varphi;\rho_{b,c}}}
 \le\mathfrak b, \quad 
 I^{(2)}_\varphi(\rho_{b,c})\|c\|_{E_{p,\varphi;\rho_{b,c}}}
 \le\mathfrak c.
\]

\item If $I^{(1)}_\varphi(\rho_{b,c})=\infty$ and
$I^{(2)}_\varphi(\rho_{b,c})<\infty$, there is $q_b\in(p,\infty)$
such that $[\varphi]_{p,q_b,1}<\infty$ and
\[
 \|b\|_{E_{p_b,\varphi^{1-p/q_b};\rho_{b,c}}}\le\check b, \quad
 I^{(2)}_\varphi(\rho_{b,c})\|c\|_{E_{p,\varphi;\rho_{b,c}}}
 \le\mathfrak c,
\]
where $1/p_b=1/p-1/q_b$.

\item If $I^{(2)}_\varphi(\rho_{b,c})=\infty$, there are
$q_b,q_c\in(p,\infty)$ such that
$[\varphi]_{p,q_b,1}+[\varphi]_{p,q_c,2}<\infty$ and
\[
 \|b\|_{E_{p_b,\varphi^{1-p/q_b};\rho_{b,c}}}\le\check b,
 \qquad
 \|c\|_{E_{p_c,\varphi^{1-p/q_c};\rho_{b,c}}}\le\check c,
\]
where $1/p_b=1/p-1/q_b$ and $1/p_c=1/p-1/q_c$.
\end{enumerate}
\end{assumption}
\begin{proposition}\label{prop0920_1}
Let $\varepsilon_{b,c}>0$. In the three cases of
Assumption~\ref{assume b,c concrete},
\eqref{eq0920_1} holds as follows.
\begin{enumerate}[label=(\roman*)]
	\item In case \textup{(i)}, for any $\mathfrak b,\mathfrak c\ge0$,
	one can take
	\[
	C_{b,c}
	=C_{b,c}(d,p,\varphi,\rho_{b,c},\varepsilon_{b,c},
	\mathfrak b,\mathfrak c).
	\]
	
	\item In case \textup{(ii)}, there exists a constant
	\[
	\check b
	=\check b(d,p,q_b,[\varphi]_{p,q_b,1},\varepsilon_{b,c})>0
	\]
	such that, if the bound on $b$ holds with this $\check b$, then
	for any $\mathfrak c\ge0$ one can take
	\[
	C_{b,c}
	=C_{b,c}(d,p,\varphi,\rho_{b,c},\varepsilon_{b,c},\mathfrak c).
	\]
	
	\item In case \textup{(iii)}, there exist constants
	\[
	\check b
	=\check b(d,p,q_b,[\varphi]_{p,q_b,1},\varepsilon_{b,c})>0,
	\qquad
	\check c
	=\check c(d,p,q_c,[\varphi]_{p,q_c,2},\varepsilon_{b,c})>0
	\]
	such that, if the bounds on $b$ and $c$ hold with these constants,
	then one can take
	\[
	C_{b,c}=C_{b,c}(\rho_{b,c},\varepsilon_{b,c})
	=\varepsilon_{b,c}\rho_{b,c}^{-2}.
	\]
\end{enumerate}
\end{proposition}
\begin{proof}
First, we consider case \textup{(i)}. For $0<s\le\rho_{b,c}$, we estimate $Du$ and $u$ in $L_\infty$ with $R=s$ and bound the resulting Morrey norms by those at radius $\rho_{b,c}$. By Corollary~\ref{Cor0627_1},
\begin{equation}\label{eq0920_2}
 \begin{split}
 \|b^iD_i u\|_{E_{p,\varphi;\rho_{b,c}}}
 &\le\|b\|_{E_{p,\varphi;\rho_{b,c}}}\|Du\|_{L_\infty}\\
 &\le N\mathfrak b\frac{I^{(1)}_\varphi(s)}
                              {I^{(1)}_\varphi(\rho_{b,c})}
                            \|D^2u\|_{E_{p,\varphi;\rho_{b,c}}}
 +\frac{N\mathfrak b}
 {I^{(1)}_\varphi(\rho_{b,c})I^{(1)}_\varphi(s)\varphi(s)^2}
                              \|u\|_{E_{p,\varphi;\rho_{b,c}}}.
 \end{split}
\end{equation}
Similarly, by~the second-order $L_\infty$ estimate~\eqref{eq0612_6}~with $R=s$,
\begin{equation}\label{eq0920_3}
 \begin{split}
 \|cu\|_{E_{p,\varphi;\rho_{b,c}}}
 &\le\|c\|_{E_{p,\varphi;\rho_{b,c}}}\|u\|_{L_\infty}\\
 &\le N\mathfrak c\frac{I^{(2)}_\varphi(s)}
                              {I^{(2)}_\varphi(\rho_{b,c})}
                            \|D^2u\|_{E_{p,\varphi;\rho_{b,c}}}
 +\frac{N\mathfrak c}
                 {I^{(2)}_\varphi(\rho_{b,c})\varphi(s)}
                              \|u\|_{E_{p,\varphi;\rho_{b,c}}}.
 \end{split}
\end{equation}
Here $N=N(d,p)$. Since both ratios tend to zero as $s\downarrow0$, we choose $s\in(0,\rho_{b,c})$ so that
\begin{equation}\label{eq0712_9}
 N\mathfrak b\frac{I^{(1)}_\varphi(s)}{I^{(1)}_\varphi(\rho_{b,c})}
 +N\mathfrak c\frac{I^{(2)}_\varphi(s)}{I^{(2)}_\varphi(\rho_{b,c})}
 \le\varepsilon_{b,c}.
\end{equation}
Since $\varphi$ is increasing, it follows that
\[
 I^{(1)}_\varphi(s)\varphi(s)
 =\int_0^s\frac{\varphi(s)}{\varphi(r)}\,dr\ge s,
 \qquad
 I^{(2)}_\varphi(s)\varphi(s)
 =\int_0^s\frac{r\varphi(s)}{\varphi(r)}\,dr\ge\frac{s^2}{2}.
\]
Hence, by \eqref{eq0920_2} and \eqref{eq0920_3}, we obtain \eqref{eq0920_1} with
\[
 C_{b,c}=Ns^{-2}(\mathfrak b+\mathfrak c).
\]

Next, consider case \textup{(ii)}. By the product estimate~\eqref{eq0627_5} for $b^iD_i u$ with $q=q_b$ and $R=\rho_{b,c}$, we have
\[
 \|b^iD_i u\|_{E_{p,\varphi;\rho_{b,c}}}
 \le N\check b\big(\|D^2u\|_{E_{p,\varphi;\rho_{b,c}}}
            +\rho_{b,c}^{-2}\|u\|_{E_{p,\varphi;\rho_{b,c}}}\big).
\]
The term $cu$ satisfies \eqref{eq0920_3}. We take $\check b$ such that $N\check b\le\varepsilon_{b,c}/2$ and then choose $s\in(0,\rho_{b,c})$ so that
\begin{equation}\label{eq0712_20}
 N\mathfrak c\frac{I^{(2)}_\varphi(s)}{I^{(2)}_\varphi(\rho_{b,c})}
 \le\varepsilon_{b,c}/2.
\end{equation}
As in case \textup{(i)}, this yields \eqref{eq0920_1} with
\[
 C_{b,c}=N\check b\rho_{b,c}^{-2}+N\mathfrak c s^{-2}.
\]

Finally, in case \textup{(iii)}, by~\eqref{eq0627_5} for $b^iD_i u$ with $q=q_b$ and~\eqref{eq0628_13} for $cu$ with $q=q_c$, both with $R=\rho_{b,c}$, we have
\[
 \|b^iD_i u\|_{E_{p,\varphi;\rho_{b,c}}}
                  +\|cu\|_{E_{p,\varphi;\rho_{b,c}}}
 \le (N_b\check b+N_c\check c)
  \big(\|D^2u\|_{E_{p,\varphi;\rho_{b,c}}}
               +\rho_{b,c}^{-2}\|u\|_{E_{p,\varphi;\rho_{b,c}}}\big).
\]
Here $N_b$ and $N_c$ are the respective constants in
these two estimates.
Taking $N_b\check b\le\varepsilon_{b,c}/2$ and
$N_c\check c\le\varepsilon_{b,c}/2$ proves \eqref{eq0920_1} with
$C_{b,c}=\varepsilon_{b,c}\rho_{b,c}^{-2}$.
\end{proof}

\begin{remark}
	In cases \textup{(i)} and \textup{(ii)} of
	Proposition~\ref{prop0920_1}, the dependence of
	$C_{b,c}$ on $\rho_{b,c}$ can be made explicit if
	$s=\varepsilon\rho_{b,c}$ in \eqref{eq0712_9} and \eqref{eq0712_20},
	respectively, can be chosen
	with $\varepsilon$ independent of
	$\rho_{b,c}$. In that case, one may take $C_{b,c}=N\rho_{b,c}^{-2}$
	with $N$ independent of $\rho_{b,c}$.
	
	For example, let $\varphi(r)=r^\beta$. For $0<\beta<1$,
	 we have
	\[
	I^{(1)}_\varphi(r)=\frac{r^{1-\beta}}{1-\beta},
	\qquad
	\frac{I^{(1)}_\varphi(\varepsilon\rho_{b,c})}
	{I^{(1)}_\varphi(\rho_{b,c})}
	=\varepsilon^{1-\beta},
	\]
	and for $0<\beta<2$,
	we have
	\[
	I^{(2)}_\varphi(r)=\frac{r^{2-\beta}}{2-\beta},
	\qquad
	\frac{I^{(2)}_\varphi(\varepsilon\rho_{b,c})}
	{I^{(2)}_\varphi(\rho_{b,c})}
	=\varepsilon^{2-\beta}.
	\]
	Thus the constants in the proposition can be chosen as follows.
	\begin{enumerate}[label=(\roman*)]
		\item In case \textup{(i)}, $\beta<1$. The left-hand side of
		\eqref{eq0712_9} is
		\[
		N(d,p)\bigl(\mathfrak b\,\varepsilon^{1-\beta}
		+\mathfrak c\,\varepsilon^{2-\beta}\bigr).
		\]
		Hence one may take
		\[
		C_{b,c}
		=N(d,p,\beta,\varepsilon_{b,c},\mathfrak b,\mathfrak c)
		\rho_{b,c}^{-2}.
		\]
		
		\item In case \textup{(ii)}, $1<\beta<2$. Once $\check b$ is chosen
		as in the proposition, it suffices in \eqref{eq0712_20} to choose
		$\varepsilon$ so that
		\[
		N(d,p)\mathfrak c\,\varepsilon^{2-\beta}
		\le \varepsilon_{b,c}/2.
		\]
		Hence one may take
		\[
		C_{b,c}
		=N(d,p,\beta,\varepsilon_{b,c},\mathfrak c)\rho_{b,c}^{-2}.
		\]		
	\end{enumerate}
\end{remark}

We introduce a weighted estimate given in \cite{DongKim2018} to get the generalized Morrey estimates.
For $1<p<\infty$ and a positive locally integrable weight $\omega$, write
\begin{equation}\label{eq0920_4}
	[\omega]_{A_p}
	=\sup_{x\in\bR^d,\,r>0}
	\left(\dashint_{B_r(x)}\omega\right)
	\left(\dashint_{B_r(x)}\omega^{-1/(p-1)}\right)^{p-1}.
\end{equation}
We write $\omega\in A_p$ if $[\omega]_{A_p}<\infty$. We take $L_{p,\omega}=L_p(\omega\,dx)$ and $W^2_{p,\omega}=\{u:D^\alpha u\in L_{p,\omega},\ |\alpha|\le2\}$.

\begin{lemma}\label{lem1028_1}
	Let $1<p<\infty$, $[\omega]_{A_p}\le K_0$, and $L=a^{ij}D_{ij}$ with symmetric elliptic matrix $a$. There are positive constants $\theta$, $N$, and $N_1$ depending only on $d,\delta,p,K_0$ such that, under Assumption~\ref{partial bmo}, for $\lambda\ge\lambda_0=N_1\rho_a^{-2}$ and $u\in W^2_{p,\omega}$,
	\begin{equation}\label{eq0920_5}
		\|D^2u,\sqrt\lambda Du,\lambda u\|_{L_{p,\omega}}
		\le N\|(\lambda-L)u\|_{L_{p,\omega}}.
	\end{equation}
	Moreover, for every $f\in L_{p,\omega}$ and $\lambda>\lambda_0$,
	there is a unique $u\in W^2_{p,\omega}$ satisfying  $(\lambda-L)u=f$ in $\bR^d$.
\end{lemma}

By using the weighted $L_p$-estimate in Lemma~\ref{lem1028_1}, we obtain Morrey--Sobolev estimates for the case $b^i=c=0$.
The idea is to apply the weighted estimate with the weights
$\min\{1,(r/|y-x|)^\alpha\}$. Krylov uses the same weights for power
gauges to pass from $A_p$-weighted to Morrey estimates;
see~\cite[proof of Theorem~3.18]{KrylovEssentials}.


\begin{lemma}\label{lem0628_1}
Let $1<p<\infty$, $R>0$, and $\varphi\in\cG_p$ with
$[\varphi]_{\CZ}<\infty$. Let $L=a^{ij}D_{ij}$. There are positive constants
\[
 \theta=\theta(d,\delta,p,\varphi),\quad N=N(d,\delta,p,\varphi),\quad \lambda_0=\lambda_0(d,\delta,p,\varphi,\rho_a)\ge1
\] such that under Assumption~\ref{partial bmo} the following hold.
For $\lambda\ge\lambda_0$ and $u\in\dot E^2_{p,\varphi}$, we have
\begin{equation}\label{eq0627_7}
 \|D^2u,\sqrt\lambda Du,\lambda u\|_{\dot E_{p,\varphi}}
 \le N\|(\lambda-L)u\|_{\dot E_{p,\varphi}}.
\end{equation}
For $\lambda\ge\max\{\lambda_0,NR^{-2}\}$ and
$u\in E^2_{p,\varphi;R}$, we have
\begin{equation}\label{eq0627_8}
 \|D^2u,\sqrt\lambda Du,\lambda u\|_{E_{p,\varphi;R}}
 \le N\|(\lambda-L)u\|_{E_{p,\varphi;R}}.
\end{equation}
Moreover, if $\lambda>\lambda_0$, for every $f\in\dot E_{p,\varphi}$
there is a unique $u\in\dot E^2_{p,\varphi}$ satisfying $(\lambda-L)u=f$ in $\bR^d$. If
$\lambda>\max\{\lambda_0,NR^{-2}\}$, the corresponding assertion
holds in $E_{p,\varphi;R}$ and $E^2_{p,\varphi;R}$. 
\end{lemma}
\begin{proof}
Put $f=(\lambda-L)u$.
By \eqref{eq1204_1}, we choose $\varepsilon>0$ and
$N_0$ depending only on $[\varphi]_{\CZ}$ such that
\begin{equation}\label{eq0626_3}
 \frac{\varphi(r)}{\varphi(t)}
 \le N_0\left(\frac{r}{t}\right)^\varepsilon\qquad(0<r\le t).
\end{equation}
Choose $\alpha\in(d/2,d)$ depending only on $d,p,\varepsilon$ such that
$\alpha>d-p\varepsilon$. For $x\in\bR^d$ and $r>0$, set
\[
 \omega_{r,x}(y)=
 \begin{cases}
  1, & |y-x|\le r,\\
  (r/|y-x|)^\alpha, & |y-x|>r.
 \end{cases}
\]
By using the scale and translation invariance of $A_p$-weights, we have
\[
 [\omega_{r,x}]_{A_p}=[\omega_{1,0}]_{A_p}\le N(d,\alpha).
\]

For any $g\in\dot E_{p,\varphi}$, integration in the radial variable yields
\[
 \int_{\bR^d}|g(y)|^p\omega_{r,x}(y)\,dy
 =\alpha r^\alpha\int_r^\infty t^{-\alpha-1}
                 \int_{B_t(x)}|g(y)|^p\,dy\,dt .
\]
Splitting the integral at $2^jr$, $j=0,1,\ldots$, and using~\eqref{eq0626_3}, we obtain
\begin{equation}\label{eq0920_6}
 \begin{split}
 \int_{\bR^d}|g(y)|^p\omega_{r,x}(y)\,dy
 &\le\sum_{j=0}^\infty2^{-j\alpha}
                           \int_{B_{2^{j+1}r}(x)}|g|^p\\
 &\le\frac{|B_r|}{\varphi(r)^p}\|g\|_{\dot E_{p,\varphi}}^p
  \left[2^dN_0^p\sum_{j=0}^\infty
                          2^{j(d-\alpha-p\varepsilon)}\right]
 \le\frac{N|B_r|}{\varphi(r)^p}\|g\|_{\dot E_{p,\varphi}}^p.
 \end{split}
\end{equation}
Thus $u\in W^2_{p,\omega_{r,x}}$ and $f\in L_{p,\omega_{r,x}}$. Since $\omega_{r,x}=1$ on $B_r(x)$, by Lemma~\ref{lem1028_1} with $K_0=N(d,\alpha)$ and~\eqref{eq0920_6}, we have
\[
 \begin{aligned}
 &\varphi(r)\big(
 \dashnorm D^2u\|_{L_p(B_r(x))}
 +\sqrt\lambda\dashnorm Du\|_{L_p(B_r(x))}
 +\lambda\dashnorm u\|_{L_p(B_r(x))}\big)\\
 &\qquad\le\frac{N\varphi(r)}{|B_r|^{1/p}}
                     \|f\|_{L_{p,\omega_{r,x}}}
 \le N\|f\|_{\dot E_{p,\varphi}}.
 \end{aligned}
\]
Taking the supremum over $x$ and $r$ proves~\eqref{eq0627_7}. We remark that~\eqref{eq0627_7} also holds for $u\in W_p^2$ with $f\in\dot E_{p,\varphi}$ from $W_p^2\subset W_{p,\omega_{r,x}}^2$.

Next, we show~\eqref{eq0627_8}. Fix $x\in\bR^d$ and take $\zeta\in C_0^\infty(B_{2R}(x))$ such that $\zeta=1$ on $B_R(x)$ and $|D^k\zeta|\le NR^{-k}$ for $k=0,1,2$. By Lemma~\ref{lem_0804_1} applied to $u\zeta$ and its derivatives on $B_{2R}(x)$ and Lemma~\ref{lem0612_1} to pass from $2R$ to $R$, we see that $u\zeta\in\dot E^2_{p,\varphi}$ and
\[
 \|(\lambda-L)(u\zeta)\|_{\dot E_{p,\varphi}}
 \le N\big(\|f\|_{E_{p,\varphi;R}}
       +R^{-1}\|Du\|_{E_{p,\varphi;R}}
       +R^{-2}\|u\|_{E_{p,\varphi;R}}\big).
\]
By~\eqref{eq0627_7}, taking the supremum over $0<\rho\le R$ and $x\in\bR^d$, we obtain
\[
 \|D^2u,\sqrt\lambda Du,\lambda u\|_{E_{p,\varphi;R}}
 \le N\|f\|_{E_{p,\varphi;R}}
 +NR^{-1}\|Du\|_{E_{p,\varphi;R}}
       +NR^{-2}\|u\|_{E_{p,\varphi;R}}.
\]
Taking $\lambda\ge\max\{\lambda_0,4N^2R^{-2},2NR^{-2}\}$, we absorb the last two terms~and obtain~\eqref{eq0627_8}.

By the method of continuity, it suffices to prove solvability for $\lambda-\Delta$.
Let $f\in\dot E_{p,\varphi}$ and $f_n=fI_{B_n}\in L_p$. By Lemma~\ref{lem1028_1} with $\omega=1$, there is a solution $u_n\in W_p^2$ of  $(\lambda-\Delta)u_n=f_n$. Then, by{}
the $W_p^2$ version of~\eqref{eq0627_7}{} proved above, we have
\[
 \|D^2u_n,\sqrt\lambda Du_n,\lambda u_n\|_{\dot E_{p,\varphi}}
 \le N\|f\|_{\dot E_{p,\varphi}}.
\]
The functions $u_n$ are bounded in $W_p^2(B)$ for every ball $B$. Hence there is a subsequence $u_{n_k}$ converging weakly to $u$ in $W_p^2(B)$ for every ball $B$. Since $f_n=f$ on $B_n$, we have  $(\lambda-\Delta)u=f$.

By weak lower semicontinuity on each ball
\[
 \|D^2u,\sqrt\lambda Du,\lambda u\|_{\dot E_{p,\varphi}}
 \le N\|f\|_{\dot E_{p,\varphi}},
\]
which implies $u\in \dot E_{p,\varphi}^2$. 

For $f\in E_{p,\varphi;R}$, we have $f_n\in\dot E_{p,\varphi}$.
Thus $u_n\in\dot E^2_{p,\varphi}$ by{} the same $W_p^2$ version of~\eqref{eq0627_7}. Using~\eqref{eq0627_8}, we derive
\[
 \|D^2u_n,\sqrt\lambda Du_n,\lambda u_n\|_{E_{p,\varphi;R}}
 \le N\|f_n\|_{E_{p,\varphi;R}}\le N\|f\|_{E_{p,\varphi;R}}.
\]
Passing to a weak limit on balls, we obtain the required solution in $E^2_{p,\varphi;R}$.
\end{proof}

We now use the form bound in Assumption~\ref{assume b,c} to include $b^iD_i u$ and
$cu$ in the whole-space estimate.

\begin{theorem}\label{thm1028_1}
Let $1<p<\infty$, $\varphi\in\cG_p$ with $[\varphi]_{\CZ}<\infty$,
and let $L$ be the operator in~\eqref{eq1027_1}. There are positive constants
\[
 \theta=\theta(d,\delta,p,\varphi),\quad
 \varepsilon_{b,c}=\varepsilon_{b,c}(d,\delta,p,\varphi),\quad
 N=N(d,\delta,p,\varphi),
 \]
 \[
 \lambda_0=\lambda_0(d,\delta,p,\varphi,\rho_a,\rho_{b,c},C_{b,c})\ge1
\] such that under Assumptions~\ref{partial bmo} and~\ref{assume b,c} with $\theta$ and $\varepsilon_{b,c}$, for $\lambda\ge\lambda_0$
and $u\in E^2_{p,\varphi;\rho_{b,c}}$, we have
\begin{equation}\label{eq1028_1}
 \|D^2u,\sqrt\lambda Du,\lambda u\|_{E_{p,\varphi;\rho_{b,c}}}
 \le N\|(\lambda-L)u\|_{E_{p,\varphi;\rho_{b,c}}}.
\end{equation}
Moreover, for $\lambda>\lambda_0$ and $f\in E_{p,\varphi;\rho_{b,c}}$,
there is a unique $u\in E^2_{p,\varphi;\rho_{b,c}}$ satisfying   $(\lambda-L)u=f$ in $\bR^d$.
\end{theorem}
\begin{proof}
Put $f=(\lambda-L)u$.
We apply \eqref{eq0627_8} with $R=\rho_{b,c}$ to
\[
 \lambda u-a^{ij}D_{ij}u=f+b^iD_i u+cu.
\]
By Assumption~\ref{assume b,c}, for sufficiently large $\lambda$, we have
\[
 \|D^2u,\sqrt\lambda Du,\lambda u\|_{E_{p,\varphi;\rho_{b,c}}}
 \le N_1\|f+b^iD_i u+cu\|_{E_{p,\varphi;\rho_{b,c}}}
 \]
 \[
 \le N_1\|f\|_{E_{p,\varphi;\rho_{b,c}}}+N_1\|b^iD_i u\|_{E_{p,\varphi;\rho_{b,c}}}
 +N_1\|cu\|_{E_{p,\varphi;\rho_{b,c}}}\]
  \[
 \le N_1\|f\|_{E_{p,\varphi;\rho_{b,c}}}+ N_1\varepsilon_{b,c}\|D^2u\|_{E_{p,\varphi;\rho_{b,c}}}
       +N_1C_{b,c}\|u\|_{E_{p,\varphi;\rho_{b,c}}},
 \]
where $N_1=N_1(d,\delta,p,\varphi)$. We choose $\varepsilon_{b,c}$ so that $N_1\varepsilon_{b,c}\le1/4$. Next, we increase $\lambda_0$ so that $N_1C_{b,c}\lambda^{-1}\le1/4$ whenever $\lambda\ge\lambda_0$. Then the last two terms are absorbed into the left-hand side. This proves~\eqref{eq1028_1}.

For $\lambda>\lambda_0$, the solvability follows from Lemma~\ref{lem0628_1} by the method of continuity. 
\end{proof}

For a function $u$ on $\bR^d_+$, let $\bar u$ denote its odd extension
across $x_1=0$. The following lemma characterizes the spaces
$\EO^{k}_{p,\varphi;r}(\bR^d_+)$ in terms of this extension.
The proof follows Krylov's argument for Sobolev spaces
in \cite[Chapter~8]{Krylov2008}, and we omit it.
\begin{lemma}\label{lem0920_1}
Let $k=1,2$, $1<p<\infty$, $r>0$, and let $\varphi$ be a positive
function on $(0,\infty)$. Then
\begin{equation}\label{eq0920_7}
 u\in \EO^{k}_{p,\varphi;r}(\bR^d_+)
 \quad\Longleftrightarrow\quad
 \bar u\in E^k_{p,\varphi;r}(\bR^d).
\end{equation}
Moreover,
\begin{equation}\label{eq0920_8}
 \|u\|_{E^k_{p,\varphi;r}(\bR^d_+)}
 \le\|\bar u\|_{E^k_{p,\varphi;r}}
 \le2\|u\|_{E^k_{p,\varphi;r}(\bR^d_+)}.
\end{equation}
\end{lemma}
\begin{assumption}\label{assume b,c half}
There are constants $\varepsilon_{b,c},C_{b,c}\ge0$ such that, for
every $u\in \EO^{2}_{p,\varphi;\rho_{b,c}}(\bR^d_+)$,
\[\|b^iD_i u\|_{E_{p,\varphi;\rho_{b,c}}(\bR^d_+)}
       +\|cu\|_{E_{p,\varphi;\rho_{b,c}}(\bR^d_+)}\le\varepsilon_{b,c}
                 \|D^2u\|_{E_{p,\varphi;\rho_{b,c}}(\bR^d_+)}
       +C_{b,c}\|u\|_{E_{p,\varphi;\rho_{b,c}}(\bR^d_+)}.
\]
\end{assumption}\begin{remark}
The half-space form bound allows coefficients which fail the whole-space
form bound. For example, fix $\varepsilon>0$ and let
\[
c=b^1=0,\qquad b^i(x)=\varepsilon x_1^{-1}I_{\{x_1>0\}},
\quad i=2,\ldots,d.
\]
For $u\in \EO^{2}_{p,\varphi;\rho_{b,c}}(\bR^d_+)$ and $i>1$,
$D_i u$ has zero trace on $x_1=0$. Hence, for almost every $y\in\bR^d_+$,
\[
\frac{D_i u(y)}{y_1}=\int_0^1 D_{1i}u(ty_1,y')\,dt .
\]
For $0<t<1$ and $y\in B_s(x)\cap\bR^d_+$, we have
\[
|(ty_1, y')-(tx_1, x')|\le |y-x|<s .
\]
By Minkowski's inequality and a change of variables,
\[
\left\|\frac{D_i u}{x_1}\right\|_{E_{p,\varphi;\rho_{b,c}}(\bR^d_+)}
\le \left(\int_0^1 t^{-1/p}\,dt\right)
\|D_{1i}u\|_{E_{p,\varphi;\rho_{b,c}}(\bR^d_+)}.
\]
Since $\int_0^1t^{-1/p}\,dt=p/(p-1)$, summing over $i$ proves
Assumption~\ref{assume b,c half} with
$\varepsilon_{b,c}=N(d,p)\varepsilon$ and $C_{b,c}=0$.
On the other hand, take $u\in C_0^\infty(\bR^d)$ equal to $x_2$ on
$B_r$ for some $r>0$. Then $b^iD_i u=\varepsilon/x_1$ on
$B_r\cap\bR^d_+$, and
\[
\int_{B_r\cap\bR^d_+}|b^iD_i u|^p\,dx
\ge N\varepsilon^p r^{d-1}\int_0^{r/2}t^{-p}\,dt=\infty.
\]
Hence these coefficients do not satisfy
Assumption~\ref{assume b,c}.
\end{remark}

For the Dirichlet problem on $\bR^d_+$, we use odd extension for the equation with
$b=c=0$ and Assumption~\ref{assume b,c half} to estimate $b^iD_i u$ and $cu$.
On $\bR^d_+$ the supremum in Assumption~\ref{partial bmo} is taken
over $x_1\ge\rho$.

\begin{theorem}\label{thm1028_3}
Let $1<p<\infty$, $\varphi\in\cG_p$ with $[\varphi]_{\CZ}<\infty$,
and let $L$ be the operator in~\eqref{eq1027_1} on $\bR^d_+$.
There are positive constants \[
 \theta=\theta(d,\delta,p,\varphi),\quad
 \varepsilon_{b,c}=\varepsilon_{b,c}(d,\delta,p,\varphi), \quad 
 N=N(d,\delta,p,\varphi),
 \]
 \[
 \lambda_0=\lambda_0(d,\delta,p,\varphi,\rho_a,\rho_{b,c},C_{b,c})\ge1
\]
such that under Assumption~\ref{partial bmo} and Assumption~\ref{assume b,c half},  for $\lambda\ge\lambda_0$ and
$u\in \EO^{2}_{p,\varphi;\rho_{b,c}}(\bR^d_+)$, we have
\begin{equation}\label{eq1028-half}
 \|D^2u,\sqrt\lambda Du,\lambda u\|_{E_{p,\varphi;\rho_{b,c}}(\bR^d_+)}
 \le N\|(\lambda-L)u\|_{E_{p,\varphi;\rho_{b,c}}(\bR^d_+)}.
\end{equation}
Moreover, for $\lambda>\lambda_0$ and
$f\in E_{p,\varphi;\rho_{b,c}}(\bR^d_+)$, there is a unique solution
$ u\in \EO^{2}_{p,\varphi;\rho_{b,c}}(\bR^d_+)$ to  $(\lambda-L)u=f$ in $\bR^d_+$.
\end{theorem}
\begin{proof}
First let $b=c=0$. The standard odd
extension argument, together with Lemmas~\ref{lem0628_1}
and~\ref{lem0920_1}, yields unique solvability in
$\EO^{2}_{p,\varphi;\rho_{b,c}}(\bR^d_+)$ and the estimate
\[
 \|D^2u,\sqrt\lambda Du,\lambda u\|_{E_{p,\varphi;\rho_{b,c}}(\bR^d_+)}
 \le N_1\|f\|_{E_{p,\varphi;\rho_{b,c}}(\bR^d_+)}
\]
for sufficiently large $\lambda$.
Here, $N_1=N_1(d,\delta,p,\varphi)$.

For general $b,c$, we choose $\varepsilon_{b,c}$ so that
$N_1\varepsilon_{b,c}\le1/4$ and take large $\lambda$.
 By Assumption~\ref{assume b,c half}, absorption as in the proof of Theorem~\ref{thm1028_1} proves~\eqref{eq1028-half} and by the method of continuity, we obtain the solvability. This finishes the proof.
\end{proof}

\section{Morrey--Sobolev estimates on bounded domains}
Let $\Omega$ be a bounded Lipschitz domain. Throughout this section, let
$1<p<\infty$, $\rho_a,\rho_{b,c}\in(0,1]$, and $\varphi\in\cG_p$ with $[\varphi]_{\CZ}<\infty$,
unless a different range of exponents is specified. For $z\in\partial\Omega$
and $R>0$, set
\[
 \Omega_R(z)=\Omega\cap B_R(z),\qquad
 \Gamma_R(z)=\partial\Omega\cap B_R(z).
\]
Choose $\rho_0>0$ and, for each $z\in\partial\Omega$, a change of variables
\[
 \psi^z\in C^\infty(B_{\rho_0}(z)\setminus\Gamma_{\rho_0}(z))
                 \cap C^{0,1}(B_{\rho_0}(z)),
\]
and write
\[
 D^z=\psi^z(B_{\rho_0}(z)),\qquad
 D_+^z=D^z\cap\bR^d_+,\qquad \phi^z=(\psi^z)^{-1}.
\]
We use the local construction of the regularized distance{} in
\cite[Lemma~1.1 and Section~2]{Lieberman1985}
with a smooth mollifier.
These maps are bi-Lipschitz and satisfy
\[
 \psi^z(\Omega_{\rho_0}(z))=D_+^z,\qquad
 \psi^z(\Gamma_{\rho_0}(z))=D^z\cap\{y_1=0\},
\]
and
\begin{equation}\label{eq0710_1}
 \|\psi^z\|_{C^{0,1}(B_{\rho_0}(z))}
       +\|\phi^z\|_{C^{0,1}(D^z)}\le K_\Omega,
 \qquad K_\Omega\ge1.
\end{equation}

We impose the following assumptions on $a$, $\partial\Omega$, $b$, and $c$.
Unlike in Assumption~\ref{partial bmo}, the mean oscillation of $a$ is taken
with respect to all the variables.

\begin{assumption}\label{assumption 12.12.3}
We have
\begin{equation}\label{6.3.1}
 a^\sharp_{\rho_a}
 =\sup_{x\in\bR^d,\,0<r\le\rho_a}
        \dashint_{B_r(x)}|a(y)-(a)_{B_r(x)}|\,dy\le\theta.
\end{equation}
\end{assumption}

\begin{assumption}\label{assump1127_1}
There are constants $0<\varepsilon_\Omega\le1$ and $C_\Omega\ge1$
such that, for every $z\in\partial\Omega$ and every
$h\in E^1_{p,\varphi;\rho_0}(\Omega_{\rho_0}(z))$ whose support is away from
$\partial B_{\rho_0}(z)$,
\begin{equation}\label{eq1127_1}
 \big\||D^2\psi^z|h\big\|_{E_{p,\varphi;\rho_0}(\Omega_{\rho_0}(z))}
 \le\varepsilon_\Omega
             \|Dh\|_{E_{p,\varphi;\rho_0}(\Omega_{\rho_0}(z))}
 +C_\Omega\|h\|_{E_{p,\varphi;\rho_0}(\Omega_{\rho_0}(z))}.
\end{equation}
\end{assumption}

\begin{assumption}\label{assume b,c domain}
There are constants $\varepsilon_{b,c},C_{b,c}\ge0$ such that, for
every $u\in \EO^{2}_{p,\varphi;\rho_{b,c}}(\Omega)$,
\[\|b^iD_i u\|_{E_{p,\varphi;\rho_{b,c}}(\Omega)}
       +\|cu\|_{E_{p,\varphi;\rho_{b,c}}(\Omega)}
 \le\varepsilon_{b,c}
                  \|D^2u\|_{E_{p,\varphi;\rho_{b,c}}(\Omega)}
          +C_{b,c}\|u\|_{E_{p,\varphi;\rho_{b,c}}(\Omega)}.
\]
\end{assumption}

\begin{remark}	If $\Omega$ is a bounded $C^{1,\alpha}$ domain, $p(1-\alpha)<1$, and
	\[
	\frac{\varphi(s)}{\varphi(t)}
	\le K_\varphi\left(\frac{s}{t}\right)^\kappa,
	\qquad 0<s\le t<\infty,
	\]
	for some $\kappa\ge1-\alpha$ and $K_\varphi\ge1$, then for any
	$\varepsilon_\Omega\in(0,1]$ there exists $C_\Omega\ge1$ such that
	Assumption~\ref{assump1127_1} holds. See Lemma~\ref{lem1226_2}.
\end{remark}

We now use the whole-space and half-space estimates to solve the Dirichlet problem on
$\Omega$ for large $\lambda$.

\begin{theorem}\label{thm_domain}
Let $1<p<\infty$, $\varphi\in\cG_p$ with $[\varphi]_{\CZ}<\infty$,
and let $Lu=a^{ij}D_{ij}u+b^iD_i u+cu$ in $\Omega$.
There exist positive constants
\[
 \theta=\theta(d,\delta,p,\varphi,K_\Omega),\quad
 \varepsilon_{b,c}=\varepsilon_{b,c}(d,\delta,p,\varphi,K_\Omega,\rho_0,\operatorname{diam}(\Omega)),
 \]
 \[
 \varepsilon_\Omega=\varepsilon_\Omega(d,\delta,p,\varphi,K_\Omega,\rho_0,\operatorname{diam}(\Omega)),\quad
 N=N(d,\delta,p,\varphi,K_\Omega,\rho_0,\operatorname{diam}(\Omega)),\]
 \[
 \lambda_1=\lambda_1(d,\delta,p,\varphi,\rho_a,\rho_{b,c},C_{b,c},C_\Omega,
 K_\Omega,\rho_0,\operatorname{diam}(\Omega))\ge1,
\]
such that under Assumptions~\ref{assumption 12.12.3},
\ref{assump1127_1}, and~\ref{assume b,c domain}, 
 for $\lambda\ge\lambda_1$ and
$u\in \EO^{2}_{p,\varphi;\rho_{b,c}}(\Omega)$, we have
\begin{equation}\label{eq0712_1}
 \|D^2u,\sqrt\lambda Du,\lambda u\|_{E_{p,\varphi;\rho_{b,c}}(\Omega)}
 \le N\|(\lambda-L)u\|_{E_{p,\varphi;\rho_{b,c}}(\Omega)}.
\end{equation}
Moreover, for $\lambda>\lambda_1$ and
$f\in E_{p,\varphi;\rho_{b,c}}(\Omega)$, there is a unique
$u\in \EO^{2}_{p,\varphi;\rho_{b,c}}(\Omega)$ satisfying $(\lambda-L)u=f$ in $\Omega$.
\end{theorem}

We use the following extension result for Morrey--Sobolev spaces. See \cite[Theorem~3.3 and Remark~3.2]{MR3604620}. 
\begin{lemma}\label{lem1127_1}
	Let $\Omega$ be a bounded Lipschitz domain.
	Let $p\in (1,\infty)$, $r\in (0,\infty)$, $m\in \mathbb N$. For $u\in E^m_{p,\varphi;r}(\Omega)$, 
	there exists an extension of $u$, $\bar u\in E^m_{p,\varphi;r} $, such that for $k=0,1,\ldots,m$, we have
	\[
	\|\bar u\|_{ E^k_{p,\varphi;r}}\le N \| u\|_{ E^k_{p,\varphi;r}(\Omega)},
	\]
	where $N=N(d,p,m,K_\Omega,\rho_0,\operatorname{diam}(\Omega))$. 
\end{lemma}

We use the extension of $u$ to $\bR^d$ to obtain the first-derivative interpolation
estimate on $\Omega$.

\begin{lemma}\label{lem_0818_2}
Let $u\in E^2_{p,\varphi;r}(\Omega)$, $r>0$, and $\varepsilon>0$.
Then
\[
 \|Du\|_{E_{p,\varphi;r}(\Omega)}
 \le N\left(\varepsilon\|u\|_{E^2_{p,\varphi;r}(\Omega)}
          +\varepsilon^{-1}\|u\|_{E_{p,\varphi;r}(\Omega)}\right),
\]
where $N=N(d,p,\rho_0,K_\Omega,\operatorname{diam}(\Omega))$. 
\end{lemma}
\begin{proof}
Applying Lemma~\ref{lem_interpolation_whole} to the extension $\bar u$ in Lemma~\ref{lem1127_1}, and using its bounds at orders zero and two, we obtain the desired result.
\end{proof}

Applying Corollary~\ref{Cor0627_1} and  Lemma~\ref{lem0612_4} to the extension $\bar u$, we obtain:
\begin{lemma}\label{lem1127_2}
Let $\Omega$ be a bounded Lipschitz domain, $1<p<\infty$,
$\varphi\in\cG_p$, $r>0$, and $u\in E^2_{p,\varphi;r}(\Omega)$. Let
$N=N(d,p,K_\Omega,\rho_0,\operatorname{diam}\Omega)$.
\begin{enumerate}[label=(\roman*)]
\item If $I^{(1)}_\varphi(r)<\infty$, then
\[
 \|Du\|_{L_\infty(\Omega)}
 \le N\left(\frac{1}{I^{(1)}_\varphi(r)\varphi(r)^2}+I^{(1)}_\varphi(r)\right)
 \|u\|_{E^2_{p,\varphi;r}(\Omega)} .
\]
\item If $I^{(2)}_\varphi(r)<\infty$, then 
\begin{equation}\label{eq1127_2}
 \|u\|_{C(\overline\Omega)}
 \le N\big(\varphi(r)^{-1}+I^{(2)}_\varphi(r)\big)
 \|u\|_{E^2_{p,\varphi;r}(\Omega)} .
\end{equation}
\end{enumerate}
\end{lemma}

To obtain an estimate for all $\lambda\ge0$, we shall also need an interpolation
inequality with $\|u\|_{L_1(\Omega)}$ on the right.

\begin{lemma}\label{lem1205_1}
	For every $\varepsilon>0$ and
	$u\in \EO^{1}_{p,\varphi;\rho_{b,c}}(\Omega)$, we have
	\begin{equation}\label{eq1127_3}
		\|u\|_{E_{p,\varphi;\rho_{b,c}}(\Omega)}
		\le \varepsilon\|u\|_{E^1_{p,\varphi;\rho_{b,c}}(\Omega)}
		+N_\varepsilon\|u\|_{L_1(\Omega)},
	\end{equation}
	where $N_\varepsilon=N(d,p)\varepsilon^{-d}\varphi(\rho_{b,c})$.
\end{lemma}

\begin{proof}
	Let $\bar u$ be the zero extension of $u$ and $\eta_t$ a standard
	mollifier. By Minkowski's inequality and
	then Lemma~\ref{lem0612_2}
	applied to $D\bar u=I_\Omega Du$, we have
	\[
	\|\bar u-\eta_t*\bar u\|_{E_{p,\varphi;\rho_{b,c}}}
	\le Nt\|D\bar u\|_{E_{p,\varphi;\rho_{b,c}}}
	\le Nt\|Du\|_{E_{p,\varphi;\rho_{b,c}}(\Omega)}.
	\]
	Since $\varphi$ is increasing, we also have
	\[
	\|\eta_t*\bar u\|_{E_{p,\varphi;\rho_{b,c}}}
	\le \varphi(\rho_{b,c})\|\eta_t*\bar u\|_{L_\infty}
	\le Nt^{-d}\varphi(\rho_{b,c})\|u\|_{L_1(\Omega)}.
	\]
	Adding the two estimates and taking $t=\varepsilon/N$ proves
	\eqref{eq1127_3}.
\end{proof}

Near the boundary we flatten $\partial\Omega$ by the maps $\psi^z$ and
localize. The scheme is the one used for Sobolev spaces
in~\cite[Chapter~8, Sections~3--5]{Krylov2008}.

\begin{lemma}\label{lem1127_3}
Let $1\le p<\infty$, $r>0$, $z\in\partial\Omega$. Then
\begin{equation}\label{eq1127_4}
 \|g\circ\psi^z\|_{E_{p,\varphi;r}(\Omega_{\rho_0}(z))}
 \le N(d,p,K_\Omega)\|g\|_{E_{p,\varphi;r}(D_+^z)},
\end{equation}
and
\begin{equation}\label{eq1127_5}
 \|h\circ\phi^z\|_{E_{p,\varphi;r}(D_+^z)}
 \le N(d,p,K_\Omega)\|h\|_{E_{p,\varphi;r}(\Omega_{\rho_0}(z))}.
\end{equation}
\end{lemma}
\begin{proof}
Fix $x\in\Omega_{\rho_0}(z)$ and $0<s\le r$. By \eqref{eq0710_1}, we have
\begin{equation}\label{eq1127_6}
 \psi^z(B_s(x)\cap\Omega_{\rho_0}(z))
       \subset B_{K_\Omega s}(\psi^z(x))\cap D_+^z.
\end{equation}Choose $y_1,\ldots,y_m\in
\psi^z(B_s(x)\cap\Omega_{\rho_0}(z))$ such that
\[
|y_i-y_j|\ge \frac{s}{2}\quad(i\ne j),
\qquad
\psi^z(B_s(x)\cap\Omega_{\rho_0}(z))
\subset\bigcup_{j=1}^m B_{s/2}(y_j).
\]
Since the balls $B_{s/4}(y_j)$ are disjoint and contained in
$B_{(K_\Omega+1/4)s}(\psi^z(x))$, we have
\[
m\le
\frac{|B_{(K_\Omega+1/4)s}|}{|B_{s/4}|}
=(4K_\Omega+1)^d.
\]
In particular,
\[
\psi^z(B_s(x)\cap\Omega_{\rho_0}(z))
\subset\bigcup_{j=1}^m B_s(y_j),
\qquad y_j\in D_+^z.
\]

Since $|\det D\phi^z|\le K_\Omega^d$, a change of variables yields
\[
 \begin{gathered}
 \int_{B_s(x)\cap\Omega_{\rho_0}(z)}|g(\psi^z(y))|^p\,dy=\int_{\psi^z(B_s(x)\cap\Omega_{\rho_0}(z))}
 |g(\eta)|^p\,|\det D\phi^z(\eta)|\,d\eta\\
 {}\le K_\Omega^d
 \int_{\psi^z(B_s(x)\cap\Omega_{\rho_0}(z))}
 |g(\eta)|^p\,d\eta
  \le K_\Omega^d\sum_{j=1}^m\int_{B_s(y_j)\cap D_+^z}|g|^p
 \le\frac{K_\Omega^dm|B_s|}{\varphi(s)^p}
                            \|g\|_{E_{p,\varphi;r}(D_+^z)}^p.
 \end{gathered}
\]
Taking the supremum over $x$ and $0<s\le r$, we obtain~\eqref{eq1127_4}. The proof of~\eqref{eq1127_5} is identical.
\end{proof}

For a fixed $z$, we sometimes write $\psi,\phi$ for $\psi^z,\phi^z$.
For $v$ on $\Omega_{\rho_0}(z)$ and $\hat v$ on $D_+^z$, we write
\[
 \hat v(y)=v(\phi^z(y)),\qquad v(x)=\hat v(\psi^z(x)).
\]

To estimate derivatives after the change of variables, we first extend the bound for
$|D^2\psi^z|h$ in \eqref{eq1127_1} from $\rho_0$ to an
arbitrary radius $r$.

\begin{lemma}\label{lem_0818_1}
Let $1<p<\infty$, $r>0$, and suppose that
Assumption~\ref{assump1127_1} holds. If
$h\in E^1_{p,\varphi;r}(\Omega_{\rho_0}(z))$ is supported away from
$\partial B_{\rho_0}(z)$, then
\[
 \big\||D^2\psi^z|h\big\|_{E_{p,\varphi;r}(\Omega_{\rho_0}(z))}
 \le N\varepsilon_\Omega
                   \|Dh\|_{E_{p,\varphi;r}(\Omega_{\rho_0}(z))}
 +N\left(C_\Omega+\frac{\varepsilon_\Omega}{r\wedge\rho_0}\right)
                       \|h\|_{E_{p,\varphi;r}(\Omega_{\rho_0}(z))},
\]
where $N=N(d,p)$.
\end{lemma}
\begin{proof}
First let $r\le\rho_0$. Fix $x\in\Omega_{\rho_0}(z)$ and choose
$\zeta\in C_0^\infty(B_{2r}(x))$ with $\zeta=1$ on $B_r(x)$,
$0\le\zeta\le1$, and $|D\zeta|\le N/r$. For $t\ge r$ we have $\varphi(t)|B_t|^{-1/p}\le\varphi(r)|B_r|^{-1/p}$. Covering $B_{2r}(x)\cap\Omega_{\rho_0}(z)$ by at most $9^d$ balls of radius $r$ centered there, we obtain
\[
 \begin{aligned}
 \|\zeta h\|_{E_{p,\varphi;\rho_0}(\Omega_{\rho_0}(z))}
 &\le N\|h\|_{E_{p,\varphi;r}(\Omega_{\rho_0}(z))},\\
 \|D(\zeta h)\|_{E_{p,\varphi;\rho_0}(\Omega_{\rho_0}(z))}
 &\le N\|Dh\|_{E_{p,\varphi;r}(\Omega_{\rho_0}(z))}
       +Nr^{-1}\|h\|_{E_{p,\varphi;r}(\Omega_{\rho_0}(z))}.
 \end{aligned}
\]
For $0<t\le r$, $\zeta=1$ on $B_t(x)$. Applying~\eqref{eq1127_1} to $\zeta h$ and taking the supremum over $x,t$ proves the assertion for $r\le\rho_0$.

If $r>\rho_0$, we apply the second assertion of Lemma~\ref{lem0612_1} on $\Omega_{\rho_0}(z)$, whose diameter is at most $2\rho_0$. Thus
\[
 \||D^2\psi^z|h\|_{E_{p,\varphi;r}(\Omega_{\rho_0}(z))}
 \le 5^{d/p}\||D^2\psi^z|h\|_{E_{p,\varphi;\rho_0}(\Omega_{\rho_0}(z))}.
\]
Now apply \eqref{eq1127_1} and use $\rho_0<r$ on its right-hand side.
\end{proof}
We fix $\zeta\in C_0^\infty(B_{\rho_0})$ such that
\[
 0\le\zeta\le1,\qquad\zeta=1\ \text{on }B_{3\rho_0/8},\qquad
 \operatorname{supp}\zeta\subset\overline B_{\rho_0/2},\qquad
 |D^j\zeta|\le N\rho_0^{-j}\quad(j=1,2).
\]
Set $\zeta^z(x)=\zeta(x-z)$ and
$\hat\zeta^z(y)=\zeta^z(\phi^z(y))$. By the chain rule, if $v\in W^2_{p,\loc}(\Omega_{\rho_0}(z))$, then $\hat v\in W^2_{p,\loc}(D_+^z)$ and
\begin{equation}\label{eq0710_5}
 \begin{aligned}
 D_i v(x)&=D_k\hat v(\psi^z(x))D_i(\psi^z)^k(x),\\
 D_{ij}v(x)&=D_{k\ell}\hat v(\psi^z(x))
                    D_i(\psi^z)^k(x)D_j(\psi^z)^\ell(x)
 +D_k\hat v(\psi^z(x))D_{ij}(\psi^z)^k(x).
 \end{aligned}
\end{equation}

We use \eqref{eq0710_5} to compare the Morrey--Sobolev norms of $\zeta^zv$ and
$\hat\zeta^z\hat v$.

\begin{lemma}\label{lem_0607_1}
Let $1<p<\infty$ and $r>0$. For $k=0,1$,
\begin{equation}\label{eq0710_12}
 N^{-1}\|\zeta^zv\|_{E^k_{p,\varphi;r}(\Omega_{\rho_0}(z))}
 \le \|\hat\zeta^z\hat v\|_{E^k_{p,\varphi;r}(D_+^z)}
 \le N\|\zeta^zv\|_{E^k_{p,\varphi;r}(\Omega_{\rho_0}(z))}.
\end{equation}
Under Assumption~\ref{assump1127_1},
\[
 \zeta^zv\in \EO^{2}_{p,\varphi;r}(\Omega_{\rho_0}(z))
 \quad\Longleftrightarrow\quad
 \hat\zeta^z\hat v\in \EO^{2}_{p,\varphi;r}(D_+^z).
\]
Moreover,
\begin{equation}\label{eq0607_1}
 \|\zeta^zv\|_{E^2_{p,\varphi;r}(\Omega_{\rho_0}(z))}
 \le N\|\hat\zeta^z\hat v\|_{E^2_{p,\varphi;r}(D_+^z)}
 +N\big(C_\Omega+(r\wedge\rho_0)^{-1}\big)
       \|D(\hat\zeta^z\hat v)\|_{E_{p,\varphi;r}(D_+^z)},
\end{equation}
\begin{equation}\label{eq0710_13}
 \|\hat\zeta^z\hat v\|_{E^2_{p,\varphi;r}(D_+^z)}
 \le N\|\zeta^zv\|_{E^2_{p,\varphi;r}(\Omega_{\rho_0}(z))}
 +N\big(C_\Omega+(r\wedge\rho_0)^{-1}\big)
       \|D(\zeta^zv)\|_{E_{p,\varphi;r}(\Omega_{\rho_0}(z))},
\end{equation}
where $N=N(d,p,K_\Omega)$.
\end{lemma}
\begin{proof}
Set $w=\zeta^zv$ and $\hat w=\hat\zeta^z\hat v$. By the first identity in~\eqref{eq0710_5} and Lemma~\ref{lem1127_3}, we have~\eqref{eq0710_12}.

Suppose first that $w\in E^2_{p,\varphi;r}(\Omega_{\rho_0}(z))$.
Differentiating $\psi^z(\phi^z(y))=y$ twice for $y\in D_+^z$, we obtain
\[
D_{ij}(\phi^z)^k
=-D_\ell(\phi^z)^kD_{mn}(\psi^z)^\ell(\phi^z)
D_i(\phi^z)^mD_j(\phi^z)^n.
\]
Thus
\begin{equation}\label{eq1127_7}
	|D^2\phi^z(y)|\le N(d)K_\Omega^3|D^2\psi^z(\phi^z(y))|.
\end{equation}
Applying the chain rule to $\hat w=w\circ\phi^z$ and using
\eqref{eq0710_1} and \eqref{eq1127_7}, we obtain
\[
|D^2\hat w|
\le N\big(|D^2w|+|D^2\psi^z||Dw|\big)\circ\phi^z.
\]
Each $D_iw$ belongs to $E^1_{p,\varphi;r}(\Omega_{\rho_0}(z))$
and vanishes near $\partial B_{\rho_0}(z)$. Lemma~\ref{lem_0818_1}{} together
with~\eqref{eq1127_5}
therefore yields
\[
 \|D^2\hat w\|_{E_{p,\varphi;r}(D_+^z)}
 \le N(1+\varepsilon_\Omega)
                   \|D^2w\|_{E_{p,\varphi;r}(\Omega_{\rho_0}(z))}
 +N\left(C_\Omega+
                 \frac{\varepsilon_\Omega}{r\wedge\rho_0}\right)
                   \|Dw\|_{E_{p,\varphi;r}(\Omega_{\rho_0}(z))}.
\]
Since $\varepsilon_\Omega\le1$, this proves~\eqref{eq0710_13}.

Conversely, suppose that $\hat w\in E^2_{p,\varphi;r}(D_+^z)$.
For each $k$, put $h_k=(D_k\hat w)\circ\psi^z$. By~\eqref{eq0710_5} and Lemma~\ref{lem1127_3},
\[
 \begin{gathered}
 h_k\in E^1_{p,\varphi;r}(\Omega_{\rho_0}(z)),\qquad
 |Dh_k|\le K_\Omega|DD_k\hat w|\circ\psi^z,\\
 |D^2w|\le K_\Omega^2|D^2\hat w|\circ\psi^z
                   +|D^2\psi^z|\sum_{k=1}^d|h_k|.
 \end{gathered}
\]
Each $h_k$ vanishes near $\partial B_{\rho_0}(z)$. By Lemmas~\ref{lem_0818_1} and~\ref{lem1127_3},
\[
 \||D^2\psi^z|h_k\|_{E_{p,\varphi;r}(\Omega_{\rho_0}(z))}
 \le N\varepsilon_\Omega
               \|DD_k\hat w\|_{E_{p,\varphi;r}(D_+^z)}
 +N\left(C_\Omega+
        \frac{\varepsilon_\Omega}{r\wedge\rho_0}\right)
               \|D_k\hat w\|_{E_{p,\varphi;r}(D_+^z)} .
\]
Summing over $k$, we obtain~\eqref{eq0607_1}, since $\varepsilon_\Omega\le1$. 

It remains to show that $w$ vanishes on $\partial\Omega_{\rho_0}(z)$
if and only if $\hat w$ vanishes on $\partial D_+^z$, that is,
\[
w\in\WO_p^1(\Omega_{\rho_0}(z))
\quad\Longleftrightarrow\quad
\hat w\in\WO_p^1(D_+^z).
\]
Suppose that $w\in\WO_p^1(\Omega_{\rho_0}(z))$. Choose
$w_n\in C_0^\infty(\Omega_{\rho_0}(z))$ such that
$w_n\to w$ in $W_p^1(\Omega_{\rho_0}(z))$. Then
$\hat w_n:=w_n\circ\phi^z\in C_0^\infty(D_+^z)$, and by
\eqref{eq0710_1} and a change of variables,
\[
\|\hat w_n-\hat w\|_{W_p^1(D_+^z)}
\le N\|w_n-w\|_{W_p^1(\Omega_{\rho_0}(z))}
\longrightarrow 0.
\]
Thus $\hat w\in\WO_p^1(D_+^z)$. Applying the same argument to
$w=\hat w\circ\psi^z$ shows the converse.
\end{proof}

Temporarily, we assume that $b=c=0$. Let $v\in W^2_{p,\loc}(\Omega_{\rho_0}(z))$ satisfy
\begin{equation}\label{eq0710_10}
 Lv=a^{ij}D_{ij}v=f\quad\text{in }\Omega_{\rho_0}(z).
\end{equation}
By~\eqref{eq0710_5}, with $x=\phi^z(y)$,
\begin{equation}\label{eq0710_11}
 \tilde L^z\hat v
 :=\tilde a^{k\ell}D_{k\ell}\hat v+\tilde b^kD_k\hat v
 =f\circ\phi^z\quad\text{in }D_+^z,
\end{equation}
where
\[
 \tilde a^{k\ell}(y)=a^{ij}(x)D_i(\psi^z)^k(x)D_j(\psi^z)^\ell(x),
 \qquad
 \tilde b^k(y)=a^{ij}(x)D_{ij}(\psi^z)^k(x).
\]
By~\eqref{eq0710_1},
\[
 \delta K_\Omega^{-2}|\xi|^2
 \le\tilde a^{k\ell}\xi_k\xi_\ell
 \le\delta^{-1}K_\Omega^2|\xi|^2.
\]

Choose $\eta\in C_0^\infty(B_{3\rho_0/4})$ with $0\le\eta\le1$,
$\eta=1$ on $B_{\rho_0/2}$, and $|D\eta|\le N/\rho_0$. Set
\[
 \eta^z(x)=\eta(x-z),\qquad
 \hat\eta^z(y)=
 \begin{cases}
 \eta^z(\phi^z(y)),&y\in D_+^z,\\
 0,&y\in\bR^d_+\setminus D_+^z.
 \end{cases}
\]
By bi-Lipschitz continuity,
\[
 \operatorname{dist}(\operatorname{supp}\hat\eta^z,\partial D^z)\ge\rho_0/(4K_\Omega),\qquad
 \operatorname{Lip}(\hat\eta^z)\le NK_\Omega/\rho_0
 \quad\text{on }\bR^d_+.
\]
Define
\[
 \hat L^z=\hat a^{k\ell}D_{k\ell}+\hat b^kD_k,
 \qquad
 \hat a=\hat\eta^z\tilde a+(1-\hat\eta^z)I,
 \qquad \hat b=\hat\eta^z\tilde b.
\]
Outside $D_+^z$ the products containing $\hat\eta^z$ are set to zero. The ellipticity constant of $\hat a$ is $\delta K_\Omega^{-2}$. Since $\eta^z=1$ on the support of $\zeta^z$, we have
\begin{equation}\label{eq0712_4}
 \hat L^z(\hat\zeta^z\hat v)
 =\tilde L^z(\hat\zeta^z\hat v)
 =L(\zeta^zv)\circ\phi^z\quad\text{in }D_+^z.
\end{equation}

To apply the half-space estimate to $\hat L^z$, we need a bound for the first-order
term $\hat b^kD_kv$.

\begin{lemma}\label{lem1127_4}
Under Assumption~\ref{assump1127_1}, for
$v\in E^{2}_{p,\varphi;\rho_{b,c}}(\bR^d_+)$,
\[
 \begin{split}
 \|\hat\eta^z|\tilde b||Dv|\|_{E_{p,\varphi;\rho_{b,c}}(\bR^d_+)}
 &\le N\varepsilon_\Omega
                 \|D^2v\|_{E_{p,\varphi;\rho_{b,c}}(\bR^d_+)}\\
 &\quad+N\big(C_\Omega+(\rho_{b,c}\wedge\rho_0)^{-1}\big)
                    \|Dv\|_{E_{p,\varphi;\rho_{b,c}}(\bR^d_+)},
 \end{split}
\]
where $N=N(d,\delta,p,K_\Omega)$.
\end{lemma}
\begin{proof}
For $k=1,\ldots,d$, put $h_k=\eta^z(D_kv\circ\psi^z)$. Then
$h_k\in E^1_{p,\varphi;\rho_{b,c}}(\Omega_{\rho_0}(z))$ is supported in
$\overline B_{3\rho_0/4}(z)$ and
\[
 |h_k|\le |Dv|\circ\psi^z,\qquad
 |Dh_k|\le N\rho_0^{-1}|Dv|\circ\psi^z+K_\Omega|D^2v|\circ\psi^z .
\]
Since the coefficients $a^{ij}$ are bounded, we have
\[
 \hat\eta^z|\tilde b||Dv|
 \le N(d,\delta)\sum_{k=1}^d
       \big((|D^2\psi^z||h_k|)\circ\phi^z\big)I_{D_+^z}.
\]
Applying Lemma~\ref{lem_0818_1} to $h_k$ with $r=\rho_{b,c}$ and using Lemmas~\ref{lem1127_3} and~\ref{lem0612_2} for composition and zero extension at the same radius, we obtain
\[
 \begin{split}
 \|\hat\eta^z|\tilde b||Dv|\|_{E_{p,\varphi;\rho_{b,c}}(\bR^d_+)}
 &\le N\varepsilon_\Omega
                     \|D^2v\|_{E_{p,\varphi;\rho_{b,c}}(\bR^d_+)}\\
 &\quad+N\left(C_\Omega+\frac{\varepsilon_\Omega}{\rho_0}
                 +\frac{\varepsilon_\Omega}{\rho_{b,c}\wedge\rho_0}\right)
                     \|Dv\|_{E_{p,\varphi;\rho_{b,c}}(\bR^d_+)}.
 \end{split}
\]
Since $\varepsilon_\Omega\le1$ and $\rho_{b,c}\wedge\rho_0\le\rho_0$, the lemma follows.
\end{proof}

For $\theta$ and $\varepsilon_\Omega$ sufficiently small,
$\hat a$ satisfies Assumption~\ref{partial bmo} with the smallness
required in Theorem~\ref{thm1028_3} up to a radius independent of $z$.

For $v\in\EO^2_{p,\varphi;\rho_{b,c}}(\bR^d_+)$, we apply Lemma~\ref{lem_interpolation_whole} to the odd extension of $v$ in Lemma~\ref{lem0920_1}.
By reflection, the same estimate holds on $\bR^d_+$.
Using it for $Dv$ in Lemma~\ref{lem1127_4} and taking $\varepsilon_\Omega$ and then the interpolation parameter sufficiently small, we obtain Assumption~\ref{assume b,c half} for $\hat b$ and $c=0$.

By Theorem~\ref{thm1028_3}, for sufficiently large $\lambda_0$ and all
$\lambda\ge\lambda_0$, the Morrey estimate holds and the operator
\[
\lambda-\hat L^z:
\EO^{2}_{p,\varphi;\rho_{b,c}}(\bR^d_+)
\longrightarrow E_{p,\varphi;\rho_{b,c}}(\bR^d_+)
\]
is invertible. We denote its inverse by $\hat R_\lambda^z$.

For $f\in E_{p,\varphi;\rho_{b,c}}(\Omega)$, define
\[
 \hat f(y)=
 \begin{cases}
 (\eta^z f)(\phi^z(y)),&y\in D_+^z,\\
 0,&y\in\bR^d_+\setminus D_+^z,
 \end{cases}
\]
and set
\[
 R_\lambda^zf(x)=(\hat R_\lambda^z\hat f)(\psi^z(x)),
 \qquad x\in\Omega_{\rho_0}(z).
\]

Applying~\eqref{eq1127_5} to $\eta^zf$ and
Lemma~\ref{lem0612_2} to the zero extension of $(\eta^zf)\circ\phi^z$, we have 
\begin{equation}\label{eq1127_8}
 \|\hat f\|_{E_{p,\varphi;\rho_{b,c}}(\bR^d_+)}
 \le N\|f\|_{E_{p,\varphi;\rho_{b,c}}(\Omega_{\rho_0}(z))}.
\end{equation}

\begin{proposition}\label{prop0712_1}
Suppose that $1<p<\infty$, $\varphi\in\cG_p$, $[\varphi]_{\CZ}<\infty$,
and Assumptions~\ref{assumption 12.12.3} and~\ref{assump1127_1}
hold with $\theta$ and $\varepsilon_\Omega$ as in Theorem~\ref{thm_domain},
and let $L=a^{ij}D_{ij}$. There are positive constants
$N=N(d,\delta,p,\varphi,K_\Omega)$ and
$\lambda_0=\lambda_0(d,\delta,p,\varphi,\rho_a,\rho_{b,c},C_\Omega,K_\Omega,\rho_0)\ge1$
such that for $\lambda\ge\lambda_0$ the following hold.
\begin{enumerate}[label=(\roman*)]
\item If $\zeta^zv\in \EO^{2}_{p,\varphi;\rho_{b,c}}(\Omega)$,
then  $\zeta^zv=R_\lambda^z(\lambda-L)(\zeta^zv)$ in $\Omega_{\rho_0}(z)$.
\item If $f\in E_{p,\varphi;\rho_{b,c}}(\Omega)$, then
$u=\zeta^zR_\lambda^zf$ belongs to
$\EO^{2}_{p,\varphi;\rho_{b,c}}(\Omega)$ and satisfies
\begin{equation}\label{eq0712_3}
 \|D^2u,\sqrt\lambda Du,\lambda u\|_{E_{p,\varphi;\rho_{b,c}}(\Omega)}
 \le N\|f\|_{E_{p,\varphi;\rho_{b,c}}(\Omega_{\rho_0}(z))}.
\end{equation}
\item If $f\in E_{p,\varphi;\rho_{b,c}}(\Omega)$, then
\begin{equation}\label{eq0712_2}
 (\lambda-L)R_\lambda^zf=f
 \quad\text{in }\Omega_{\rho_0/2}(z).
\end{equation}
\end{enumerate}
\end{proposition}
\begin{proof}
\textup{(i)} Define $w=\zeta^zv$ and $g=(\lambda-L)w$. Since $w$ is supported in $\overline B_{\rho_0/2}(z)$, $\eta^zg=g$. For the zero extension $\hat w$ of $w\circ\phi^z$, we use Lemma~\ref{lem_0607_1} for the change of variables and Lemma~\ref{lem0612_2} for the derivatives up to order two. By~\eqref{eq0712_4}, we have
\[
 \hat w\in \EO^{2}_{p,\varphi;\rho_{b,c}}(\bR^d_+),\qquad
 (\lambda-\hat L^z)\hat w
   =\big((\eta^zg)\circ\phi^z\big)I_{D_+^z}.
\]
Owing to the uniqueness of the half-space solution,
\[
 \hat w=\hat R_\lambda^z\big[((\eta^zg)\circ\phi^z)I_{D_+^z}\big],
 \qquad w=R_\lambda^zg.
\]
This proves \textup{(i)}.

\textup{(ii)} Let $\hat v=\hat R_\lambda^z\hat f$ and $u=\zeta^z(\hat v\circ\psi^z)$. By~\eqref{eq0710_5}, the term in $D_{ij}u$ containing $D^2\psi^z$ is $h_kD_{ij}(\psi^z)^k$, where $h_k=\zeta^z(D_k\hat v\circ\psi^z)$. We have $\operatorname{supp}h_k\subset\overline B_{\rho_0/2}(z)$ and
\[
 |h_k|\le|D\hat v|\circ\psi^z,\qquad
 |Dh_k|\le N\rho_0^{-1}|D\hat v|\circ\psi^z
                         +K_\Omega|D^2\hat v|\circ\psi^z.
\]
By Lemma~\ref{lem_0818_1} with $r=\rho_{b,c}$ and \unskip{} \eqref{eq1127_4}, we have
\[
 \begin{split}
 \big\||D^2\psi^z|h_k\big\|_{E_{p,\varphi;\rho_{b,c}}(\Omega_{\rho_0}(z))}
 &\le N\|D^2\hat v\|_{E_{p,\varphi;\rho_{b,c}}(\bR^d_+)}\\
 &\quad+N\big(C_\Omega+(\rho_{b,c}\wedge\rho_0)^{-1}\big)
             \|D\hat v\|_{E_{p,\varphi;\rho_{b,c}}(\bR^d_+)} .
 \end{split}
\]
We take sufficiently large $\lambda_0$ so that
\[
 \sqrt{\lambda_0}\ge1+C_\Omega+(\rho_{b,c}\wedge\rho_0)^{-1}.
\]
Using the product rule, Lemma~\ref{lem0612_2} for the zero extension to $\Omega$,
the half-space estimate~\eqref{eq1028-half} for $\hat v$, and~\eqref{eq1127_8}, we obtain
\[
 \begin{split}
 \|D^2u,\sqrt\lambda Du,\lambda u\|_{E_{p,\varphi;\rho_{b,c}}(\Omega)}
 &\le N\|D^2\hat v,\sqrt\lambda D\hat v,\lambda\hat v\|
                                  _{E_{p,\varphi;\rho_{b,c}}(\bR^d_+)}\\
 &\le N\|\hat f\|_{E_{p,\varphi;\rho_{b,c}}(\bR^d_+)}
 \le N\|f\|_{E_{p,\varphi;\rho_{b,c}}(\Omega_{\rho_0}(z))}.
 \end{split}
\]

Since $\hat v$ has zero trace on $y_1=0$ and $\zeta^z=0$ near $\partial B_{\rho_0}(z)$, the zero extension of $u$ belongs to $\WO_p^1(\Omega)$. This proves \textup{(ii)}.

\textup{(iii)} We note that $\eta^z=\hat\eta^z\circ\psi^z=1$ on $\Omega_{\rho_0/2}(z)$. By the definition of $R_\lambda^z$ and the chain rule,
\[
 (\lambda-L)R_\lambda^zf
 =\big((\lambda-\tilde L^z)\hat v\big)\circ\psi^z
 =\big((\lambda-\hat L^z)\hat v\big)\circ\psi^z
 =\hat f\circ\psi^z=f.
\]
This proves~\eqref{eq0712_2}.
\end{proof}

We select $z_1,\ldots,z_n\in\partial\Omega$ such that
\[
|z_i-z_j|\ge\frac{\rho_0}{8}\quad(i\ne j),
\qquad
\partial\Omega\subset\bigcup_{i=1}^n B_{\rho_0/8}(z_i).
\]
Choose $0\le\zeta^i\le1$ in $C_0^\infty(\bR^d)$, $0\le i\le n$, such that
\[
 \sum_{i=0}^n(\zeta^i)^2=1\quad\text{on }\overline\Omega,\qquad
 |D^j\zeta^i|\le N(d)\rho_0^{-j}\quad(j=1,2),
\]
\[
 \operatorname{supp}\zeta^0\Subset\Omega,\qquad
 \operatorname{supp}\zeta^i\subset B_{3\rho_0/8}(z_i)\quad(1\le i\le n).
\]
We note that the number $n$ depends only on $d$ and $\operatorname{diam}\Omega/\rho_0$.

Let $R_\lambda^{(i)}=R_\lambda^{z_i}$ for $1\le i\le n$. Let
$R_\lambda^{(0)}$ be the whole-space inverse of $\lambda-a^{ij}D_{ij}$,
with data on $\Omega$ extended by zero. For sufficiently small $\theta$ and all sufficiently large $\lambda$,
Lemma~\ref{lem0628_1} with $R=\rho_{b,c}$ gives
\begin{equation}\label{eq0712_7}
 \|D^2R_\lambda^{(0)}f,\sqrt\lambda DR_\lambda^{(0)}f,
                  \lambda R_\lambda^{(0)}f\|_{E_{p,\varphi;\rho_{b,c}}}
 \le N\|f\|_{E_{p,\varphi;\rho_{b,c}}}.
\end{equation}

From now on, we fix $\lambda_0$ sufficiently
large that both \eqref{eq0712_3} and \eqref{eq0712_7} hold for every
$\lambda\ge\lambda_0$.

We first combine the interior and boundary estimates to control
$\zeta^iR_\lambda^{(i)}g$ for every $i=0,\ldots,n$.

\begin{lemma}\label{lem1127_5}
	Let $\lambda\ge\lambda_0$ and $g\in E_{p,\varphi;\rho_{b,c}}(\Omega)$.
	For $i=0,\ldots,n$, we have $\zeta^iR_\lambda^{(i)}g\in \EO^{2}_{p,\varphi;\rho_{b,c}}(\Omega)$ and
	\begin{equation}\label{eq1127_9}
		\|D^2(\zeta^iR_\lambda^{(i)}g),\sqrt\lambda D(\zeta^iR_\lambda^{(i)}g),\lambda \zeta^iR_\lambda^{(i)}g\|_{E_{p,\varphi;\rho_{b,c}}(\Omega)}
		\le N\|g\|_{E_{p,\varphi;\rho_{b,c}}(\Omega)},
	\end{equation}
	where $N=N(d,\delta,p,\varphi,K_\Omega,\rho_0,\operatorname{diam}\Omega)$.
\end{lemma}

\begin{proof}
	For $i\ge1$, the conclusion follows from the proof of
	Proposition~\ref{prop0712_1}\textup{(ii)} with $\zeta^i$ in place
	of $\zeta^{z_i}$, since $\zeta^i$ satisfies the same support and
	derivative bounds. For $i=0$, apply~\eqref{eq0712_7} to $gI_\Omega$ and use
the zero extension estimate at the same radius and the product rule for $\zeta^0$.
	\end{proof}

We next use the identity $\sum_{i=0}^n(\zeta^i)^2=1$ to express a solution of
$(\lambda-L)u=f$ in terms of the local inverses.

\begin{lemma}\label{lem0712_1}
Let $L=a^{jk}D_{jk}$, $\lambda\ge\lambda_0$, and
$u\in \EO^{2}_{p,\varphi;\rho_{b,c}}(\Omega)$. If
$(\lambda-L)u=f$, then
\begin{equation}\label{eq0712_6}
 u=\sum_{i=0}^n\zeta^iR_\lambda^{(i)}(\zeta^if-L^iu)
 \quad\text{in }\Omega,
\end{equation}
where
\begin{equation}\label{eq0712_5}
 L^iu=a^{jk}D_{jk}\zeta^i\,u+2a^{jk}D_j\zeta^iD_ku
      =L(\zeta^iu)-\zeta^iLu.
\end{equation}
\end{lemma}
\begin{proof}
Since $\zeta^0u$ is supported in $\Omega$, its zero extension belongs to $E^2_{p,\varphi;\rho_{b,c}}$. By the definition of $R_\lambda^{(0)}$,
\[
 \zeta^0u=R_\lambda^{(0)}(\lambda-L)(\zeta^0u).
\]
Since $(\lambda-L)(\zeta^iu)=\zeta^if-L^iu$ by~\eqref{eq0712_5}, we obtain from Proposition~\ref{prop0712_1}\textup{(i)}
\[
 u=\sum_{i=0}^n\zeta^i(\zeta^iu)
  =\sum_{i=0}^n\zeta^iR_\lambda^{(i)}(\zeta^if-L^iu).
\]
\end{proof}

For the converse, we use the local inverses to recover $(\lambda-L)u=f$ from
\eqref{eq0712_6} when $\lambda$ is sufficiently large.

For $h\in E_{p,\varphi;\rho_{b,c}}(\Omega)$, define
\[
 \cR_\lambda h=\sum_{i=0}^n\zeta^iR_\lambda^{(i)}(\zeta^ih).
\]

\begin{lemma}\label{lem0712_2}
Let $\lambda\ge\lambda_0$, $f\in E_{p,\varphi;\rho_{b,c}}(\Omega)$,
and let $u\in \EO^{1}_{p,\varphi;\rho_{b,c}}(\Omega)$ satisfy
\eqref{eq0712_6}. Then $u\in \EO^{2}_{p,\varphi;\rho_{b,c}}(\Omega)$.
There is
\[
 \lambda_1=\lambda_1(d,\delta,p,\varphi,\rho_a,\rho_{b,c},
                    C_\Omega,K_\Omega,\rho_0,\operatorname{diam}\Omega)
 \ge\lambda_0
\]
such that $(\lambda-L)u=f$ whenever $\lambda\ge\lambda_1$.
\end{lemma}
\begin{proof}
By~\eqref{eq0712_5}, $\zeta^if-L^iu\in E_{p,\varphi;\rho_{b,c}}(\Omega)$. Hence, by{}
Lemma~\ref{lem1127_5} and~\eqref{eq0712_6},
\[
 u=\sum_{i=0}^n\zeta^iR_\lambda^{(i)}(\zeta^if-L^iu)
 \in \EO^{2}_{p,\varphi;\rho_{b,c}}(\Omega).
\]
Next, let $g=\lambda u-Lu$. By Lemma~\ref{lem0712_1}, equality~\eqref{eq0712_6} holds with $g$ in place of $f$, so $\cR_\lambda(g-f)=0$.

By~\eqref{eq0712_2} and the definition of $R_\lambda^{(0)}$, for $h\in E_{p,\varphi;\rho_{b,c}}(\Omega)$ we have
\begin{equation}\label{eq1127_10}
 \begin{split}
 (\lambda-L)\cR_\lambda h
 &=\sum_{i=0}^n(\zeta^i)^2h
                   -\sum_{i=0}^nL^iR_\lambda^{(i)}(\zeta^ih)\\
 &=h-T_\lambda h,\qquad
 T_\lambda h:=\sum_{i=0}^nL^iR_\lambda^{(i)}(\zeta^ih).
 \end{split}
\end{equation}
For $i\ge1$, $\zeta^{z_i}=1$ in a neighborhood of
$\operatorname{supp}\zeta^i$, so
$L^i R_\lambda^{(i)}(\zeta^i h)
=L^i(\zeta^{z_i}R_\lambda^{(i)}(\zeta^i h))$.
 By~\eqref{eq0712_5} and \unskip~\eqref{eq0712_3},
\[
 \|L^iR_\lambda^{(i)}(\zeta^ih)\|_{E_{p,\varphi;\rho_{b,c}}(\Omega)}
 \le N(\rho_0^{-2}\lambda^{-1}+\rho_0^{-1}\lambda^{-1/2})
                      \|h\|_{E_{p,\varphi;\rho_{b,c}}(\Omega)}.
\]
For $i=0$, the same estimate follows from~\eqref{eq0712_7}. Summing over $i$ and using $\lambda\ge1$, we obtain
\begin{equation}\label{eq1127_11}
 \|T_\lambda h\|_{E_{p,\varphi;\rho_{b,c}}(\Omega)}
 \le N\lambda^{-1/2}\|h\|_{E_{p,\varphi;\rho_{b,c}}(\Omega)}.
\end{equation}
Take $\lambda_1$ so that $N\lambda_1^{-1/2}\le1/2$. Since $\cR_\lambda(g-f)=0$, by~\eqref{eq1127_10} and~\eqref{eq1127_11},
\[
 \|g-f\|_{E_{p,\varphi;\rho_{b,c}}(\Omega)}
 =\|T_\lambda(g-f)\|_{E_{p,\varphi;\rho_{b,c}}(\Omega)}
 \le\tfrac12\|g-f\|_{E_{p,\varphi;\rho_{b,c}}(\Omega)}.
\]
This means $g=f$. This finishes the proof.
\end{proof}

It remains to solve \eqref{eq0712_6}, for which we use a contraction in
$\EO^1_{p,\varphi;\rho_{b,c}}(\Omega)$.

\begin{lemma}\label{lem0712_3}
There is a constant
\[
 \lambda_1=\lambda_1(d,\delta,p,\varphi,\rho_a,\rho_{b,c},C_\Omega,
                     K_\Omega,\rho_0,\operatorname{diam}\Omega)\ge\lambda_0
\]
such that, for $\lambda\ge\lambda_1$ and
$f\in E_{p,\varphi;\rho_{b,c}}(\Omega)$, equation~\eqref{eq0712_6}
has a unique solution $u\in \EO^{1}_{p,\varphi;\rho_{b,c}}(\Omega)$.
It satisfies
\[
 \|\sqrt\lambda Du,\lambda u\|_{E_{p,\varphi;\rho_{b,c}}(\Omega)}
 \le N\|f\|_{E_{p,\varphi;\rho_{b,c}}(\Omega)},
\]
where $N=N(d,\delta,p,\varphi,K_\Omega,\rho_0,\operatorname{diam}\Omega)$.
\end{lemma}
\begin{proof}
We use the contraction principle in $\EO^{1}_{p,\varphi;\rho_{b,c}}(\Omega)$. For $v$ in this space, let
\[
 u=\sum_{i=0}^n\zeta^iR_\lambda^{(i)}(\zeta^if-L^iv).
\]
By{} Lemma~\ref{lem1127_5} and~\eqref{eq0712_5}, $u\in \EO^{2}_{p,\varphi;\rho_{b,c}}(\Omega)$ and
\begin{equation}\label{eq0712_8}
 \begin{split}
 \|\sqrt\lambda Du,\lambda u\|
                       _{E_{p,\varphi;\rho_{b,c}}(\Omega)}
 &\le N\big(\|f\|_{E_{p,\varphi;\rho_{b,c}}(\Omega)}
                        +\|v\|_{E^1_{p,\varphi;\rho_{b,c}}(\Omega)}\big).
 \end{split}
\end{equation}
By~\eqref{eq0712_8} with $f=0$,
\[
 \Big\|\sum_{i=0}^n\zeta^iR_\lambda^{(i)}L^iv\Big\|_{E^1_{p,\varphi;\rho_{b,c}}(\Omega)}
 \le N\lambda^{-1/2}\|v\|_{E^1_{p,\varphi;\rho_{b,c}}(\Omega)}.
\]
Take $\lambda_1$ so that $N\lambda_1^{-1/2}\le1/2$. By the contraction principle, \eqref{eq0712_6} has a unique solution. Taking $v=u$ in~\eqref{eq0712_8} and absorbing the last term, we obtain the asserted estimate.
\end{proof}

\begin{proof}[Proof of Theorem~\ref{thm_domain}]
First consider the case $b^i=c=0$. We take $\lambda_1$ to be the larger of the constants in Lemmas~\ref{lem0712_2} and~\ref{lem0712_3}. Let $\lambda\ge\lambda_1$, $u\in \EO^{2}_{p,\varphi;\rho_{b,c}}(\Omega)$ and $f=(\lambda-L)u$. By Lemma~\ref{lem0712_1} and~\eqref{eq1127_9}, we have
\[
 \begin{split}
 \|D^2u,\sqrt\lambda Du,\lambda u\|_{E_{p,\varphi;\rho_{b,c}}(\Omega)}
 &\le N\sum_{i=0}^n
           \|\zeta^if-L^iu\|_{E_{p,\varphi;\rho_{b,c}}(\Omega)}\\
 &\le N\|f\|_{E_{p,\varphi;\rho_{b,c}}(\Omega)}
                 +N\|u\|_{E^1_{p,\varphi;\rho_{b,c}}(\Omega)}.
 \end{split}
\]
By Lemma~\ref{lem0712_3}, $\|u\|_{E^1_{p,\varphi;\rho_{b,c}}(\Omega)}\le N\lambda^{-1/2}\|f\|_{E_{p,\varphi;\rho_{b,c}}(\Omega)}$. This proves~\eqref{eq0712_1} when $b^i=c=0$. The solvability follows from Lemmas~\ref{lem0712_2} and~\ref{lem0712_3}.

For general $b,c$, set $f=(\lambda-L)u$ and apply the estimate to $\lambda u-a^{ij}D_{ij}u=f+b^iD_i u+cu$. By Assumption~\ref{assume b,c domain}, the lower-order terms can be absorbed if we take $\varepsilon_{b,c}$ sufficiently small and $\lambda_1$ sufficiently large,
\[
 N\varepsilon_{b,c}\le\tfrac14,\quad \lambda_1\ge 4NC_{b,c}.
\]
The solvability follows by the method of continuity. The theorem is proved.
\end{proof}
By combining the estimate  of Theorem~\ref{thm_domain} with Lemma~\ref{lem1205_1}, we have an estimate for $\lambda \ge0$.
\begin{corollary}\label{cor1127_1}
Suppose that the hypotheses and smallness conditions of
Theorem~\ref{thm_domain} hold. For $\lambda\ge0$ and
$u\in \EO^{2}_{p,\varphi;\rho_{b,c}}(\Omega)$,
\begin{equation}\label{eq1127_12}
 \|u\|_{E^2_{p,\varphi;\rho_{b,c}}(\Omega)}
 \le N\|(\lambda-L)u\|_{E_{p,\varphi;\rho_{b,c}}(\Omega)}
                         +N\|u\|_{L_1(\Omega)},
\end{equation}
where $ N=N(d,\delta,p,\varphi,\rho_a,\rho_{b,c},C_{b,c},C_\Omega,
     K_\Omega,\rho_0,\operatorname{diam}\Omega)$. Furthermore, the following statements hold.

\textup{(i)} If $I^{(1)}_\varphi(\rho_{b,c})<\infty$, then
	\begin{equation}\label{eq1127_13}
		\|Du\|_{L_\infty(\Omega)}
		\le N\big(\|(\lambda-L)u\|_{E_{p,\varphi;\rho_{b,c}}(\Omega)}
		+\|u\|_{L_1(\Omega)}\big).
	\end{equation}
	
	\textup{(ii)} If $I^{(2)}_\varphi(\rho_{b,c})<\infty$, then
	\begin{equation}\label{eq1127_14}
		\|u\|_{L_\infty(\Omega)}
		\le N\big(\|(\lambda-L)u\|_{E_{p,\varphi;\rho_{b,c}}(\Omega)}
		+\|u\|_{L_1(\Omega)}\big).
	\end{equation}
\end{corollary}
\begin{proof}
Let $\lambda_1$ be as in Theorem~\ref{thm_domain}. Since $\lambda+\lambda_1\ge\lambda_1\ge1$, the left-hand side of~\eqref{eq0712_1} with $\lambda+\lambda_1$ in place of $\lambda$ controls $\|u\|_{E^2_{p,\varphi;\rho_{b,c}}(\Omega)}$. Thus
\[
\|u\|_{E^2_{p,\varphi;\rho_{b,c}}(\Omega)}
  \le N\|(\lambda-L)u\|_{E_{p,\varphi;\rho_{b,c}}(\Omega)}
       +N\lambda_1\|u\|_{E_{p,\varphi;\rho_{b,c}}(\Omega)}.
\]
Using \eqref{eq1127_3} with $N\lambda_1\varepsilon\le1/2$, we absorb $N\lambda_1\varepsilon\|u\|_{E^1_{p,\varphi;\rho_{b,c}}(\Omega)}$ into the left-hand side. This proves \eqref{eq1127_12}.

In cases \textup{(i)} and \textup{(ii)}, by Lemma~\ref{lem1127_2}\textup{(i)} and \textup{(ii)} together with \eqref{eq1127_12}, it follows that \eqref{eq1127_13} and \eqref{eq1127_14} hold.
\end{proof}

\section{Gauges associated with critical Lorentz coefficients}
\label{sec1223_1}
In this section, we use decreasing rearrangements to construct
gauges for the Lorentz data in Section~\ref{sec1226_1}.
The gauges satisfy $I_\varphi^{(m)}(\infty)<\infty$ with $m=1$ for the
estimate of $Du$ and $m=2$ for that of $u$.
We write $\omega_d=|B_1|$.
\subsection{Lorentz spaces}
We recall the facts on rearrangements and Lorentz spaces that we use; see,
for instance, \cite[Section~1.4]{Grafakos2014}. For a measurable function
$f$ on $\bR^d$, the distribution function and the decreasing rearrangement
are
\begin{align}
 \mu_f(t)&=|\{x\in\bR^d:|f(x)|>t\}|,&&t>0,\label{eq1223_1}\\
 f^*(s)&=\inf\{t>0:\mu_f(t)\le s\},&&s>0,\label{eq1223_2}
\end{align}
where $\inf\varnothing=\infty$. They satisfy
\begin{equation}\label{eq1223_3}
 |\{s>0:f^*(s)>t\}|=\mu_f(t),\qquad t>0.
\end{equation}
For $0<p<\infty$ and $0<q\le\infty$, set
\begin{equation}\label{eq1223_4}
 \|f\|_{L_{p,q}}=
 \begin{cases}
 \displaystyle\left(\int_0^\infty
       (s^{1/p}f^*(s))^q\frac{ds}{s}\right)^{1/q},&q<\infty,\\[1ex]
 \displaystyle\sup_{s>0}s^{1/p}f^*(s),&q=\infty,
 \end{cases}
\end{equation}
and $\|f\|_{L_{p,q}(\Omega)}=\|fI_\Omega\|_{L_{p,q}}$ for a domain $\Omega$.
By \eqref{eq1223_3} and Fubini's theorem, for every nonnegative
measurable $g$ and $0<q<\infty$,
\begin{equation}\label{eq1223_5}
 \|g\|_{L_{q,1}}=q\int_0^\infty\mu_g(t)^{1/q}\,dt .
\end{equation}
The Hardy--Littlewood rearrangement inequality (see~\cite[Exercise~1.4.1(b)]{Grafakos2014}) implies, for measurable
$E\subset\bR^d$ and $1\le p<\infty$,
\begin{equation}\label{eq1223_6}
 \int_E|f|^p\,dx\le\int_0^{|E|}\left(f^*(s)\right)^p\,ds.
\end{equation}
With $E=B_r(x)$, this bounds the local $L_p$ averages of $f$ uniformly in
$x$.

\begin{lemma}\label{lem1223_1}
Let $1<p<q<\infty$ and $f\in L_{q,1}(\bR^d)$. For every
$x\in\bR^d$ and $r>0$,
\begin{equation}\label{eq1223_7}
 \dashnorm\mkern2mu f\|_{L_p(B_r(x))}
 \le\dashnorm\mkern2mu f^*\|_{L_p((0,\omega_d r^d))}.
\end{equation}
 Moreover, we have
\begin{equation}\label{eq1223_8}
 \int_0^\infty r^{d/q-1}
       \dashnorm\mkern2mu f^*\|_{L_p((0,\omega_d r^d))}\,dr
 \le N(d,p,q)\|f\|_{L_{q,1}}.
\end{equation}
\end{lemma}
\begin{proof}
The  estimate \eqref{eq1223_7} follows from~\eqref{eq1223_6} directly. Applying Minkowski's inequality to $f^*(s)=\int_0^\infty I_{\{s<\mu_f(a)\}}\,da$, we obtain
\[
 \|f^*\|_{L_p(0,t)}\le\int_0^\infty\min\{t,\mu_f(a)\}^{1/p}\,da
 =\frac1p\int_0^t s^{1/p-1}f^*(s)\,ds .
\]
We use this with $t=\omega_dr^d$ and change the order of integration:
\[
 \begin{gathered}
 \int_0^\infty r^{d/q-1}
          \dashnorm\mkern2mu f^*\|_{L_p((0,\omega_d r^d))}\,dr
 =\frac{\omega_d^{-1/q}}d
       \int_0^\infty t^{1/q-1-1/p}
                  \|f^*\|_{L_p(0,t)}\,dt\\
 {}\le\frac{\omega_d^{-1/q}}{dp}
       \int_0^\infty s^{1/p-1}f^*(s)
                  \int_s^\infty t^{1/q-1-1/p}\,dt\,ds
 =\frac{\omega_d^{-1/q}}{dp(1/p-1/q)}\|f\|_{L_{q,1}} .
 \end{gathered}
\]
This proves \eqref{eq1223_8}.
\end{proof}

We next construct a gauge from a decreasing upper bound for these $L_p$ averages.

\begin{lemma}
	\label{lem1223_2}
	Let $m\in\{1,2\}$, $1<p<\infty$, and
	\[
	0<\alpha<m,
	\qquad
	\alpha<d/p.
	\]
	Let $h:(0,\infty)\to(0,\infty)$ be decreasing, assume that
	$r^{d/p}h(r)$ is increasing, and suppose
	\[
	\int_0^\infty r^{m-1}h(r)\,d r<\infty.
	\]
	Define $\varphi$ by
	\begin{equation}\label{eq1223_9}
		\frac1{\varphi(r)}
		=
		\left(\frac dp-\alpha\right)r^{-\alpha}
		\int_r^\infty s^{\alpha-1}h(s)\,d s,
		\qquad r>0.
	\end{equation}
	Then $\varphi\in\cG_p$ and 
	\begin{equation}\label{eq1223_10}
		\varphi(r)h(r)\leq1,
		\qquad r>0,
	\end{equation}
	and
	\begin{equation}\label{eq1223_11}
		\int_0^\infty\frac{r^{m-1}}{\varphi(r)}\,d r
		=
		\frac{d/p-\alpha}{m-\alpha}
		\int_0^\infty r^{m-1}h(r)\,d r.
	\end{equation}
	Moreover,
	\begin{equation}\label{eq1223_12}
		\frac{\varphi(r)}{\varphi(R)}
		\leq
		\left(\frac rR\right)^\alpha,
		\qquad 0<r\leq R<\infty,
	\end{equation}
	and consequently
	\begin{equation}\label{eq1223_13}
		[\varphi]_{\CZ}\leq\frac1\alpha.
	\end{equation}
	If, in addition, $m=2$ and $1<\alpha<2$, then
	\begin{equation}\label{eq1223_14}
		[\varphi]_{p,2p,1}
		\le N(\alpha)\left(I^{(2)}_\varphi(\infty)\right)^{1/2}.
	\end{equation}
\end{lemma}
\begin{proof}Since
	$r^{d/p}h(r)$ is increasing, 
	it follows that
	\[
	\begin{aligned}
		\frac1{\varphi(r)}
		&\geq
		\left(\frac dp-\alpha\right)r^{-\alpha}
		r^{d/p}h(r)
		\int_r^\infty s^{\alpha-d/p-1}\,d s
		=h(r).
	\end{aligned}
	\]
	This proves \eqref{eq1223_10}.
	
	By the change of variables $s=rt$,
	\begin{equation}\label{eq1223_15}
		\frac1{\varphi(r)}
		=
		\left(\frac dp-\alpha\right)
		\int_1^\infty t^{\alpha-1}h(rt)\,d t.
	\end{equation}
	Observe that, since $h$ is decreasing, \eqref{eq1223_15}
	implies that $1/\varphi$ is decreasing. Also, by \eqref{eq1223_15}, we have
	\[
	\frac{r^{d/p}}{\varphi(r)}
	=
	\left(\frac dp-\alpha\right)
	\int_1^\infty
	t^{\alpha-d/p-1}(rt)^{d/p}h(rt)\,d t,
	\]
	which implies $r^{-d/p}{\varphi(r)}$
	 is decreasing. By this, we have $\varphi\in\cG_p$.
	
	By changing the order of integrals, we see
	\[
	\begin{aligned}
		\int_0^\infty\frac{r^{m-1}}{\varphi(r)}\,d r
		&=
		\left(\frac dp-\alpha\right)
		\int_0^\infty
		r^{m-\alpha-1}
		\int_r^\infty s^{\alpha-1}h(s)\,d s\,d r
		\\
		&=
		\left(\frac dp-\alpha\right)
		\int_0^\infty
		s^{\alpha-1}h(s)
		\int_0^s r^{m-\alpha-1}\,d r\,d s.
	\end{aligned}
	\]
	This proves \eqref{eq1223_11}.
	
	We observe
	\[
	\frac{r^\alpha}{\varphi(r)}
	=
	\left(\frac dp-\alpha\right)
	\int_r^\infty s^{\alpha-1}h(s)\,d s.
	\]
	Hence we obtain \eqref{eq1223_12}.
	By~\eqref{eq1223_12}, $\varphi(r)\int_r^\infty dt/(t\varphi(t))\le\int_r^\infty(r/t)^\alpha\,dt/t=1/\alpha$, which proves~\eqref{eq1223_13}. 
	
	Finally, let $m=2$ and $1<\alpha<2$. For $\rho>0$, the monotonicity of
	$\varphi$ and \eqref{eq1223_12} give
	\[
	I^{(2)}_\varphi(\infty)\ge\frac1{\varphi(\rho)}\int_0^\rho t\,dt
	=\frac{\rho^2}{2\varphi(\rho)}
	\]
	and
	\[
	\varphi(\rho)^{1/2}\int_\rho^\infty\frac{dt}{\varphi(t)}
	\le\frac{\rho^\alpha}{\varphi(\rho)^{1/2}}\int_\rho^\infty t^{-\alpha}\,dt
	=\frac1{\alpha-1}\frac{\rho}{\varphi(\rho)^{1/2}} .
	\]
	Adding the two estimates and taking the supremum over $\rho>0$, we obtain
	\eqref{eq1223_14} with $N(\alpha)=\sqrt2\,\alpha/(\alpha-1)$. The lemma is proved.
\end{proof}

\begin{proposition}
	\label{prop1223_1}
	Let $1<p<d$ and $b\in L_{d,1}(\bR^d)$. Then there exists
	$\varphi\in\cG_p$ such that
	\[
	b\in\dot E_{p,\varphi},
	\qquad
	I_\varphi^{(1)}(\infty)<\infty,
	\qquad
	[\varphi]_{\CZ}<\infty.
	\]
	More precisely, if $b\not\equiv0$, then for every $\alpha\in(0,1)$ one can take $\varphi$ defined by
	\begin{equation}\label{eq1223_16}
		\frac1{\varphi(r)}
		=
		\left(\frac dp-\alpha\right)r^{-\alpha}
		\int_r^\infty s^{\alpha-1}
		\dashnorm\mkern2mu b^*\|_{L_p((0,\omega_d s^d))}\,d s.
	\end{equation}
	For this choice with $b\not\equiv0$, we have
	\begin{equation}\label{eq1223_17}
		\|b\|_{\dot E_{p,\varphi}}\leq1,
		\qquad
		I_\varphi^{(1)}(\infty)
		\leq N(d,p,\alpha)\|b\|_{L_{d,1}},
		\qquad
		[\varphi]_{\CZ}\leq\frac1\alpha.
	\end{equation}
\end{proposition}

\begin{proof}
Suppose $b\not\equiv0${} and put
\[
 h(r)=\dashnorm\mkern2mu b^*\|_{L_p((0,\omega_d r^d))}.
\]
Then $h>0$ is decreasing and $r^{d/p}h(r)$ is increasing.
By~\eqref{eq1223_8} with $q=d$, $h$ is integrable.
Since $0<\alpha<1<d/p$, Lemma~\ref{lem1223_2} with $m=1$ applies to $\varphi$ defined by \eqref{eq1223_16}.
Now \eqref{eq1223_7} and \eqref{eq1223_10} imply
$\|b\|_{\dot E_{p,\varphi}}\le1$, and the remaining bounds in
\eqref{eq1223_17} follow from
\eqref{eq1223_8}, \eqref{eq1223_11} and \eqref{eq1223_13}.
	
If $b=0$ a.e., then we take $\varphi(r)=\max\{r^{1/2},r^{d/p}\}$. The proposition is proved.
\end{proof}

For $b\in L_{d,1}(\bR^d)$, the identity
$\mu_{|b|^2}(t)=\mu_b(\sqrt t)$ implies $(|b|^2)^*=(b^*)^2$. \unskip{} Since $b^*$ is decreasing,
$d\,s^{1/d}b^*(s)\le\int_0^s t^{1/d}b^*(t)\,dt/t\le\|b\|_{L_{d,1}}$.
Consequently,
\begin{equation}\label{eq1223_18}
 \big\||b|^2\big\|_{L_{d/2,1}}
 =\|b\|_{L_{d,2}}^2\le\|b\|_{L_{d,1}}^2.
\end{equation}

We now construct a common gauge for $|b|^2$ and $|c|$ using the decreasing
rearrangement of $|b|^2+|c|$.

\begin{theorem}
	\label{thm1223_1}
	Let $1<p<d/2$, $b\in L_{d,1}(\bR^d)$, and
	$c\in L_{d/2,1}(\bR^d)$. There exists $\varphi\in\cG_p$ such that
	\[
	[\varphi]_{\CZ}+I^{(2)}_\varphi(\infty)+[\varphi]_{p,2p,1}
	\le N\big(d,p,\|b\|_{L_{d,1}},\|c\|_{L_{d/2,1}}\big),
	\]
	and
	\[
	\frac{\varphi(s)}{\varphi(t)}\le\left(\frac st\right)^{3/2},
	\qquad 0<s\le t.
	\]
	In the notation of Assumption~\ref{assume b,c concrete}\textup{(ii)}, one may take $q_b=p_b=2p$, and hence $q_b>p$ and
	$1/p_b+1/q_b=1/p$. Moreover,
	\begin{equation}\label{eq1223_19}
		\|b\|_{\dot E_{2p,\varphi^{1/2}}}\le1,\qquad
		\|c\|_{\dot E_{p,\varphi}}\le1.
	\end{equation}
\end{theorem}\begin{proof}
	First suppose that $b$ and $c$ do not both vanish. Set
	\[
	h(r)=\left(
	\frac{1}{\omega_d r^d}\int_0^{\omega_d r^d}
	\bigl[(|b|^2+|c|)^*(s)\bigr]^p\,ds
	\right)^{1/p},
	\qquad r>0.
	\]
	We note that
	$h$ is decreasing and $r^{d/p}h(r)$ is increasing. By \unskip~\eqref{eq1223_8} with $q=d/2${} and~\eqref{eq1223_18}, it follows that
	\[
		\int_0^\infty r h(r)\,dr
		\le N(d,p)\|\,|b|^2+|c|\,\|_{L_{d/2,1}}
		\le N(d,p)\bigl(\|b\|_{L_{d,1}}^2+\|c\|_{L_{d/2,1}}\bigr).
	\]
	Define
	\begin{equation}\label{eq1223_20}
		\frac{1}{\varphi(r)}
		=\left(\frac dp-\frac32\right)r^{-3/2}
		\int_r^\infty s^{1/2}h(s)\,ds.
	\end{equation}
	Since $3/2<2<d/p$, Lemma~\ref{lem1223_2} with
	$m=2$ and $\alpha=3/2$ gives $\varphi\in\cG_p$ and
	\[
	\varphi(r)h(r)\le1,\qquad
	[\varphi]_{\CZ}\le\frac23,\qquad
	\frac{\varphi(s)}{\varphi(t)}
	\le\left(\frac st\right)^{3/2}
	\quad(0<s\le t).
	\]
	Moreover, by~\eqref{eq1223_11} and
	\eqref{eq1223_14},
	\[
	\begin{aligned}
		I^{(2)}_\varphi(\infty)
		&=\left(\frac{2d}{p}-3\right)\int_0^\infty r h(r)\,dr
		\le N(d,p)\bigl(\|b\|_{L_{d,1}}^2+\|c\|_{L_{d/2,1}}\bigr),\\
		[\varphi]_{p,2p,1}
		&\le N\bigl(I^{(2)}_\varphi(\infty)\bigr)^{1/2}.
	\end{aligned}
	\]
	
	For every ball $B_r(x)$, by~\eqref{eq1223_7}, we obtain
	\[
	\varphi(r)
	\left(\dashint_{B_r(x)}(|b|^2+|c|)^p\,dy\right)^{1/p}
	\le\varphi(r)h(r)\le1.
	\]
	Taking the supremum over $x\in\bR^d$ and $r>0$, we obtain
	$\|\,|b|^2+|c|\,\|_{\dot E_{p,\varphi}}\le1$. In particular,
	\[
	\|b\|_{\dot E_{2p,\varphi^{1/2}}}^2
	=\big\||b|^2\big\|_{\dot E_{p,\varphi}}
	\le1,
	\qquad
	\|c\|_{\dot E_{p,\varphi}}\le1.
	\]
	This proves~\eqref{eq1223_19}.
	
	Finally, if $b=c=0$ a.e., we take
	$\varphi(r)=\max\{r^{3/2},r^{d/p}\}$. Then one can directly check that the conclusion holds. This completes the proof.
\end{proof}

\begin{remark}The choice of $\varphi$ in~\eqref{eq1223_9}
	was motivated by the regularization of the modulus of mean
	oscillation used in~\cite[(2.9) and Remark~2.10]{CDKK2025}.
	There, $\widetilde\omega_A(r)$ is defined by summing
	$\kappa^{i\beta}\omega_A(\min\{\kappa^{-i}r,1\})$ over $i\ge1$.
	In our case, $r^m h(r)$ and $r^m/\varphi(r)$ play the roles of
	$\omega_A(r)$ and $\widetilde\omega_A(r)$, respectively.
\end{remark}

\section{Dirichlet problems on \texorpdfstring{$C^{1,\alpha}$}{C(1,alpha)} domains}
\label{sec1226_1}
Let $\Omega$ be a bounded $C^{1,\alpha}$ domain, $0<\alpha\le1$,
and let $Lu=a^{ij}D_{ij}u+b^iD_i u+cu$ in $\Omega$.
Fix $\rho_a,\rho_{b,c}\in(0,1]$ for the leading and lower-order
coefficients, respectively. We show that the estimate for
$|D^2\psi^z|h$ in Assumption~\ref{assump1127_1} holds under suitable conditions on $p$
and $\varphi$.

For $z\in\partial\Omega$, take the regularized distance as the first
coordinate of $\psi^z$ and put $\phi^z=(\psi^z)^{-1}$. As in
Section~5, we write $D^z=\psi^z(B_{\rho_0}(z))$ and
$D_+^z=D^z\cap\bR^d_+$. We note that $\psi^z$ and $\phi^z$
are $C^\infty$ in $\Omega_{\rho_0}(z)$ and $D_+^z$, respectively,
and $C^{1,\alpha}$ up to the boundary. Increasing the common Lipschitz bound $K_\Omega$ for $\psi^z$ and $\phi^z$
if necessary, we have
\begin{equation}\label{eq1226_1}
	N^{-1}y_1\le\operatorname{dist}(\phi^z(y),\partial\Omega)\le Ny_1,
	\qquad y\in D_+^z,
\end{equation}
and
\begin{subequations}\label{eq1226_2}
	\begin{equation}\label{eq1226_3}
		|D^2\psi^z(x)|
		\le K_\Omega\operatorname{dist}(x,\partial\Omega)^{\alpha-1},
		\qquad x\in\Omega_{\rho_0}(z),
	\end{equation}
	\begin{equation}\label{eq1226_4}
		|D^2\phi^z(y)|
		\le NK_\Omega(y_1)^{\alpha-1},
		\qquad y\in D_+^z,
	\end{equation}
\end{subequations}
where $N=N(d,K_\Omega)$.

Let $u=v\circ\psi^z$. By the chain rule, the coefficient of $D_kv$
in $(Lu)\circ\phi^z$ is
\begin{equation}\label{eq1226_5}
		\widetilde b^k=\widetilde b_0^k+ \widetilde b_1^k,\qquad
		\widetilde b_0^k=(b^iD_i(\psi^z)^k)\circ\phi^z,
		\qquad \widetilde b_1^k=(a^{ij}D_{ij}(\psi^z)^k)\circ\phi^z.
\end{equation}
By~\eqref{eq1226_1}
and~\eqref{eq1226_3},
\begin{equation}\label{eq1226_6}
	|\widetilde b_1(y)|\le N(d,\delta,K_\Omega)y_1^{\alpha-1},
	\qquad y\in D_+^z.
\end{equation}
In view of~\eqref{eq1226_6}, we first estimate
$\|bv\|_{E_{p,\varphi;R}(\bR^d_+)}$ when $|b|\le K_b x_1^{\alpha-1}$.

\begin{lemma}\label{lem1226_1}
	Let $0<\alpha\le1$, $R>0$, and
	\begin{equation}\label{eq1226_7}
		1<p<\infty,\qquad p(1-\alpha)<1.
	\end{equation}
	Let $\varphi\in\cG_p$ and let $b=(b^1,\ldots,b^d)$ be measurable on
	$\bR^d_+$. Suppose that
	\begin{equation}\label{eq1226_8}
		\begin{gathered}
			\frac{\varphi(s)}{\varphi(t)}
			\le K_\varphi\left(\frac{s}{t}\right)^{1-\alpha}
			\quad(0<s\le t\le R),\\
			|b(x)|\le K_b(x_1)^{\alpha-1}\quad(x\in\bR^d_+).
		\end{gathered}
	\end{equation}
	There exists $N=N(d,p,\alpha,K_\varphi)$ such that for $0<r\le R$
	and $v\in E^1_{p,\varphi;R}(\bR^d_+)$, we have
	\begin{equation}\label{eq1226_9}
		\|bv\|_{E_{p,\varphi;R}(\bR^d_+)}
		\le NK_b\left(r^\alpha\|Dv\|_{E_{p,\varphi;R}(\bR^d_+)}
		+r^{\alpha-1}\|v\|_{E_{p,\varphi;R}(\bR^d_+)}\right).
	\end{equation}
\end{lemma}
\begin{proof}
	Fix $0<r\le R$. We extend $b$ by zero outside $\bR^d_+$ and denote
	by $\bar v$ the even extension of $v$ with respect to $x_1$.
	For $z=(z_1,z')\in\bR^d$ and $t>0$, put
	\[
	Q_t(z)=z+(-t,t)^d,\qquad Q'_t(z')=z'+(-t,t)^{d-1}.
	\]
	By~\eqref{eq1226_7}
	and~\eqref{eq1226_8},
	\begin{equation}\label{eq1226_10}
		\dashnorm b\|_{L_p(Q_t(z))}
		\le K_b\left(\frac1{2t}\int_0^{2t}s^{-p(1-\alpha)}\,ds\right)^{1/p}
		\le NK_b t^{\alpha-1}.
	\end{equation}
	Covering $Q_{2t}(\xi)$ by $N(d)$ balls of radius $t$, we obtain
	\begin{equation}\label{eq1226_11}
		\varphi(t)\dashnorm h\|_{L_p(Q_{2t}(\xi))}
		\le N\|h\|_{E_{p,\varphi;R}},\qquad
		\xi\in\bR^d,\quad 0<t\le R.
	\end{equation}
	
	We also use the following inequality. Let $w\in W^1_{p,\loc}(\bR^d)$
	and $s>0$. For almost every $x'$, the function
	$f(\tau)=w(\tau,x')$ belongs to $W_p^1(0,s)$. For $a,\tau\in(0,s)$,
	\[
	|f(\tau)|\le |f(a)|+\int_0^s|f'(\xi)|\,d\xi.
	\]
	Averaging with respect to $a$ and using H\"older's inequality, we have
	\[
	\|f\|_{L_\infty(0,s)}
	\le s^{-1/p}\|f\|_{L_p(0,s)}
	+s^{1-1/p}\|f'\|_{L_p(0,s)}.
	\]
	Since
	\[
	\left(\int_0^s\tau^{-p(1-\alpha)}\,d\tau\right)^{1/p}
	=\frac{s^{\alpha-1+1/p}}{(1-p(1-\alpha))^{1/p}},
	\]
	we obtain
	\begin{equation}\label{eq1226_12}
		\|\tau^{\alpha-1}w(\tau,x')\|_{L_p(0,s)}
		\le N\left(
		s^\alpha\|D_1w(\cdot,x')\|_{L_p(0,s)}
		+s^{\alpha-1}\|w(\cdot,x')\|_{L_p(0,s)}\right).
	\end{equation}
	
	Fix $z=(z_1,z')\in\bR^d_+$ and put $z_0=(0,z')$.
	First, we consider the case $0<t\le r$. Take a nonnegative
	$\eta\in C_0^\infty(B_1)$ with integral one and put
	$\eta_s(x)=s^{-d}\eta(x/s)$ and $\bar v_s=\eta_s*\bar v$.
	Let $s_0=t$, $s_{j+1}=2s_j\wedge r$, and let $m$ be the least
	nonnegative integer for which $s_m=r$. We write
	\begin{equation}\label{eq1226_13}
		\bar v=(\bar v-\bar v_t)
		+\sum_{j=0}^{m-1}(\bar v_{s_j}-\bar v_{s_{j+1}})+\bar v_r.
	\end{equation}
	
	Put $w=\bar v-\bar v_t$. We have
	\[
		w(x)
		=\int_{B_t}\eta_t(y)
		\bigl(\bar v(x)-\bar v(x-y)\bigr)\,dy
		=\int_{B_t}\eta_t(y)\int_0^1
		y^iD_i\bar v(x-\theta y)\,d\theta\,dy.
	\]
	For $x\in Q_t(\xi)$, $y\in B_t$, and $0\le\theta\le1$,
	$x-\theta y\in Q_{2t}(\xi)$. By Minkowski's inequality and
	$D_1w=D_1\bar v-\eta_t*D_1\bar v$,
	\begin{equation}\label{eq1226_14}
			\|w\|_{L_p(Q_t(\xi))}
			\le Nt\|D\bar v\|_{L_p(Q_{2t}(\xi))},\qquad
			\|D_1w\|_{L_p(Q_t(\xi))}
			\le N\|D_1\bar v\|_{L_p(Q_{2t}(\xi))}.
	\end{equation}
	Since $Q_t(z)\cap\{0<x_1<t\}\subset(0,t)\times Q'_t(z')$,
	applying~\eqref{eq1226_12} with $s=t$
	and integrating with respect to $x'$, we obtain
	\[
	\begin{aligned}
		\|bw\|_{L_p(Q_t(z)\cap\{0<x_1<t\})}
		&\le NK_b\big(t^\alpha\|D_1w\|_{L_p(Q_t(z_0))}
		+t^{\alpha-1}\|w\|_{L_p(Q_t(z_0))}\big)\\
		&\le NK_b t^\alpha\|D\bar v\|_{L_p(Q_{2t}(z_0))},
	\end{aligned}
	\]
	where in the last inequality we used~\eqref{eq1226_14}.
	On the other hand, since $|b|\le K_bt^{\alpha-1}$ for $x_1\ge t$,
	\[
		\|bw\|_{L_p(Q_t(z)\cap\{x_1\ge t\})}
		\le K_b t^{\alpha-1}\|w\|_{L_p(Q_t(z))}
		\le NK_b t^\alpha\|D\bar v\|_{L_p(Q_{2t}(z))}.
	\]
	Adding the last two inequalities and using~\eqref{eq1226_11},
	we obtain
	\begin{equation}\label{eq1226_15}
		\varphi(t)\dashnorm b(\bar v-\bar v_t)\|_{L_p(Q_t(z))}
		\le NK_b t^\alpha\|D\bar v\|_{E_{p,\varphi;R}}.
	\end{equation}
	
	Next, for $j=0,\ldots,m-1$, we have
	\[
	\begin{aligned}
		\bar v_{s_j}(x)-\bar v_{s_{j+1}}(x)
		&=\int_{B_1}\eta(y)
		\bigl(\bar v(x-s_jy)-\bar v(x-s_{j+1}y)\bigr)\,dy\\
		&=\int_{s_j}^{s_{j+1}}\int_{B_1}
		\eta(y)y^iD_i\bar v(x-\tau y)\,dy\,d\tau.
	\end{aligned}
	\]
	Changing variables $\xi=x-\tau y$ and using H\"older's inequality,
	we obtain
	\[
	\begin{aligned}
		|\bar v_{s_j}(x)-\bar v_{s_{j+1}}(x)|
		&\le N\int_{s_j}^{s_{j+1}}\dashnorm D\bar v\|_{L_p(B_\tau(x))}\,d\tau\\
		&\le N\|D\bar v\|_{E_{p,\varphi;R}}
		\int_{s_j}^{s_{j+1}}\frac{d\tau}{\varphi(\tau)}
		\le N\frac{s_j}{\varphi(s_j)}\|D\bar v\|_{E_{p,\varphi;R}}.
	\end{aligned}
	\]
	Here we used $s_{j+1}\le2s_j$ and the monotonicity of $\varphi$.
	Since $t\le s_j\le r$, by~\eqref{eq1226_8},
	\begin{equation}\label{eq1226_16}
		\varphi(t)t^{\alpha-1}\sum_{j=0}^{m-1}\frac{s_j}{\varphi(s_j)}
		\le K_\varphi\sum_{j=0}^{m-1}s_j^\alpha
		\le\frac{K_\varphi r^\alpha}{1-2^{-\alpha}}.
	\end{equation}
	Hence, by~\eqref{eq1226_10}{} and~\eqref{eq1226_16},
	\[
	\varphi(t)\sum_{j=0}^{m-1}
	\dashnorm b(\bar v_{s_j}-\bar v_{s_{j+1}})\|_{L_p(Q_t(z))}
	\le NK_b r^\alpha\|D\bar v\|_{E_{p,\varphi;R}}.
	\]
	
	Finally, we have
	\[
	|\bar v_r(x)|\le N\dashnorm\bar v\|_{L_p(B_r(x))}
	\le\frac{N}{\varphi(r)}\|\bar v\|_{E_{p,\varphi;R}}.
	\]
	By~\eqref{eq1226_10} and~\eqref{eq1226_8},
	\[
	\varphi(t)\dashnorm b\bar v_r\|_{L_p(Q_t(z))}
	\le NK_b\frac{\varphi(t)t^{\alpha-1}}{\varphi(r)}
	\|\bar v\|_{E_{p,\varphi;R}}
	\le NK_b r^{\alpha-1}\|\bar v\|_{E_{p,\varphi;R}}.
	\]
	Using the estimates for the three terms on the right-hand side
	of~\eqref{eq1226_13}, we obtain
	\begin{equation}\label{eq1226_17}
		\varphi(t)\dashnorm b\bar v\|_{L_p(Q_t(z))}
		\le NK_b\big(r^\alpha\|D\bar v\|_{E_{p,\varphi;R}}
		+r^{\alpha-1}\|\bar v\|_{E_{p,\varphi;R}}\big).
	\end{equation}
	
	Let $r<t\le R$. We write
	\[
	b_0=bI_{\{0<x_1<r\}},\qquad b_1=bI_{\{x_1\ge r\}}.
	\]
	Since $|b_1|\le K_b r^{\alpha-1}$, we have
	\[
	\varphi(t)\dashnorm b_1\bar v\|_{L_p(Q_t(z))}
	\le K_b r^{\alpha-1}\varphi(t)\dashnorm\bar v\|_{L_p(Q_t(z))}
	\le NK_b r^{\alpha-1}\|\bar v\|_{E_{p,\varphi;R}}.
	\]
	By~\eqref{eq1226_12} with $s=r$ and
	$(0,r)\times Q'_t(z')\subset Q_t(z_0)$, we have
	\[
	\|b_0\bar v\|_{L_p(Q_t(z))}
	\le NK_b\big(r^\alpha\|D_1\bar v\|_{L_p(Q_t(z_0))}
	+r^{\alpha-1}\|\bar v\|_{L_p(Q_t(z_0))}\big).
	\]
	Multiplying both sides by $\varphi(t)|Q_t|^{-1/p}$, using
	\eqref{eq1226_11}, and adding the estimate for $b_1\bar v$,
	we obtain~\eqref{eq1226_17} also for $r<t\le R$.
	
	By even reflection,
	\[
	\|\bar v\|_{E_{p,\varphi;R}}
	\le 2^{1/p}\|v\|_{E_{p,\varphi;R}(\bR^d_+)},
	\qquad
	\|D\bar v\|_{E_{p,\varphi;R}}
	\le 2^{1/p}\|Dv\|_{E_{p,\varphi;R}(\bR^d_+)}.
	\]
	Since $B_t(z)\subset Q_t(z)$, taking the supremum over $z\in\bR^d_+$
	and $0<t\le R$ in~\eqref{eq1226_17}, we
	obtain~\eqref{eq1226_9}.
\end{proof}

We now apply Lemma~\ref{lem1226_1} with the weight
$y_1^{\alpha-1}$ to estimate $|D^2\psi^z|h$.

\begin{lemma}\label{lem1226_2}
	Let $1<p<\infty$, $p(1-\alpha)<1$, and $\varphi\in\cG_p$.
	Suppose that for some $\kappa\ge1-\alpha$ and $K_\varphi\ge1$,
	\begin{equation}\label{eq1226_18}
		\frac{\varphi(s)}{\varphi(t)}
		\le K_\varphi\left(\frac{s}{t}\right)^\kappa,
		\qquad 0<s\le t<\infty.
	\end{equation}
	Then, for $z\in\partial\Omega$, $0<t\le\rho_0$, and
	$h\in E^1_{p,\varphi;\rho_0}(\Omega_{\rho_0}(z))$ whose support
	is away from $\partial B_{\rho_0}(z)$, we have
	\begin{equation}\label{eq1226_19}
			\big\||D^2\psi^z|h\big\|_{E_{p,\varphi;\rho_0}(\Omega_{\rho_0}(z))}
			\le Nt^\alpha
			\|Dh\|_{E_{p,\varphi;\rho_0}(\Omega_{\rho_0}(z))}
			+Nt^{\alpha-1}
			\|h\|_{E_{p,\varphi;\rho_0}(\Omega_{\rho_0}(z))},
	\end{equation}
	where $N=N(d,p,\alpha,K_\varphi,K_\Omega)$. In particular, for any
	$\varepsilon_\Omega\in(0,1]$, Assumption~\ref{assump1127_1} holds with
	\[
	C_\Omega=C_\Omega(d,p,\alpha,K_\varphi,K_\Omega,\rho_0,
	\varepsilon_\Omega)\ge1.
	\]
\end{lemma}
\begin{proof}
	Fix $z\in\partial\Omega$ and put $\hat h=(h\circ\phi^z)I_{D_+^z}$
	on $\bR^d_+$. Since $h$ vanishes near $\partial B_{\rho_0}(z)$,
	$h\circ\phi^z$ vanishes near $\partial D^z\cap\bR^d_+$. Hence
	\[
	D_i\hat h=((D_jh)\circ\phi^z)D_i(\phi^z)^j I_{D_+^z}
	\quad\text{a.e. in }\bR^d_+.
	\]
	Using the bound $|D\phi^z|\le N(d)K_\Omega$ and the estimates
	for composition and zero extension in Lemmas~\ref{lem1127_3}
	and~\ref{lem0612_2} at radius $\rho_0$, we have
	\[
		\|\hat h\|_{E_{p,\varphi;\rho_0}(\bR^d_+)}
		\le N\|h\|_{E_{p,\varphi;\rho_0}(\Omega_{\rho_0}(z))},\qquad
		\|D\hat h\|_{E_{p,\varphi;\rho_0}(\bR^d_+)}
		\le N\|Dh\|_{E_{p,\varphi;\rho_0}(\Omega_{\rho_0}(z))}.
	\]
	
	Since $\kappa\ge1-\alpha$, it follows
	from~\eqref{eq1226_18} that
	\eqref{eq1226_8} holds with
	$b(y)=y_1^{\alpha-1}e_1$, $K_b=1$, and $R=\rho_0$.
	Also, by~\eqref{eq1226_1}
	and~\eqref{eq1226_3},
	\[
	|D^2\psi^z(\phi^z(y))|\le NK_\Omega y_1^{\alpha-1},
	\qquad y\in D_+^z.
	\]
	Using Lemma~\ref{lem1127_3} with $y=\psi^z(x)$ and applying
	\eqref{eq1226_9} to $\hat h$ with $r=t$,
	we obtain
	\[
	\begin{aligned}
		\big\||D^2\psi^z|h\big\|_{E_{p,\varphi;\rho_0}(\Omega_{\rho_0}(z))}
		&\le N\|y_1^{\alpha-1}\hat h\|_{E_{p,\varphi;\rho_0}(\bR^d_+)}\\
		&\le Nt^\alpha\|D\hat h\|_{E_{p,\varphi;\rho_0}(\bR^d_+)}
		+Nt^{\alpha-1}\|\hat h\|_{E_{p,\varphi;\rho_0}(\bR^d_+)}\\
		&\le Nt^\alpha\|Dh\|_{E_{p,\varphi;\rho_0}(\Omega_{\rho_0}(z))}
		+Nt^{\alpha-1}\|h\|_{E_{p,\varphi;\rho_0}(\Omega_{\rho_0}(z))}.
	\end{aligned}
	\]
	This proves~\eqref{eq1226_19}. Taking
	$t=\rho_0\wedge(\varepsilon_\Omega/N)^{1/\alpha}$ and
	$C_\Omega=1+Nt^{\alpha-1}$, we obtain the desired estimate since $Nt^\alpha\le\varepsilon_\Omega$.
\end{proof}

We first consider the case $b^i=c=0$. In the following lemma,
we specify how the constants in the global Morrey estimate~\eqref{eq0712_1} depend on $\varphi$
and on the radius in the Morrey norm.

\begin{lemma}\label{lem1226_3}
	Let $0<\alpha<1$, $1<p<\infty$, $p(1-\alpha)<1$, and
	$\varphi\in\cG_p$. Suppose that~\eqref{eq1226_18}
	holds with $\kappa\ge1-\alpha$ and $K_\varphi\ge1$.
	There are positive constants
	\[
	\begin{aligned}
		\theta&=\theta(d,\delta,p,\alpha,\kappa,K_\varphi,K_\Omega,
		\rho_0,\operatorname{diam}\Omega),\\
		N&=N(d,\delta,p,\alpha,\kappa,K_\varphi,K_\Omega,
		\rho_0,\operatorname{diam}\Omega),\\
		\lambda_1&=\lambda_1(d,\delta,p,\alpha,\kappa,K_\varphi,K_\Omega,
		\rho_0,\operatorname{diam}\Omega,\rho_a)\ge1
	\end{aligned}
	\]
	such that under the mean oscillation condition $a^\sharp_{\rho_a}\le\theta$ of Assumption~\ref{assumption 12.12.3},
	for $R>0$, $\lambda\ge\max\{\lambda_1,NR^{-2}\}$, and
	$u\in\EO^2_{p,\varphi;R}(\Omega)$, we have
	\begin{equation}\label{eq1226_20}
		\|D^2u,\sqrt\lambda Du,\lambda u\|_{E_{p,\varphi;R}(\Omega)}
		\le N\|(\lambda-a^{ij}D_{ij})u\|_{E_{p,\varphi;R}(\Omega)}.
	\end{equation}
	Moreover, for such $\lambda$ and $f\in E_{p,\varphi;R}(\Omega)$,
	there is a unique $u\in\EO^2_{p,\varphi;R}(\Omega)$ satisfying
	$(\lambda-a^{ij}D_{ij})u=f$ in $\Omega$.
\end{lemma}
\begin{proof}
	First, let $R=1$. By the definition of $[\varphi]_{\CZ}$ and~\eqref{eq1226_18},
	\[
	[\varphi]_{\CZ}
	\le K_\varphi\sup_{\rho>0}\rho^\kappa
	\int_\rho^\infty\frac{dt}{t^{1+\kappa}}
	=K_\varphi/\kappa.
	\]
	By~\eqref{eq1226_18}, in the proof of Lemma~\ref{lem0628_1}
	we may take $\varepsilon=\kappa$ and $N_0=K_\varphi$ in~\eqref{eq0626_3}.
	Taking $d-\min\{d/4,p\kappa/2\}$ as the exponent of the weight,
	we obtain~\eqref{eq0920_6} with $N=N(d,p,\kappa,K_\varphi)$.
	For fixed constants in the form bounds, the odd extension in the proof of
	Theorem~\ref{thm1028_3} and the localization in the proof of
	Theorem~\ref{thm_domain} introduce no further dependence on $\varphi$.
	Thus we can choose $\theta$ and $\varepsilon_\Omega$ uniformly and then
	take $C_\Omega$ as in Lemma~\ref{lem1226_2}.
	Applying Theorem~\ref{thm_domain}
	with $b^i=c=0$ and $\rho_{b,c}=1$, we obtain
	\eqref{eq1226_20} for $R=1$ with the stated
	dependence of the constants. Increasing $\lambda_1$ if necessary,
	we obtain the solvability for $\lambda\ge\lambda_1$ as well.
	
	Let $0<R<1$ and put $f=(\lambda-a^{ij}D_{ij})u$.
	Fix $x\in\Omega$ and take $\zeta\in C_0^\infty(B_{2R}(x))$
	such that $\zeta=1$ on $B_R(x)$ and $|D^k\zeta|\le NR^{-k}$,
	$k=0,1,2$. We have
	\[
	(\lambda-a^{ij}D_{ij})(\zeta u)
	=\zeta f-2a^{ij}D_i\zeta D_j u-a^{ij}D_{ij}\zeta\,u.
	\]
	We apply the estimate for $R=1$ to $\zeta u$ and extend the three terms on the right
	by zero as in Lemma~\ref{lem0612_2}.
	Since they are supported in $B_{2R}(x)$, we bound their norms at radius one by those at $2R$ using Lemma~\ref{lem_0804_1}
	and then by those at $R$ using Lemma~\ref{lem0612_1}.
	Taking the supremum
	over $x\in\Omega$ and $0<\rho\le R$, we obtain
	\[
		\|D^2u,\sqrt\lambda Du,\lambda u\|_{E_{p,\varphi;R}(\Omega)}
		\le N\|f\|_{E_{p,\varphi;R}(\Omega)}
		+NR^{-1}\|Du\|_{E_{p,\varphi;R}(\Omega)}
		+NR^{-2}\|u\|_{E_{p,\varphi;R}(\Omega)}.
	\]
	Taking $\lambda\ge\max\{\lambda_1,4N^2R^{-2},2NR^{-2}\}$,
	we absorb the last two terms into the left-hand side.
	This proves~\eqref{eq1226_20} for $0<R<1$.
	
	For $R\ge1$, by Lemma~\ref{lem0612_1},
	\[
	\|g\|_{E_{p,\varphi;1}(\Omega)}
	\le\|g\|_{E_{p,\varphi;R}(\Omega)}
	\le(1+2\operatorname{diam}\Omega)^{d/p}\|g\|_{E_{p,\varphi;1}(\Omega)}.
	\]
	Hence~\eqref{eq1226_20} follows from the case $R=1$.
	By the same lemma, for each $R>0$ the spaces
	$E_{p,\varphi;R}(\Omega)$ and $\EO^2_{p,\varphi;R}(\Omega)$ coincide
	with the corresponding spaces for $R=1$. This proves the solvability
	and uniqueness.
\end{proof}

\subsection{Morrey estimates for power gauges}

For $0<\beta\le d/p$, put $\varphi_\beta(\rho)=\rho^\beta$.
We write $E_{p,\beta,r}(\Omega)$ for $E_{p,\varphi_\beta;r}(\Omega)$
and use the same notation for $E^m_{p,\beta,r}(\Omega)$
and $\EO^m_{p,\beta,r}(\Omega)$. By definition,
\begin{equation}\label{eq1226_21}
	\|g\|_{E_{p,\beta,r}(\Omega)}
	=\sup_{\substack{x\in\Omega\\0<\rho\le r}}
	\rho^\beta\dashnorm gI_\Omega\|_{L_p(B_\rho(x))}.
\end{equation}

We now take $\varphi=\varphi_\beta$.
For related conditions on $b$ and $c$ in the parabolic case on $\bR^{d+1}$,
see Krylov~\cite[Assumptions~3.2 and~3.3, Theorem~3.5]{Krylov2025Parabolic}.

\begin{theorem}\label{thm1226_1}
	Let $0<\alpha\le1$, $1<p<\infty$, $p(1-\alpha)<1$, and $0<\beta\le d/p$. Suppose that one of the following conditions holds.
	\begin{enumerate}[label=(\roman*)]
		\item $0<\beta<1$, $\beta\ge1-\alpha$, and
		$b,c\in E_{p,\beta,\rho_{b,c}}(\Omega)$.
		\item $1<\beta<2$ and
		\[
		b\in E_{p\beta,1,\rho_{b,c}}(\Omega),\qquad
		c\in E_{p,\beta,\rho_{b,c}}(\Omega).
		\]
		\item $2<\beta\le d/p$ and
		\[
		b\in E_{p\beta,1,\rho_{b,c}}(\Omega),\qquad
		c\in E_{p\beta/2,2,\rho_{b,c}}(\Omega).
		\]
	\end{enumerate}
	Put
	\[
	M=\begin{cases}
		\|b\|_{E_{p,\beta,\rho_{b,c}}(\Omega)}
		+\|c\|_{E_{p,\beta,\rho_{b,c}}(\Omega)} &\text{in case \textup{(i)}},\\
		\|c\|_{E_{p,\beta,\rho_{b,c}}(\Omega)} &\text{in case \textup{(ii)}},\\
		0 &\text{in case \textup{(iii)}} .
	\end{cases}
	\]
	There are positive constants $\theta$, $\check b$, $\check c$, and $N$
	depending only on $d,\delta,p,\alpha,\beta,K_\Omega,\rho_0$,
	and $\operatorname{diam}\Omega$ with the following property.
	Suppose that Assumption~\ref{assumption 12.12.3} holds with $a^\sharp_{\rho_a}\le\theta$,
	that in cases \textup{(ii)} and \textup{(iii)}
	\begin{equation}\label{eq1226_22}
		\|b\|_{E_{p\beta,1,\rho_{b,c}}(\Omega)}\le\check b,
	\end{equation}
	and that in case \textup{(iii)}
	\begin{equation}\label{eq1226_23}
		\|c\|_{E_{p\beta/2,2,\rho_{b,c}}(\Omega)}\le\check c .
	\end{equation}
	Then there exists
	\[
	\lambda_1=\lambda_1(d,\delta,p,\alpha,\beta,K_\Omega,\rho_0,
	\operatorname{diam}\Omega,\rho_a,\rho_{b,c},M)\ge1
	\]
	such that for $\lambda\ge\lambda_1$ and
	$u\in\EO^2_{p,\beta,\rho_{b,c}}(\Omega)$, we have
	\begin{equation}\label{eq1226_24}
		\|D^2u,\sqrt\lambda Du,\lambda u\|_{E_{p,\beta,\rho_{b,c}}(\Omega)}
		\le N\|(\lambda-L)u\|_{E_{p,\beta,\rho_{b,c}}(\Omega)}.
	\end{equation}
	Moreover, for $\lambda\ge\lambda_1$ and $f\in E_{p,\beta,\rho_{b,c}}(\Omega)$,
	there is a unique $u\in\EO^2_{p,\beta,\rho_{b,c}}(\Omega)$ satisfying
	\begin{equation}\label{eq1226_25}
		(\lambda-L)u=f\quad\text{in }\Omega.
	\end{equation}
\end{theorem}
\begin{proof}
	In all three cases $p(1-\alpha)<1$ and $\beta\ge 1-\alpha$.
	Since $[\varphi_\beta]_{\CZ}=1/\beta$ and
	$\varphi_\beta(s)/\varphi_\beta(t)=(s/t)^\beta$, by
	Lemma~\ref{lem1226_2},
	the boundary estimate in Assumption~\ref{assump1127_1} holds with any
	$\varepsilon_\Omega\in(0,1]$. Thus, to apply Theorem~\ref{thm_domain},
	it suffices to verify the estimate for $b^iD_i u$ and $cu$ in Assumption~\ref{assume b,c domain}.
	
	Let $\bar u$ be the extension of $u$ in Lemma~\ref{lem1127_1}
	and extend $b,c$ by zero outside $\Omega$. By Lemma~\ref{lem0612_2},
	the Morrey norms of $b,c$ at the same radius are comparable before and after extension.
	Fix $\varepsilon>0$. We apply
	Proposition~\ref{prop0920_1} with
	$\varepsilon_{b,c}=\varepsilon$ to these extensions. We note that
	\begin{equation}\label{eq1226_26}
		I_{\varphi_\beta}^{(j)}(\rho)
		=\int_0^\rho t^{j-1-\beta}\,dt
		=\begin{cases}
			\rho^{j-\beta}/(j-\beta),&j>\beta,\\
			\infty,&j\le\beta.
		\end{cases}
	\end{equation}
	
	First, consider case \textup{(i)}. Since $\beta<1$, by~\eqref{eq1226_26},
	\[
		I_{\varphi_\beta}^{(1)}(\rho_{b,c})\|b\|_{E_{p,\beta,\rho_{b,c}}}
		+I_{\varphi_\beta}^{(2)}(\rho_{b,c})\|c\|_{E_{p,\beta,\rho_{b,c}}}
		\le N(d,p)\left(\frac{\rho_{b,c}^{1-\beta}}{1-\beta}
		+\frac{\rho_{b,c}^{2-\beta}}{2-\beta}\right)M.
	\]
	Thus both integrals are finite and Assumption~\ref{assume b,c concrete}\textup{(i)} holds.
	
	Next, in case \textup{(ii)}, we have
	$I_{\varphi_\beta}^{(1)}(\rho_{b,c})=\infty$ and
	$I_{\varphi_\beta}^{(2)}(\rho_{b,c})<\infty$. Take
	$q_b=p\beta/(\beta-1)$. Since
	$\rho^{\beta-j}\int_\rho^\infty t^{j-1-\beta}\,dt=1/(\beta-j)$
	for $\beta>j$, we have
	\[
	\frac1{p\beta}+\frac1{q_b}=\frac1p,\qquad
	\varphi_\beta^{1-p/q_b}=\varphi_1,\qquad
	[\varphi_\beta]_{p,q_b,1}=1+\frac1{\beta-1}.
	\]
	By~\eqref{eq1226_22},
	\[
	\|b\|_{E_{p\beta,1,\rho_{b,c}}}\le N(d,p\beta)\check b,\qquad
	I_{\varphi_\beta}^{(2)}(\rho_{b,c})\|c\|_{E_{p,\beta,\rho_{b,c}}}
	\le N(d,p)\frac{\rho_{b,c}^{2-\beta}}{2-\beta}M.
	\]
	Since the bound for $c$ is finite, we take $\check b$ sufficiently small and apply
	Proposition~\ref{prop0920_1}\textup{(ii)}.
	
	Finally, in case \textup{(iii)}, we have
	$I_{\varphi_\beta}^{(2)}(\rho_{b,c})=\infty$. For $j=1,2$, put
	$q_j=p\beta/(\beta-j)$. Then
	\[
	\frac{j}{p\beta}+\frac1{q_j}=\frac1p,\qquad
	\varphi_\beta^{1-p/q_j}=\varphi_j,\qquad
	[\varphi_\beta]_{p,q_j,j}=1+\frac1{\beta-j}.
	\]
	By~\eqref{eq1226_22} and
	\eqref{eq1226_23}, we have
	\[
	\|b\|_{E_{p\beta,1,\rho_{b,c}}}\le N(d,p\beta)\check b,\qquad
	\|c\|_{E_{p\beta/2,2,\rho_{b,c}}}\le N(d,p\beta/2)\check c.
	\]
	Taking $\check b$ and $\check c$ sufficiently small, we apply
	Proposition~\ref{prop0920_1}\textup{(iii)}
	with $q_b=q_1$ and $q_c=q_2$.
	
	Thus, in all three cases, applying the whole-space estimate to $\bar u$
	and using Lemma~\ref{lem1127_1} with $k=2,0$, we obtain
	\[
	\begin{split}
		\|b^iD_i u\|_{E_{p,\beta,\rho_{b,c}}(\Omega)}
		+\|cu\|_{E_{p,\beta,\rho_{b,c}}(\Omega)}
		&\le\varepsilon\|D^2\bar u\|_{E_{p,\beta,\rho_{b,c}}}
		+N_\varepsilon\|\bar u\|_{E_{p,\beta,\rho_{b,c}}}\\
		&\le N\varepsilon\|u\|_{E^2_{p,\beta,\rho_{b,c}}(\Omega)}
		+N_\varepsilon\|u\|_{E_{p,\beta,\rho_{b,c}}(\Omega)}.
	\end{split}
	\]
	Here $N$ is independent of $\varepsilon$. In cases \textup{(ii)} and
	\textup{(iii)}, $\check b$ depends only on $d,p,\beta$, and $\varepsilon$.
	The same holds for $\check c$ in case \textup{(iii)}.
	Estimating the first derivatives by Lemma~\ref{lem_0818_2} and absorbing
	a small multiple of $\|u\|_{E^2_{p,\beta,\rho_{b,c}}(\Omega)}$ into the left-hand side, we have
	\[
	\|u\|_{E^2_{p,\beta,\rho_{b,c}}(\Omega)}
	\le N\big(\|D^2u\|_{E_{p,\beta,\rho_{b,c}}(\Omega)}
	+\|u\|_{E_{p,\beta,\rho_{b,c}}(\Omega)}\big).
	\]
	Hence, replacing $\varepsilon$ by $\varepsilon/N$ above with $N$ sufficiently large
	and choosing $\check b$ and $\check c$ accordingly whenever required,
	we obtain
	\begin{equation}\label{eq1226_27}
			\|b^iD_i u\|_{E_{p,\beta,\rho_{b,c}}(\Omega)}
			+\|cu\|_{E_{p,\beta,\rho_{b,c}}(\Omega)}
			\le\varepsilon\|D^2u\|_{E_{p,\beta,\rho_{b,c}}(\Omega)}
			+N_\varepsilon\|u\|_{E_{p,\beta,\rho_{b,c}}(\Omega)}.
	\end{equation}
	Here $N_\varepsilon$ depends only on $d,p,\beta,K_\Omega,\rho_0$,
	$\operatorname{diam}\Omega,\rho_{b,c},M$, and $\varepsilon$.
	Taking $\varepsilon=\varepsilon_{b,c}$ as required in Theorem~\ref{thm_domain},
	we obtain~\eqref{eq1226_24}. Increasing $\lambda_1$ if necessary, we also
	obtain the solvability and uniqueness from the same theorem.
\end{proof}

\begin{remark}\label{rmk1228_1}
	In case \textup{(i)}, the assumptions on
	$b$ and $c$ are the same as in
	Lieberman~\cite[(5.1)--(5.2)]{Lieberman2003}.
	In cases \textup{(ii)} and \textup{(iii)}, we replace
	$b\in L_d(\Omega)$ by~\eqref{eq1226_22}.
	In case \textup{(iii)}, we also replace
	$c\in L_{d/2}(\Omega)$ by~\eqref{eq1226_23}.
	By H\"older's inequality and the absolute continuity of the
	integral, the above integrability conditions imply
	\eqref{eq1226_22} and~\eqref{eq1226_23}, respectively,
	for sufficiently small $\rho_{b,c}$.
	The converse implications do not hold. Indeed, in $B_1$,
	we may take $b(x)=\varepsilon x/|x|^2$ in both cases,
	with $c=0$ in case \textup{(ii)} and
	$c(x)=\varepsilon/|x|^2$ in case \textup{(iii)}
	for sufficiently small $\varepsilon>0$.
\end{remark}

We next consider the case $\beta=d/p$. For $b\in L_d(\Omega)$
and $c\in L_{d/2}(\Omega)$, we impose the smallness conditions only
on the parts of $b$ and $c$ where $|b|>M$ and $|c|>M$, respectively.

\begin{proposition}\label{prop1226_1}
	Let $0<\alpha<1$, $1<p<\min\{d/2,1/(1-\alpha)\}$,
	$b\in L_d(\Omega)$, and $c\in L_{d/2}(\Omega)$.
	There are positive constants $\theta,\varepsilon$, and $N$ depending
	only on $d,\delta,p,\alpha,K_\Omega,\rho_0$, and
	$\operatorname{diam}\Omega$ with the following property.
	Suppose that Assumption~\ref{assumption 12.12.3} holds with
	$a^\sharp_{\rho_a}\le\theta$ and that $M\ge1$ satisfies
	\begin{equation}\label{eq1226_28}
		\|bI_{\{|b|>M\}}\|_{L_d(\Omega)}
		+\|cI_{\{|c|>M\}}\|_{L_{d/2}(\Omega)}\le\varepsilon.
	\end{equation}
	Then there exists
	\[
	\lambda_1=\lambda_1(d,\delta,p,\alpha,K_\Omega,\rho_0,
	\operatorname{diam}\Omega,\rho_a,M)\ge1
	\]
	such that for $\lambda\ge\lambda_1$ and $u\in\WO_p^2(\Omega)$,
	we have
	\begin{equation}\label{eq1226_29}
		\|D^2u,\sqrt\lambda Du,\lambda u\|_{L_p(\Omega)}
		\le N\|(\lambda-L)u\|_{L_p(\Omega)}.
	\end{equation}
	Moreover, for $\lambda\ge\lambda_1$ and $f\in L_p(\Omega)$, there is
	a unique $u\in\WO_p^2(\Omega)$ satisfying $(\lambda-L)u=f$ in $\Omega$.
\end{proposition}
\begin{proof}
	Take $\varphi(\rho)=\rho^{d/p}$ and $\rho_{b,c}=1$ in
	Theorem~\ref{thm_domain}. Since $\Omega$ is bounded, the norms at radius one and over all radii
	are equivalent by Lemma~\ref{lem0612_1}. Thus, by the definition of the spaces with zero boundary values,
	\[
	E_{q,d/q,1}(\Omega)=L_q(\Omega)\quad(q=p,d,d/2),\qquad
	\EO^2_{p,d/p,1}(\Omega)=\WO_p^2(\Omega)
	\]
	with equivalent norms. Since $p(1-\alpha)<1$ and $d/p>2$,
	the boundary estimate in Assumption~\ref{assump1127_1} follows from
	Lemma~\ref{lem1226_2}.
	
	Put $b_M=bI_{\{|b|>M\}}$ and $c_M=cI_{\{|c|>M\}}$.
	Let $\varepsilon_{b,c}$ be the coefficient of $\|D^2u\|_{E_{p,d/p,1}(\Omega)}$ allowed by Theorem~\ref{thm_domain}, with $\varepsilon_{b,c}\le1$. Since
	$p\beta=d$ and $p\beta/2=d/2$, taking $\varepsilon$ in
	\eqref{eq1226_28} sufficiently small, as in the
	proof of~\eqref{eq1226_27} in case \textup{(iii)},
	we obtain
	\[
	\|b_M^iD_i u\|_{E_{p,d/p,1}(\Omega)}
	+\|c_Mu\|_{E_{p,d/p,1}(\Omega)}
	\le\frac{\varepsilon_{b,c}}2\|D^2u\|_{E_{p,d/p,1}(\Omega)}
	+N\|u\|_{E_{p,d/p,1}(\Omega)}.
	\]
	For the remaining terms, estimating $M\|Du\|_{E_{p,d/p,1}(\Omega)}$ by Lemma~\ref{lem_0818_2}
	and using the estimate for the $E^2_{p,d/p,1}(\Omega)$-norm as above, we have
	\[
	\begin{gathered}
		\|(b^i-b_M^i)D_i u\|_{E_{p,d/p,1}(\Omega)}
		+\|(c-c_M)u\|_{E_{p,d/p,1}(\Omega)}
		\le M\|Du\|_{E_{p,d/p,1}(\Omega)}
		+M\|u\|_{E_{p,d/p,1}(\Omega)}\\
		{}\le\frac{\varepsilon_{b,c}}2\|D^2u\|_{E_{p,d/p,1}(\Omega)}
		+N(1+M^2)\|u\|_{E_{p,d/p,1}(\Omega)}.
	\end{gathered}
	\]
	Here we took the interpolation parameter to be $\varepsilon_{b,c}/(2NM)$ with
	$N$ sufficiently large. Adding the last two estimates, we see that
	Assumption~\ref{assume b,c domain} holds with the prescribed $\varepsilon_{b,c}$ and
	$C_{b,c}=N(1+M^2)$. The assertion now follows from
	Theorem~\ref{thm_domain} upon increasing $\lambda_1$ if necessary.
\end{proof}

\subsection{Critical Lorentz estimates}

We next consider equations with Lorentz data.
We omit the radius in the Morrey norms when it equals one.

\begin{theorem}\label{thm1226_2}
	Let $0<\alpha<1$, $b\in L_{d,1}(\Omega)$,
	$c,f\in L_{d/2,1}(\Omega)$, and
	\begin{equation}\label{eq1226_30}
		1<p<\min\{d/2,1/(1-\alpha)\}.
	\end{equation}
	There exist $\varphi\in\cG_p$ and positive constants
	\[
	\begin{gathered}
		\theta=\theta(d,\delta,p,\alpha,K_\Omega,\rho_0,
		\operatorname{diam}\Omega),\quad
		N=N(d,\delta,p,\alpha,K_\Omega,\rho_0,
		\operatorname{diam}\Omega),\\
		\lambda_1=\lambda_1\big(d,\delta,p,\alpha,K_\Omega,\rho_0,
		\operatorname{diam}\Omega,\rho_a,\rho_{b,c},\mu_b,\mu_c\big)\ge1
	\end{gathered}
	\]
	such that
	\[
	I_\varphi^{(2)}(1)\le N,\qquad
	\|f\|_{E_{p,\varphi;\rho_{b,c}}(\Omega)}
	\le\|f\|_{L_{d/2,1}(\Omega)}.
	\]
	Under Assumption~\ref{assumption 12.12.3} with $a^\sharp_{\rho_a}\le\theta$,
	for $\lambda\ge\lambda_1$ and $u\in\EO^2_{p,\varphi;\rho_{b,c}}(\Omega)$,
	we have
	\begin{equation}\label{eq1226_31}
		\|D^2u,\sqrt\lambda Du,\lambda u\|_{E_{p,\varphi;\rho_{b,c}}(\Omega)}
		\le N\|(\lambda-L)u\|_{E_{p,\varphi;\rho_{b,c}}(\Omega)}.
	\end{equation}
	Moreover, for
	$\lambda\ge\lambda_1$, there is a unique
	$u\in\EO^2_{p,\varphi;\rho_{b,c}}(\Omega)$ satisfying
	\begin{equation}\label{eq1226_32}
		(\lambda-L)u=f\quad\text{in }\Omega.
	\end{equation}
	Here $\mu_b,\mu_c$ are the distribution functions of $b,c$.
	The function $\varphi$ may depend on $f$ and is independent of $\lambda$.
\end{theorem}
\begin{proof}
	We extend $b,c,f$ by zero outside $\Omega$. Put $R=\rho_{b,c}\le1$,
	$b_M=bI_{\{|b|>M\}}$, and $c_M=cI_{\{|c|>M\}}$. For $0<\varepsilon<1$,
	take $M=M(d,\varepsilon,\mu_b,\mu_c)\ge1$ so that
	$\|b_M\|_{L_{d,1}}+\|c_M\|_{L_{d/2,1}}\le\varepsilon$.
	We apply Theorem~\ref{thm1223_1} to
	\[
	\frac{b_M}{\varepsilon}\quad\text{and}\quad
	F=I_{B_1}+\frac{|c_M|}{\varepsilon}+\frac{|f|}{\|f\|_{L_{d/2,1}}},
	\]
	omitting the last term if $f=0$. Since
	$\|b_M/\varepsilon\|_{L_{d,1}}\le1$ and $\|F\|_{L_{d/2,1}}\le N(d)$, we have
	\[
	I_\varphi^{(2)}(\infty)+[\varphi]_{p,2p,1}\le N(d,p),\qquad
	\frac{\varphi(s)}{\varphi(t)}\le(s/t)^{3/2}\quad(0<s\le t).
	\]
	By~\eqref{eq1223_19}, we have
	\[
	\|b_M\|_{\dot E_{2p,\varphi^{1/2}}}\le\varepsilon,\qquad
	\|c_M\|_{\dot E_{p,\varphi}}\le\varepsilon,\qquad
	\|f\|_{\dot E_{p,\varphi}}\le\|f\|_{L_{d/2,1}}.
	\]

	Let $\bar u$ be the extension of $u$ in Lemma~\ref{lem1127_1} at radius $R$.
	Since $1/\varphi(R)\le 2R^{-2}I_\varphi^{(2)}(R)$, by the product
	estimate~\eqref{eq0627_5} with $q=2p$ and the $L_\infty$-estimate~\eqref{eq0612_6}, we have
	\[
	\|b_M^iD_i\bar u,c_M\bar u\|_{E_{p,\varphi;R}}
	\le N\varepsilon\big(\|D^2\bar u\|_{E_{p,\varphi;R}}
	+R^{-2}\|\bar u\|_{E_{p,\varphi;R}}\big).
	\]
	Since $|b-b_M|,|c-c_M|\le M$, by Lemma~\ref{lem1127_1} with $k=2,0$,
	for $\lambda\ge R^{-2}$ we obtain
	\begin{equation}\label{eq1226_33}
		\|b^iD_i u,cu\|_{E_{p,\varphi;R}(\Omega)}
		\le N(\varepsilon+M/\sqrt\lambda)
		\|D^2u,\sqrt\lambda Du,\lambda u\|_{E_{p,\varphi;R}(\Omega)}.
	\end{equation}

	Take $\theta$ as in Lemma~\ref{lem1226_3} with $\kappa=1-\alpha/2$ and $K_\varphi=1$.
	By~\eqref{eq1226_20} and~\eqref{eq1226_33}, for sufficiently large $\lambda_0\ge R^{-2}$
	and $\lambda\ge\lambda_0$, we have
	\[
	\begin{aligned}
		&\|D^2u,\sqrt\lambda Du,\lambda u\|_{E_{p,\varphi;R}(\Omega)}
		\le N\|(\lambda-L)u\|_{E_{p,\varphi;R}(\Omega)}\\
		&\qquad{}+N(\varepsilon+M/\sqrt\lambda)
		\|D^2u,\sqrt\lambda Du,\lambda u\|_{E_{p,\varphi;R}(\Omega)}.
	\end{aligned}
	\]
	Here $N=N(d,\delta,p,\alpha,K_\Omega,\rho_0,\operatorname{diam}\Omega)$ and
	$\lambda_0$ depends only on the same parameters and $\rho_a,R$.
	In particular, both are independent of $\varepsilon,M$, and $f$.
	We first choose $\varepsilon$ so that $N\varepsilon\le1/4$, then $M$ as above,
	and finally $\lambda_1\ge\lambda_0$ so that $NM/\sqrt{\lambda_1}\le1/4$.
	For $\lambda\ge\lambda_1$ we absorb the last term and obtain~\eqref{eq1226_31}.
	Solvability follows from Lemma~\ref{lem1226_3} by the method of continuity.
\end{proof}

\begin{theorem}\label{thm1226_3}
	Let $0<\alpha<1$, $b,c,f\in L_{d,1}(\Omega)$, and
	\begin{equation}\label{eq1226_34}
		1<p<\min\{d,1/(1-\alpha)\}.
	\end{equation}
	There exist $\varphi\in\cG_p$ and positive constants
	\[
	\begin{gathered}
		\theta=\theta(d,\delta,p,\alpha,K_\Omega,\rho_0,
		\operatorname{diam}\Omega),\quad
		N=N(d,\delta,p,\alpha,K_\Omega,\rho_0,
		\operatorname{diam}\Omega),\\
		\lambda_1=\lambda_1\big(d,\delta,p,\alpha,K_\Omega,\rho_0,
		\operatorname{diam}\Omega,\rho_a,\rho_{b,c},\mu_b,\mu_c\big)\ge1
	\end{gathered}
	\]
	such that
	\[
	I_\varphi^{(1)}(1)\le N,\qquad
	\|f\|_{E_{p,\varphi;\rho_{b,c}}(\Omega)}
	\le\|f\|_{L_{d,1}(\Omega)}.
	\]
	Under Assumption~\ref{assumption 12.12.3} with $a^\sharp_{\rho_a}\le\theta$,
	for $\lambda\ge\lambda_1$ and $u\in\EO^2_{p,\varphi;\rho_{b,c}}(\Omega)$,
	we have
	\begin{equation}\label{eq1226_35}
		\|D^2u,\sqrt\lambda Du,\lambda u\|_{E_{p,\varphi;\rho_{b,c}}(\Omega)}
		\le N\|(\lambda-L)u\|_{E_{p,\varphi;\rho_{b,c}}(\Omega)}.
	\end{equation}
	Moreover, for
	$\lambda\ge\lambda_1$, there is a unique
	$u\in\EO^2_{p,\varphi;\rho_{b,c}}(\Omega)$ satisfying
	\begin{equation}\label{eq1226_36}
		(\lambda-L)u=f\quad\text{in }\Omega.
	\end{equation}
	Here $\mu_b,\mu_c$ are the distribution functions of $b,c$.
	The function $\varphi$ may depend on $f$ and is independent of $\lambda$.
\end{theorem}
\begin{proof}
	In the proof of Theorem~\ref{thm1226_2}, replace $L_{d/2,1}$ by $L_{d,1}$
	and apply Proposition~\ref{prop1223_1} with exponent $1-\alpha/2$ to $|b_M|/\varepsilon+F$.
	Then~\eqref{eq1226_18} holds with $\kappa=1-\alpha/2$ and $K_\varphi=1$, and
	\[
	\||b_M|/\varepsilon+F\|_{\dot E_{p,\varphi}}\le1,\qquad
	I_\varphi^{(1)}(\infty)\le N(d,p,\alpha).
	\]
	Since $1/\varphi(R)\le R^{-1}I_\varphi^{(1)}(R)\le N\sqrt\lambda$,
	\eqref{eq1226_33} follows from~\eqref{eq0612_1} applied to $\bar u$ and $D_i\bar u$
	and Lemma~\ref{lem1127_1}.
\end{proof}

\begin{remark}
We do not pursue here the extension of our solvability results to all
$\lambda\ge0$. In this range, for a fixed gauge $\varphi$, we obtain
a priori estimates with an additional term $N\|u\|_{L_1(\Omega)}$
on the right (see Corollary~\ref{cor1127_1}).
For the argument based on iteration of the resolvent in the $W^2_p$ setting on $C^{1,1}$ domains,
see Krylov~\cite[Section~4]{Krylov2021} and~\cite[Section~6]{Krylov2023Morrey}.
\end{remark}

We now obtain the pointwise estimates for Lorentz data.

\begin{corollary}\label{cor1226_1}
	Let $0<\alpha<1$, $1<p<\infty$, $b\in L_{d,1}(\Omega)$, and
	$c,f\in L_{d/2,1}(\Omega)$.
	There are positive constants
	\[
	\begin{aligned}
		\theta&=\theta(d,\delta,p,\alpha,K_\Omega,\rho_0,\operatorname{diam}\Omega),\\
		\lambda_1&=\lambda_1(d,\delta,p,\alpha,K_\Omega,\rho_0,
		\operatorname{diam}\Omega,\rho_a,\mu_b,\mu_c)\ge1
	\end{aligned}
	\]
	such that under Assumption~\ref{assumption 12.12.3} with $a^\sharp_{\rho_a}\le\theta$,
	if $\lambda\ge\lambda_1$ and $u\in\WO_p^2(\Omega)$ satisfies
	$(\lambda-L)u=f$ a.e. in $\Omega$, then
	\begin{equation}\label{eq1226_37}
		\|u\|_{L_\infty(\Omega)}\le N\|f\|_{L_{d/2,1}(\Omega)}.
	\end{equation}
	Furthermore, if $c,f\in L_{d,1}(\Omega)$, then
	\begin{equation}\label{eq1226_38}
		\|Du\|_{L_\infty(\Omega)}\le N\|f\|_{L_{d,1}(\Omega)},
	\end{equation}
	where $N=N(d,\delta,p,\alpha,K_\Omega,\rho_0,\operatorname{diam}\Omega)$ in
	both~\eqref{eq1226_37} and~\eqref{eq1226_38}.
	Here $\mu_b,\mu_c$ are the distribution functions of $b,c$.
\end{corollary}
\begin{proof}
	Put $\rho_{b,c}=1$ and $q=\min\{p,(d+2)/4,1+\alpha/2\}$.
	Since $\Omega$ is bounded and $1<q<\min\{d/2,1/(1-\alpha)\}$,
	we have $u\in\WO_q^2(\Omega)$ and $f\in L_q(\Omega)$.
	With $q$ in place of $p$, take $M=M(d,\varepsilon,\mu_b,\mu_c)$ in~\eqref{eq1226_28}
	and choose $\theta$ common to Proposition~\ref{prop1226_1} and
	Theorems~\ref{thm1226_2} and~\ref{thm1226_3}.
	Take $\lambda_1$ to be the maximum of the corresponding lower bounds,
	including that of Theorem~\ref{thm1226_3} if $c\in L_{d,1}(\Omega)$.
	By uniqueness in $\WO_q^2(\Omega)\supset\EO^2_{q,\varphi}(\Omega)$,
	the corresponding Morrey solutions coincide with $u$.
	Since $\lambda\ge1$ and $1/\varphi(1)\le mI_\varphi^{(m)}(1)$ for $m=1,2$,
	the assertions follow from~\eqref{eq1226_31} and~\eqref{eq1226_35}
	by Lemma~\ref{lem1127_2}\textup{(ii)} and \textup{(i)}, respectively.
\end{proof}

\section*{Declaration of competing interest}
\noindent The author declares no competing interests.

\section*{Data availability}
\noindent No data were generated or analyzed in this study.

\section*{Declaration of generative AI and AI-assisted technologies
in the manuscript preparation process}
\noindent The author discussed with ChatGPT 5.5 (OpenAI) how to construct
the gauge $\varphi$ from the decreasing rearrangements of Lorentz
data in Section~\ref{sec1223_1}.
The author also used ChatGPT 6.0, 6.2, and 6.3 to check the proofs
and calculations, verify references, and search for related literature.
The author reviewed the AI-generated output and made revisions as needed.
The author takes full responsibility for the content of this article.

\end{document}